\documentclass[10pt,leqno,tbtags]{amsart}

\usepackage{amsmath,amsthm,amssymb,amsrefs,mathrsfs}

\ifdefined\pdfpagewidth
  \pdfpagewidth=\paperwidth
  \pdfpageheight=\paperheight
\fi

\allowdisplaybreaks[1]
\numberwithin{equation}{section}
\newtheorem{lemma}{Lemma}[section]
\newtheorem{defn}{Definition}[section]

\newtheorem{theorem}{Theorem}
\newtheorem{assumption}{Assumption}
\newtheorem{prop}{Proposition}[section]

\newcommand{\HH}{\mathbb{H}}
\newcommand{\VV}{\mathbb{V}}
\newcommand{\XX}{\mathscr{X}}
\newcommand{\HS}{\mathcal{J}}
\newcommand{\ind}{\mathbf{1}}
\newcommand{\Prj}{\Pi_{\mathrm{div}}}
\newcommand{\HN}[1]{H_N^{#1}}
\newcommand{\E}{\mathbb{E}}
\newcommand{\R}{\mathbb{R}}

\def\p{\partial}
\def\D{\nabla}
\def\W{d\mathcal{W}}

\def\<{\left\langle}
\def\>{\right\rangle}
\def\({\left(}
\def\){\right)}

\let\div\relax
\DeclareMathOperator{\div}{div}
\DeclareMathOperator{\curl}{curl}
\DeclareMathOperator{\tr}{tr}
\def\limsup{\operatornamewithlimits{lim\,sup}}

\newcommand{\alabel}[1]{%
  \addtocounter{equation}{1}\tag{\theequation}\label{#1}}
\begin{document}
\title{Existence of strong solutions of the stochastic Ericksen-Leslie system  with general Frank constants}

\numberwithin{equation}{section}
\author{Zhewen Feng}
\address{Zhewen Feng, School of Mathematics and Physics, The University of Queensland, Brisbane, QLD 4072, Australia}
\email{z.feng@uq.edu.au}

\author{Joseph F. Grotowski}
\address{Joseph F. Grotowski, School of Mathematics and Physics, The University of Queensland, Brisbane, QLD 4072, Australia}
\email{j.grotowski@uq.edu.au}

\author{Min-Chun Hong}
\address{Min-Chun Hong, Department of Mathematics, The University of Queensland, Brisbane, QLD 4072, Australia}
\email{hong@maths.uq.edu.au}

\author{Chris van der Heide}
\address{Chris van der Heide, Department of Electrical and Electronic Engineering, University of Melbourne, Melbourne VIC 3052, Australia}
\email{chris.vdh@gmail.com}

\author{Jia Wu}
\address{Jia Wu, Department of Mathematics, The University of Queensland, Brisbane, QLD 4072, Australia}
\email{jia.wu@uq.edu.au}
	\begin{abstract} 
We study the stochastic Ericksen--Leslie system with unequal Frank constants
in a smooth bounded domain of $\R^3$, with no-slip boundary conditions
for the velocity and Neumann boundary conditions for the director. We construct a pathwise unique maximal strong solution using uniform
estimates for the Ginzburg--Landau approximation up to a stopping time. As the penalization parameter tends to zero,
the approximate solutions converge in probability on stochastic intervals
with endpoints increasing to the maximal time. We show concentration of the velocity and the director gradient locally
in $L^3$ at a finite maximal time.

\end{abstract}
\makeatletter
\@namedef{subjclassname@2020}{%
  \textup{2020} Mathematics Subject Classification}
\makeatother


 \maketitle
 
		 \markright {The stochastic Ericksen-Leslie system}
		\markleft {Feng, Grotowski, Hong, van der Heide, and Wu}

\section{Introduction}
The Ericksen--Leslie system couples the Navier--Stokes equations
to the gradient flow of the Oseen--Frank energy for a nematic director \cites{Eri,Le}.
Let $U\subset\R^3$ be a smooth bounded domain. For a unit director
$u\in H^1(U;S^2)$, where $S^2$ is the unit sphere in $\R^3$,
the Oseen--Frank density is
 \begin{align}\label{eq: density}
 W_{\mathrm{OF}}(u,\nabla u) & = \frac {k_1} 2(\D\cdot u)^2+ \frac {k_2} 2(u\cdot \curl u)^2+\frac {k_3} 2|u\times \curl u|^2\\
 &\phantom{={}}+\frac {k_2+k_4} 2(\mbox {tr}( \nabla u)^2-(\D\cdot u)^2).\nonumber
 \end{align}
Here $k_1,k_2,k_3$ are the splay, twist and bend constants, respectively,
 and $k_4$ is the surface-energy constant \cites{Ball17,DP93,Os}.
As de Gennes and Prost \cite{DP93} note, experimental observations show that the three Frank constants $k_1, k_2, k_3$ in \eqref{eq: density} are typically not equal. For example, they pointed out that Zvetkov in 1937 obtained the following numerical values for p-azoxyanisole (PAA) at $120^\circ C$:
$k_1=5,\;k_2=3.8,\;k_3=10.1$ (in units of $10^{-12} \,J/m$).

The analysis of such systems often requires relaxing the unit-length
constraint, i.e., considering $u\in\R^3$. Unfortunately, $W_{\mathrm{OF}}$ is not coercive, so we introduce a coercive
density $W$ which agrees with $W_{\mathrm{OF}}$ along unit director fields. We assume the strong Ericksen condition
  (See \cite{FH22}, cf. \cite{Ball17}).
\begin{equation}\label{eq:strong-EC}
 a:=\min\{k_2-|k_4|,\,2k_1-k_2-k_4,\,k_3\}>0.
\end{equation}
Equivalently, $k_2>|k_4|$, $2k_1>k_2+k_4$ and $k_3>0$. These inequalities strengthen Ericksen's original conditions \cite{Eri66}.

For~$p=(p_{ij})=\nabla u$, with $p_{ij}=p_j^i=\partial_j u^i$, we set
\begin{align}
 W(u,\nabla u)&=\frac a2|p|^2
 +\frac{2k_1-k_2-k_4-a}{4}(\D\cdot u)^2\notag\\
 &\quad+\frac{k_2-k_4-a}{4}(u\cdot\curl u)^2
 +\frac{k_3-a}{2}|u\times\curl u|^2\label{eq: W}\\
 &\quad+\frac{k_2+k_4-a}{8}
 \big|p+p^T-(pu)\otimes u-u\otimes(pu)
 -(\tr p)(I-u\otimes u)\big|^2.\notag
\end{align}
 For a unit director field, $W(u,\D u)=W_{\mathrm{OF}}(u,\D u)$,
and the nonnegative coefficients
in \eqref{eq: W} give the lower coercivity and ellipticity bounds
in \eqref{eq: con} for every $u\in\R^3$ and every
 $p\in\mathbb M^{3\times3}$. The upper bounds hold uniformly when $u$ is bounded.

In this paper, we investigate the stochastic Ericksen-Leslie system
with unequal Frank constants in a bounded domain, using the density
$W(u,p)$ in \eqref{eq: W} with the Frank constants satisfying
\eqref{eq:strong-EC}. We write $v$ for the velocity, $u$ for the director and $P$ for the
pressure. We fix a complete stochastic basis
$(\Omega,\mathcal F,\mathbb F,\mathbb P)$, where
$\mathbb F=(\mathcal F_t)_{t\geq0}$ satisfies the usual conditions
\cite{BHR14}*{p.~44}. Let $K$ be a separable Hilbert space,
$\mathcal W_1$ a $K$-cylindrical Wiener process and $\mathcal W_2$
an independent real Wiener process. For an orthonormal basis
$(e_j)$ of $K$, we write formally
$\mathcal W_1(t)=\sum_{j\geq1}B_j(t)e_j$, where $(B_j)$ are
independent real Wiener processes. We denote the velocity noise
coefficient by $S$ and the deterministic director noise field by $h$.
On any interval $[0,T)$ on which the solution is defined, the
stochastic system is
 \begin{align*}
 &d v^i = [\Delta v^i -\D_i P -v^j \D_jv^i- \D_j (\D_i u^k W_{p^k_j}(u,\D u))]dt+ S^i(v)\,\W_1,\alabel{eq:SEL1}
 \\
 &\D_i v^i = 0,\alabel{eq:SEL2}
 \\
 &\alabel{eq:SEL3}
 du^i = [ (\delta_{ij} -u^i u^j)(\D_\beta W_{p_\beta^j}(u,\D u)-W_{u^j}(u,\D u)) -v^j \D_ju^i ]\,dt
 \\
 &\phantom{du^i={}}{}+ [(u\times h)\circ \W_2 ]^i,
 \end{align*}
 for $i=1,2,3$, where $\delta_{ij}$ is the Kronecker delta and
repeated indices are summed. We impose the initial and boundary
conditions
 \begin{align*}
 &\big(v(0,x),u(0,x)\big) = \big(v_0,u_0\big)\qquad\text{in}\quad U,\alabel{eq: initial}
 \\
 &v =0,\quad \frac{\p u}{\p \nu}=0\qquad\text{on}\quad[0,T)\times\partial U.\alabel{eq: boundary}
 \end{align*}
Here $\nu$ is the outward unit normal, and we interpret the
director noise in the Stratonovich sense (see, e.g., \cite{BHR14}).
The case $k_1=k_2=k_3=1$, $k_4=0$ is the one-constant approximation.

The deterministic Ericksen--Leslie system is obtained from
\eqref{eq:SEL1}--\eqref{eq:SEL3} by setting the noises to zero.
There have been many developments in the existence theory for the
 deterministic system. In the one-constant case, Lin, Lin and Wang \cite{LLW} and
Hong \cite{Hon} independently proved the existence of weak solutions
in two dimensions. For unequal Frank constants, Hong and Xin
\cite{HX} proved the existence of weak solutions in $\R^2$.
Later, Huang, Lin and Wang \cite{HLW}, and Wang and Wang \cite{WW}
proved the existence of weak solutions in $\R^2$ for a more general
Ericksen--Leslie system including a Leslie stress tensor term.

Ginzburg and Landau \cite{GL}  first introduced the Ginzburg-Landau functional  in the study of phase transitions in superconductivity.  Chen and Struwe \cite{CS}   applied the Ginzburg-Landau approximation to prove existence for the harmonic map heat flow between manifolds. Later, Lin and Liu (\cite{LL95}, \cite{LL00})  introduced the Ginzburg-Landau approximation  for the Ericksen-Leslie system, but they did not prove a convergence of  the Ginzburg-Landau approximation.
The approximation is also used in the numerical analysis of
the Ericksen--Leslie system. Liu and Walkington \cite{LW00}, Becker,
Feng and Prohl \cite{BFP}, and Walkington \cite{Wal} studied finite
element approximations and their convergence. In particular,  Walkington \cite{Wal} pointed out that the numerical approximation of the unit vector field $u=(u^1,u^2,u^3)\in \mathbb S^2$ is an extremely difficult task due to the accumulation of numerical error. It is therefore
important to establish convergence of the Ginzburg--Landau
approximation to a solution of the original system. In three
dimensions, Hong, Li and Xin \cite{HLX} proved strong convergence of the
deterministic Ginzburg--Landau approximation in $\R^3$ before the
maximal time of the limiting strong solution. Feng, Hong and Mei
\cite{FHM} extended the convergence to the system with the Leslie
stress tensor and proved smooth convergence away from the initial time. We refer to \cites{WZZ,HLW25} for further results on
the well-posedness of the deterministic Ericksen--Leslie system.

In many physical systems, adding noise into the governing equations has proven helpful in explaining  complex behaviors.
	   In stochastic fluid dynamics,     noise helps account for both numerical and physical uncertainties inherent in turbulent flows (\cite{BP01}).  Hence,   the stochastic Euler and Navier-Stokes equations have received significant  attention  (see, e.g.,  \cite{GV14}, \cite{BL06}). In studying nematic liquid crystals,  incorporation of an additional random external field
motivates  the study of stochastic equations that describe the evolution
of the molecular orientation \cites{Mig,MRP07}. Brze\'zniak,
Hausenblas and Razafimandimby \cite{BHR14} proved existence and uniqueness
of maximal local strong solutions to the stochastic one-constant
Ginzburg--Landau approximation on bounded domains in two and three
dimensions, and global existence in two dimensions. Brze\'zniak, Deugoue and
Razafimandimby \cite{BDR23} proved the existence of strong solutions
in two dimensions, and Du and Wang \cite{DW} proved the global
existence of weak solutions.

In this paper, we consider unequal Frank constants in a three-dimensional
bounded domain. We establish uniform estimates up to the stopping times
 that include the director boundary terms and the weighted constraint-defect
dissipation.

To define a strong solution, we introduce the spaces
\begin{align*}
 &\HH=\overline{\mathscr D(U)}^{L^2},\quad \mathscr D(U)=\{\phi\in C_c^\infty(U;\R^3):\div\phi=0\},\\
 &\VV=H_0^1(U;\R^3)\cap\HH,\\
 &\HN{k}=\{z\in H^k(U;\R^3):\partial_\nu z=0\},\qquad k=2,3,\\
 &\XX=\{(v,u)\in\VV\times\HN{2}:|u|=1\text{ a.e.}\}.
\end{align*}
  Let $\Prj:L^2\to\HH$ be the orthogonal projection and let $A=-\Prj\Delta$,
with $D(A)=H^2\cap\VV$, and thus $D(A^{1/2})=\VV$;
see \cite{BHR21}*{Section~2}. We write $\Delta_N$
for the componentwise Neumann Laplacian, and $\HS(K,H)$ for
the Hilbert--Schmidt operators from $K$ into a Hilbert space $H$.

 \begin{assumption} \label{ass:noise}
There are deterministic Lipschitz constants $L_0,L_1\geq0$ such that
the coefficient $S:\HH\to\HS(K,\HH)$ from \eqref{eq:SEL1}, with
$S(v)\in\HS(K,\VV)$ for $v\in\VV$, satisfies

 \begin{align}
 &\|S(v)-S(w)\|_{\HS(K,\HH)}\leq L_0\|v-w\|_{L^2(U)},
 \qquad v,w\in\HH, \label{eq:noise-L2-Lipschitz} \\
 &\|S(v)-S(w)\|_{\HS(K,\VV)}\leq L_1\|v-w\|_{H^1(U)},
 \qquad v,w\in\VV. \label{eq:noise-H1-Lipschitz}
 \end{align}


\end{assumption}
We assume $h\in\HN{2}$. All solutions and approximations on the
prescribed stochastic basis use its given independent noises:
a $K$-cylindrical Wiener process $\mathcal W_1$ and a real Wiener
process $\mathcal W_2$.
  \begin{defn} \label{def:strong}
  Let $\theta_0<\theta_1$ be  bounded stopping   times, and let
$(v_0,u_0)$ be $\mathcal F_{\theta_0}$-measurable   initial data with
values in $\XX$. A  strong solution of  \eqref{eq:SEL1}-\eqref{eq:SEL3} on $[\theta_0,\theta_1]$  is an
adapted pair   $(v,u)$ such that, almost surely,
  $|u|=1$ a.e. on $[\theta_0,\theta_1]\times U$ and

\begin{equation}\label{eq:strong-class}
  (v,u)\in  C(  [\theta_0,\theta_1];\VV\times\HN{2})
       \cap L^2(  \theta_0,\theta_1;D(A)\times\HN{3}).
 \end{equation}
 Here adaptedness means that, for each deterministic $t\geq0$,
$(v(t),u(t))$ is $\mathcal F_t$-measurable on
$\{\theta_0\leq t\leq\theta_1\}$.
For every   stopping time $\theta=\theta(\omega)$ with
$\theta_0<\theta\leq\theta_1$, we require the following identities
to hold almost surely in $\HH$ and $H^1$, respectively:

\begin{align*}
 v(\theta)
 &=v_0-\int_{\theta_0}^{\theta}
       \bigl[Av(s)+\Prj((v(s)\cdot\D)v(s))\bigr]\,ds
       \alabel{eq:strong-integral}\\*
 &\quad-\int_{\theta_0}^{\theta}
       \Prj\div\bigl((\D u(s))^T W_p(u(s),\D u(s))\bigr)\,ds
       +\int_{\theta_0}^{\theta}S(v(s))\,d\mathcal W_1(s),
       \\[.5ex]
 u(\theta)
 &=u_0+\int_{\theta_0}^{\theta}
       \bigl[(I-u(s)\otimes u(s))H(u(s))-(v(s)\cdot\D)u(s)\bigr]\,ds
       \alabel{eq:strong-integral-u}\\*
 &\quad+\frac12\int_{\theta_0}^{\theta}((u(s)\times h)\times h)\,ds
       +\int_{\theta_0}^{\theta}(u(s)\times h)\,d\mathcal W_2(s),
\end{align*}
 where we put $H(u)=\div W_p(u,\D u)-W_u(u,\D u)$.
\end{defn}

  Let $\tau^*>0$ be a stopping time. A local strong solution  on
$[0,\tau^*)$   is an adapted pair $(v,u)$ for which there are bounded
stopping times $\rho_n<\tau^*$ with $\rho_n\uparrow\tau^*$ almost surely.
For every $n$, we require $|u|=1$ a.e. on $[0,\rho_n]\times U$
and \eqref{eq:strong-class}--\eqref{eq:strong-integral-u}
with $\theta_0=0$ and $\theta_1=\rho_n$.
It is maximal if any local strong solution $(\tilde v,\tilde u)$
on $[0,\tilde\tau)$, on the same stochastic basis with the same
initial data and Wiener processes, which satisfies
$\tilde\tau\geq\tau^*$ and agrees with $(v,u)$ on $[0,\tau^*)$
almost surely, has $\tilde\tau=\tau^*$ a.s.;
cf. \cite{BHR14}*{Definition~3.6 and Remark~3.7}.
 The pressure, normalized to have zero spatial mean, is recovered
from the $L^2$ Helmholtz decomposition of the velocity drift.

 Our first key step is to prove maximal existence of a unique strong solution to    \eqref{eq:SEL1}-\eqref{eq:SEL3}  in the following:
\begin{theorem}\label{thm 1}
For $(v_0,u_0)\in\XX$, the system
\eqref{eq:SEL1}--\eqref{eq: boundary} has a pathwise unique maximal
strong solution $(v,u)$ with maximal time $\tau^*>0$ a.s.
  For $\tau^*<\infty$, there  are deterministic constants $\delta>0$
and $R_0>0$ such that the following inequality holds almost surely:
  \begin{equation}\label{eq: Thm1}
 \limsup_{t\uparrow\tau^*}\sup_{x\in\bar U}
 \int_{B_R(x)\cap U}(|v(t)|^3+|\D u(t)|^3)\,dx\geq\delta^3
 \qquad(0<R\leq R_0).
\end{equation}
\end{theorem}
To prove existence of the stochastic system \eqref{eq:SEL1}-\eqref{eq:SEL3}, we apply a Ginzburg-Landau approximation scheme.
More precisely, for a parameter $\varepsilon >0$,
  we consider the Ginzburg-Landau approximation
system given by
		\begin{align*}
			&d v^i_\varepsilon= [\Delta v^i_\varepsilon -\D_i P_\varepsilon -v_\varepsilon^j \D_j v^i_\varepsilon-   \D_j (\D_i u^k_\varepsilon   W_{p^k_j}(u_\varepsilon,\D  u_\varepsilon))]dt+ S^i(v_\varepsilon)\,\W_1^\varepsilon,\alabel{eq:SGL1}
			\\
			&\D\cdot v_{\varepsilon} = 0,\alabel{eq:SGL2}
			\\
			&du^i_\varepsilon
			= [H_\varepsilon^i(u_\varepsilon,\D u_\varepsilon)-v_\varepsilon^j\D_j u_\varepsilon^i]\,dt+((u_\varepsilon\times h)\circ\,\W_2^\varepsilon )^i \alabel{eq:SGL3}
		\end{align*}
		for $i=1,2,3$, with the initial and boundary conditions
				\begin{align*}
					&\big(v_{\varepsilon}(0,x),u_{\varepsilon}(0,x)\big) = (v_{\varepsilon,0},u_{\varepsilon,0})\qquad\text{in}\quad U,\alabel{eq: initial 1}
					\\
					&v_{\varepsilon} =0,\quad \frac{\p u_{\varepsilon}}{\p \nu}=0\qquad\text{on}\quad[0,T)\times\p U.\alabel{eq: boundary 1}
				\end{align*}
Here we take  $\mathcal W_i^\varepsilon=\mathcal W_i$, $i=1,2$, and
set
\[
 H_\varepsilon^i(u,\D u)=\D_\beta W_{p^i_\beta}(u,\D u)
             -W_{u^i}(u,\D u)+\varepsilon^{-2}u^i(1-|u|^2).
\]

We write $\tau_\varepsilon^*$ for the maximal time of the approximation. To prove Theorem~\ref{thm 1}, the first key step is to establish interior
estimates for \eqref{eq:SGL1}--\eqref{eq:SGL3} that are uniform
in $\varepsilon$ up to a stopping time.
We write $\tau_\varepsilon^*$ for the maximal existence time
of $(v_\varepsilon,u_\varepsilon)$ and, for a fixed deterministic
radius $R$ with $0<R\leq R_0$, define
\begin{equation}\label{eq: tau}
\begin{aligned}
 \tau_{\varepsilon,R}
 &=\inf\Bigl\{0\leq t<\tau_\varepsilon^*:
 \sup_{x_0\in\bar U}\int_{B_R(x_0)\cap U}
       (|v_\varepsilon(t)|^3+|\D u_\varepsilon(t)|^3)\,dx
       \geq\delta^3\\
 &\phantom{={}}\text{or }
 \|1-|u_\varepsilon(t)|^2\|_{L^\infty(U)}
       \geq\frac34\Bigr\}\wedge\tau_\varepsilon^*.
\end{aligned}
\end{equation}

In the second step, we establish boundary estimates uniform
in $\varepsilon$ on bounded intervals up to
$\tau_{\varepsilon,R}$.
We flatten the boundary and use the transformed Neumann
condition \eqref{eq: R bdry} to estimate tangential and normal
derivatives separately, as in
Lemmas~\ref{lem:D2 u bd} and \ref{lem:D3 u bd}.
Combining the boundary and interior estimates, we obtain
the global bounds in Lemma~\ref{Lem est}.
In particular, we control the full second and third
derivatives of $u_\varepsilon$ as well as  
\[
 \varepsilon^{-4}\|1-|u_\varepsilon|^2\|_{L^2(U)}^2
 \qquad\text{and}\qquad
 \varepsilon^{-4}\|\D|u_\varepsilon|^2\|_{L^2(U)}^2.
\]

In the third step, we prove that
the intervals $[0,\tau_\varepsilon]$ do not collapse to zero
in probability in Lemma~\ref{lem: stop}. For the initial data of Theorem~\ref{thm 1},
we further restrict to $R$ such that 
$\sup_{x_0\in\bar U}\int_{B_R(x_0)\cap U}
(|v_0|^3+|\D u_0|^3)\,dx<\delta^3$,
and write $\tau_\varepsilon=\tau_{\varepsilon,R}$ as defined
in \eqref{eq: tau}. For every $\kappa\in(0,1)$, we obtain
a deterministic $t(\kappa)>0$ such that
\[
\inf_{0<\varepsilon\leq1}
\mathbb P(\tau_\varepsilon\geq t(\kappa))\geq1-\kappa.
\]
To prove this estimate, we use the drift and noise bounds
\eqref{eq:drift-bound} and the Burkholder--Davis--Gundy
inequality to obtain
\[
\E\sup_{0\leq s\leq t}\left(
\|v_\varepsilon(s\wedge\tau_\varepsilon)-v_0\|_{L^2(U)}^2
+\|u_\varepsilon(s\wedge\tau_\varepsilon)-u_0\|_{H^1(U)}^2
\right)\leq Ct
\]
for sufficiently small $t>0$, with $C$ independent of
$\varepsilon\in(0,1]$.
By interpolation between uniform spatial estimates and utilizing
Markov's inequality, we control both stopping conditions
in \eqref{eq: tau} and deduce the probability estimate above.

In the final step, we pass to the limit in the approximations
and construct the maximal solution.
Using the estimates in Lemma~\ref{lem 4.1}, we control the full
penalization term
$\varepsilon^{-2}u_\varepsilon(1-|u_\varepsilon|^2)$ and obtain
time regularity.
We apply the compactness criterion of \cite{Sim} to the
extensions in \eqref{eq:mild-extension}, retaining the Wiener
processes and $t\mapsto t\wedge\tau_\varepsilon$ in the joint
compactness argument.
Using Lemma~\ref{prop:identification}, we pass to the limit
in the stopped equations and obtain
\eqref{eq:strong-integral}--\eqref{eq:strong-integral-u}
on the representation space.
In Lemma~\ref{prop:restart}, we use pathwise uniqueness
from Lemma~\ref{lem:unique} and the convergence criterion
in \cite{GK} to construct a local strong solution on
the original stochastic basis.
We apply Lemma~\ref{lem:terminal-trace} to obtain strong endpoint values,
then use Lemma~\ref{prop:restart} to continue the solution up to its
maximal time $\tau^*$.
To prove \eqref{eq: Thm1}, we apply
Lemma~\ref{prop:known-solution} to transfer the uniform
estimates to strong-solution intervals with a fixed gap
below the local $L^3$ threshold, and use the continuation
estimate \eqref{eq:s4c-restart-tail}.

\medskip

For $s\in(0,1)$ and a deterministic $T_0<\infty$, we write
\begin{equation}\label{eq:path-space}
 \mathscr Y_s(T_0)=C([0,T_0];H^s\times H^{1+s})
               \cap L^2(0,T_0;H^{1+s}\times H^{2+s}),
\end{equation}
with the  norm on $\mathscr Y_s(T_0)$ given by the  sum of the   norms
on the two component spaces.
Finally, we establish the approximation result:
\begin{theorem}\label{thm 2}
Under the assumptions of Theorem~\ref{thm 1}, take
$(v_{\varepsilon,0},u_{\varepsilon,0})=(v_0,u_0)$ and
$\mathcal W_i^\varepsilon=\mathcal W_i$, $i=1,2$.
Let $R_n\downarrow0$, $R_n\leq R_0$, be deterministic, and set
\begin{equation}\label{eq:tau-n}
 \tau_n=\inf\left\{t\in[0,\tau^*):
 \sup_{x_0\in\bar U}\int_{B_{R_n}(x_0)\cap U}
              (|v(t)|^3+|\D u(t)|^3)\,dx
                        \geq\frac{\delta^3}{8}\right\}\wedge n.
\end{equation}
Then the $\tau_n$ are increasing stopping times, $\tau_n<\tau^*$,
and $\tau_n\uparrow\tau^*$ a.s.
For every $n\geq1$ and $\kappa\in(0,1)$, there exists
$\varepsilon_0=\varepsilon_0(n,\kappa)>0$ such that
\begin{equation}\label{eq:survival}
 \mathbb P(\tau_\varepsilon^*\geq\tau_{\varepsilon,R_n}
                         \geq\tau_n)\geq1-\kappa,
 \qquad 0<\varepsilon\leq\varepsilon_0.
\end{equation}
Moreover, for each fixed $n\geq1$, $s\in(0,1)$ and $\eta>0$, we have, as
$\varepsilon\to0$,
\begin{equation}\label{eq:convergence-prob}
 \mathbb P\big(\|(v_\varepsilon-v,u_\varepsilon-u)\|
       _{\mathscr Y_s(\tau_n\wedge\tau_{\varepsilon,R_n})}>\eta\big)
 \longrightarrow0.
\end{equation}
Equation~\eqref{eq:survival} shows that this interval equals $[0,\tau_n]$
with probability tending to one.
\end{theorem}

To prove Theorem~\ref{thm 2}, we first use \eqref{eq: Thm1}
and strong continuity of $(v,u)$ to show that the stopping
times $\tau_n$ defined in \eqref{eq:tau-n} satisfy
$\tau_n<\tau^*$ almost surely.
Since the radii $R_n$ decrease and $n$
increase, we have $\tau_n\leq\tau_{n+1}$.
Applying \eqref{eq:uniform-small-ball}, we obtain uniform smallness
of the local $L^3$ integrals on compact time intervals before
$\tau^*$ as $R_n\to0$, and hence $\tau_n\uparrow\tau^*$.
For each fixed $n$, on $\{\tau_n>0\}$, it follows from the
definition of $\tau_n$ and continuity that
\[
 \sup_{0\leq t\leq\tau_n}\sup_{x_0\in\bar U}
 \int_{B_{R_n}(x_0)\cap U}
       \bigl(|v(t)|^3+|\D u(t)|^3\bigr)\,dx
 \leq \frac{\delta^3}{8}<\delta^3.
\]

We therefore apply Lemma~\ref{prop:known-solution}
on $[0,\tau_n]$ with $R=R_n$, $\mu=\delta^3/8$
and $T_0=n$.
Using estimates
\eqref{eq:stage-bound} and \eqref{4.4}, we obtain compactness in law of the extensions constructed as in
\eqref{eq:mild-extension}.
We apply Lemma~\ref{prop:identification} to identify the limiting equations
and then use pathwise uniqueness in Lemma~\ref{lem:unique} with the same
initial data and Wiener processes.
Using the strict gap and the uniformly vanishing constraint
defect $1-|u_\varepsilon|^2$, we then obtain, as
$\varepsilon\to0$,
$\mathbb P(\tau_{\varepsilon,R_n}<\tau_n)\to0$ and convergence
of the extensions in probability in $\mathscr Y_s(n)$ on
the original stochastic basis.
Since $\tau_{\varepsilon,R_n}\leq\tau_\varepsilon^*$,
we deduce \eqref{eq:survival} from the probability limit
and obtain \eqref{eq:convergence-prob} by restricting the
extensions to $[0,\tau_n\wedge\tau_{\varepsilon,R_n}]$.
Combining these conclusions with $\tau_n\uparrow\tau^*$,
we obtain all assertions of Theorem~\ref{thm 2}.

The paper is organized as follows. In Sections 2 and 3, we prove
the interior and boundary estimates for the   approximations up to $\tau_{\varepsilon,R}$.
In Section 4, we construct the maximal solution and prove
Theorems~\ref{thm 1} and \ref{thm 2}.

\medskip
\begin{samepage}
\noindent\textbf{Disclosure of AI assistance.}
The problem formulation and motivation, the literature search,
the formulation of the key results, and the proof strategy were
undertaken without input from AI. AI was subsequently used
 to assist with proof verification,
suggest improvements to the arguments in Section~4, and provide
suggestions for improving the style and presentation.
The authors have verified all proofs and take full responsibility
for the mathematical content of this paper.\par
\end{samepage}

\section{Analytic setting and a-priori interior estimates}

  To  verify the density formula \eqref{eq: W}, suppose  $|u|=1$.
At a fixed point, choose oriented orthonormal coordinates in which
$u=(0,0,1)$. Since $u\cdot\D_j u=0$, at this point
\[
 p=\D u=\begin{pmatrix}
 p_{11}&p_{12}&p_{13}\\
 p_{21}&p_{22}&p_{23}\\
 0&0&0
 \end{pmatrix}.
\]
  For  the last   term  in \eqref{eq: W}, we use the identity
  \[
 \big|p+p^T-(pu)\otimes u-u\otimes(pu)
                  -(\tr p)(I-u\otimes u)\big|^2
 =2\big((p_{11}-p_{22})^2+(p_{12}+p_{21})^2\big).
\]
  We calculate directly (cf. \cite{FH22}*{proof of Lemma~5.1}):
\begin{equation}\label{eq:density-decomposition}
 \begin{aligned}[t]
 &|p|^2=\tfrac12\big((\div u)^2+(u\cdot\curl u)^2\big)
       +|u\times\curl u|^2\\
 &\phantom{|p|^2={}}+\tfrac12\big((p_{11}-p_{22})^2+(p_{12}+p_{21})^2\big),\\
 &\tr(p^2)-(\div u)^2
       =\tfrac12\big((p_{11}-p_{22})^2+(p_{12}+p_{21})^2\big)\\
 &\phantom{\tr(p^2)-(\div u)^2={}}-\tfrac12\big((\div u)^2+(u\cdot\curl u)^2\big).
 \end{aligned}
\end{equation}
  Substituting  in \eqref{eq: density}, we find
\[
 \begin{aligned}
 &W_{\mathrm{OF}}(u,\D u)
 =\frac{2k_1-k_2-k_4}{4}(\div u)^2
   +\frac{k_2-k_4}{4}(u\cdot\curl u)^2\\
 &\phantom{W_{\mathrm{OF}}(u,\D u)={}}+\frac{k_3}{2}|u\times\curl u|^2
   +\frac{k_2+k_4}{4}\big((p_{11}-p_{22})^2+(p_{12}+p_{21})^2\big).
 \end{aligned}
\]
Splitting off $a|\D u|^2/2$ using \eqref{eq:density-decomposition}
yields \eqref{eq: W}.
For sphere-valued directors, this representation preserves the
elastic stress and the tangential molecular field.

For a fixed $u$, each expression being squared in \eqref{eq: W}
is linear in $p$. Since its coefficient is nonnegative, for bounded $u$
we have
\begin{equation}\label{eq: con}
 \begin{aligned}
 &\frac a2|p|^2\leq W(u,p)\leq C|p|^2,
 \qquad \forall p\in\R^{3\times3},\\
 &W_{p_i^kp_j^l}(u,p)\xi_i^k\xi_j^l\geq a|\xi|^2,
 \qquad\forall p,\xi\in\R^{3\times3}.
 \end{aligned}
\end{equation}
Here $C$ depends only on the Frank constants and
$\|u\|_{L^\infty(U)}$.

Fix a deterministic $T_0>0$. Let $H$ be a real separable Hilbert space
and let $X$ be a continuous adapted $H$-valued process on $[0,T_0]$
satisfying $dX(t)=A(t)\,dt+G(t)\,d\mathcal W(t)$.
For $\Gamma\in C^2(H;\R)$ and $0\leq s\leq T_0$, we apply It\^o's formula to obtain
\begin{equation}\label{eq: Ito}
\begin{aligned}[t]
 \Gamma(X(s))-\Gamma(X(0))&=\int_0^s\Gamma'(X(t))[A(t)]\,dt
       +\int_0^s\Gamma'(X(t))G(t)\,d\mathcal W(t)\\
 &\phantom{={}}+\frac12\int_0^s\Gamma''(X(t))[G(t),G(t)]\,dt.
\end{aligned}
\end{equation}Here $\mathcal W$ is a cylindrical Wiener process on $K$.
The processes $A(t)$ and $G(t)$ are predictable, with values in $H$
and $\HS(K,H)$, respectively. We write $\Gamma''(X(t))[G(t),G(t)]$ for
$\sum_j\Gamma''(X(t))[G(t)e_j,G(t)e_j]$, where $(e_j)$ is an
orthonormal basis of $K$. For real-valued noise, this sum has one term.
For the same $G$ and $\mathcal W$ and any stopping time $0\leq T\leq T_0$,
we use the Burkholder--Davis--Gundy inequality \cite{DW}:
\begin{equation}\label{eq:BDG}
 \E\sup_{0\leq s\leq T}
 \left\|\int_0^s G(t)\,d\mathcal W(t)\right\|_H^q
 \leq C(q)\E\left(\int_0^T\|G(t)\|_{\HS(K,H)}^2\,dt\right)^{q/2},
 \qquad q\geq1.
\end{equation}\par

Unless stated otherwise, the approximations start from fixed deterministic
initial data $(v_0,u_0)\in\XX$ and use $\mathcal W_i^\varepsilon=\mathcal W_i$.
For each fixed $\varepsilon>0$, we use the maximal pathwise
well-posedness result of \cite{FW}*{Theorem~1(i)--(iii)}.
Applying Proposition~\ref{prop:GL-local}, we obtain a maximal local strong
solution with maximal time $\tau_\varepsilon^*$ and increasing stopping
times $\tau_\varepsilon^k<\tau_\varepsilon^*$ satisfying
$\tau_\varepsilon^*=\sup_{k\geq1}\tau_\varepsilon^k$ almost surely.
On every interval $[0,\tau_\varepsilon^k]$, the paths satisfy
\[
 (v_\varepsilon,u_\varepsilon)
 \in C([0,\tau_\varepsilon^k];\VV\times\HN{2})
 \cap L^2(0,\tau_\varepsilon^k;D(A)\times\HN{3}).
\]

Fix a small universal constant $\delta>0$ and radii $0<R\leq R_0\leq1$,
and recall $\tau_{\varepsilon,R}$ from \eqref{eq: tau}.
For a fixed $R$, define $\tau_\varepsilon=\tau_{\varepsilon,R}$.
If the two quantities in \eqref{eq: tau} remain below $\delta^3$ and $3/4$,
respectively, for all $t<\tau_\varepsilon^*$, then
$\tau_\varepsilon=\tau_\varepsilon^*$.
Set
\[
 \tau_{\varepsilon,R}^k:=\tau_{\varepsilon,R}\wedge\tau_\varepsilon^k,
 \qquad
 \tau_{\varepsilon,R}=\sup_{k\geq1}\tau_{\varepsilon,R}^k
 \leq\tau_\varepsilon^*.
\]
The solution paths are adapted and continuous in $\VV\times\HN{2}$,
so each $\tau_{\varepsilon,R}^k$ is a stopping time, and hence so is
$\tau_{\varepsilon,R}$.

Since $(v_0,u_0)\in\XX$, we can choose $0<R\leq R_0$, independently
of $\varepsilon$, such that the local $L^3$ integral in \eqref{eq: tau}
is less than $\delta^3$ at $t=0$. As $|u_0|=1$, continuity gives
$\tau_{\varepsilon,R}>0$ almost surely, and for every
$0\leq t<\tau_{\varepsilon,R}$,
\begin{gather}
 \sup_{x_0\in\bar U}\int_{B_R(x_0)\cap U}
       (|v_\varepsilon(t)|^3+|\D u_\varepsilon(t)|^3)\,dx\leq\delta^3,
       \label{eq: L3}\\
 \|1-|u_\varepsilon(t)|^2\|_{L^\infty(U)}\leq3/4.
       \label{eq: |u|}
\end{gather}
In particular, $\tfrac12\leq|u_\varepsilon(t,x)|\leq\tfrac32$.
Let $T\leq T_0\wedge\tau_{\varepsilon,R}$ be a stopping time with
$T<\tau_\varepsilon^*$ a.s. We derive the estimates on
$[0,T\wedge\tau_{\varepsilon,R}^k]$ and then let $k\to\infty$.

Unless stated otherwise, $C$ may depend on the displayed parameters, $U$, the Frank constants, the coercivity constant
$a$, $\|h\|_{H^2(U)}$, the noise bounds $L_0,L_1$.
They are independent of $\varepsilon$ and $T$.

Write $\mathcal X_\varepsilon(t)=(v_\varepsilon(t),u_\varepsilon(t))$.
For a fixed $\varepsilon>0$ and $B_R=B_R(x_0)$, define
\begin{align*}
 &E_0(\mathcal X_\varepsilon(t);B_R)=\int_{B_R\cap U}\left(|v_\varepsilon|^2+|\D u_\varepsilon|^2
       +\frac{|1-|u_\varepsilon|^2|^2}{\varepsilon^2}\right)\,dx,\\
 &E_1(\mathcal X_\varepsilon(t); B_R)=\int_{B_R\cap U}\left(|\D v_\varepsilon|^2+|\D^2u_\varepsilon|^2
       +\frac{|\D|u_\varepsilon|^2|^2}{\varepsilon^2}\right)\,dx,\\
 &D_0(\mathcal X_\varepsilon(t); B_R)=\int_{B_R\cap U}\left(|\D v_\varepsilon|^2+|\D^2u_\varepsilon|^2
       +\frac{|\D|u_\varepsilon|^2|^2}{\varepsilon^2}
       +\frac{|1-|u_\varepsilon|^2|^2}{\varepsilon^4}\right)\,dx,\\
 &D_1(\mathcal X_\varepsilon(t); B_R)=\int_{B_R\cap U}\left(|\D^2v_\varepsilon|^2+|\D^3u_\varepsilon|^2
       +\frac{|\D^2|u_\varepsilon|^2|^2}{\varepsilon^2}
       +\frac{|\D|u_\varepsilon|^2|^2}{\varepsilon^4}\right)\,dx.
\end{align*}

\begin{lemma}\label{lem:D2 u}
Let $(v_\varepsilon,u_\varepsilon)$ be a strong solution to the system \eqref{eq:SGL1}-\eqref{eq: boundary 1} on its maximal interval $[0,\tau_\varepsilon^*)$ in $U$. For a bounded stopping time $T\leq\tau_{\varepsilon,R}$ with $T<\tau_\varepsilon^*$, $q \geq 1$, $B_{2R}(x) \subset\subset U$, and a predictable real-valued process $c_\varepsilon$, we have
\begin{align*}&\alabel{eq:D2 u}
\E\sup_{s\leq T}E_0(\mathcal X_\varepsilon(s);B_R)^q
   +\E\left(\int_0^T D_0(\mathcal X_\varepsilon(t);B_R)\,dt\right)^q
\\
&\leq{}C\E E_0(\mathcal X_\varepsilon(0);B_{2R})^q
   +\frac{C}{R^{2q}}\E\left(\int_0^T\int_{B_{2R}}
               (|v_\varepsilon|^2+|\D u_\varepsilon|^2)\,dxdt\right)^q
\\
&\phantom{\leq{}}+C\E\left(\int_0^T\int_{B_{2R}}
 \frac{|P_\varepsilon-c_\varepsilon(t)||v_\varepsilon|}{R}\,dxdt\right)^q\\
 &\phantom{\leq{}}+\frac{C}{R^{2q}}\E\left(\int_0^T
       (1+\|v_\varepsilon(t)\|_{L^2(U)}^2)\,dt\right)^q,
\end{align*}
where the constant $C$ is independent of $\varepsilon$.
\end{lemma}

\begin{proof}
Recall the It\^o-Stratonovich conversion formula (see, e.g., \cite{BHR14})
\begin{align*}
&\alabel{eq: Ito-S}
(u_\varepsilon\times h)\circ \W_2^\varepsilon=\frac12 (u_\varepsilon\times h)\times h \,dt+(u_\varepsilon\times h) \,\W_2^\varepsilon.
\end{align*}
Choose $\phi\in C_c^\infty(B_{2R}(x))$ with $0\leq\phi\leq1$   and apply
 \eqref{eq: Ito} to $\phi\D u_\varepsilon$:
\begin{align*}&\alabel{eq: D2 u ito}
\frac{1}{2}\int_U |\D u_\varepsilon(s)|^2\phi^2\,dx - \frac{1}{2}\int_U |\D u_{\varepsilon,0}|^2\phi^2\,dx
\\
&=\int_0^s\int_U \<\D u_\varepsilon, \D(-v_\varepsilon\cdot \D u_\varepsilon+H_\varepsilon(u_\varepsilon,\D u_\varepsilon)+\frac12
((u_\varepsilon\times h)\times h))\>\phi^2\,dxdt
\\
&\phantom{={}}+ \int_0^s\int_U\<\D u_\varepsilon,\D (u_\varepsilon\times h) \>\phi^2\,dx\W_2^\varepsilon
+ \frac12\int_0^s\int_U|\D(u_\varepsilon\times h)|^2\phi^2\,dxdt.
\end{align*}
We begin with the transport and molecular-field terms in \eqref{eq: D2 u ito}:
\begin{align*}&\alabel{eq: D2 u 1}
\int_0^s\int_U \<\D u_\varepsilon, \D(-v_\varepsilon\cdot \D u_\varepsilon+H_\varepsilon(u_\varepsilon,\D
u_\varepsilon))\>\phi^2\,dxdt
\\
&=\int_0^s\int_U\(
-\D_\gamma v_\varepsilon^j\D_\gamma u_\varepsilon^i \D_j u_\varepsilon^i
-\frac12v_\varepsilon\cdot \D|\D  u_\varepsilon|^2\right.\\
&\qquad \left.+
\D_\gamma u_\varepsilon^i\D_\gamma H_\varepsilon^i(u_\varepsilon,\D u_\varepsilon)\)\phi^2\,dxdt
\\
&\leq{}\int_0^s\int_U\D^2_{\gamma\beta} W_{p^i_\beta}(u_\varepsilon,\D u_\varepsilon )\D_\gamma u_\varepsilon^i\phi^2+\D_\gamma
\frac{u_\varepsilon^i(1-|u_\varepsilon|^2)}{\varepsilon^2}\D_\gamma u_\varepsilon^i\phi^2\,dxdt
\\
&\phantom{\leq{}}+C\int_0^s\int_U |\D W_{u}||\D u_\varepsilon|\phi^2+ |v_\varepsilon||\D u_\varepsilon||\D^2 u_\varepsilon|\phi^2\\
&\qquad +|v_\varepsilon||\D
u_\varepsilon|^2|\D \phi||\phi|\,dxdt.
\end{align*}
Applying \eqref{eq: con} to the first term on the right-hand side of \eqref{eq: D2 u 1}, we obtain
\begin{align*}
&\alabel{eq: D2 u 2}
    \int_U\D^2_{\gamma\beta} W_{p^i_\beta}(u_\varepsilon,\D u_\varepsilon )\D_\gamma u_\varepsilon^i\phi^2\,dx
    =- \int_U\D_\gamma W_{p^i_\beta}(u_\varepsilon,\D u_\varepsilon)\D_\beta\(\D_{\gamma}u^i_\varepsilon\phi^2\)\,dx
\\
&\leq{}-\int_U W_{p^i_\beta p^j_\zeta}(u_\varepsilon,\D u_\varepsilon)\D^2_{\gamma\beta} u^i_\varepsilon\D^2_{\gamma\zeta}
u^j_\varepsilon\phi^2\,dx
\\
&\phantom{\leq{}}+C\int_U |W_{pu}||\D u_\varepsilon||\D^2 u_\varepsilon|\phi^2+|\D W_{p}||\D u_\varepsilon||\D \phi||\phi|\,dx
\\
&\leq{}- \frac{3a}4\int_U|\D^2 u_\varepsilon|^2\phi^2\,dx+C \int_U|\D u_\varepsilon|^4\phi^2+|\D u_\varepsilon|^2 |\D\phi|^2\,dx.
\end{align*}
For the defect energy,  we apply  the scalar It\^o formula and  use  the identities
\begin{align*}&\alabel{eq: cross}
u_\varepsilon\cdot(u_\varepsilon\times h)=0,\qquad
|u_\varepsilon\times h|^2
 =-u_\varepsilon\cdot\big((u_\varepsilon\times h)\times h\big)
\end{align*}
  to obtain
\[
 d|u_\varepsilon|^2
 =2\langle u_\varepsilon,
       H_\varepsilon(u_\varepsilon,\D u_\varepsilon)
                      -v_\varepsilon\cdot\D u_\varepsilon\rangle\,dt.
\]
  We then apply the  chain rule   to $(1-|u_\varepsilon|^2)^2/(4\varepsilon^2)$:
\begin{align*}&\alabel{eq: 1-u ito}
\frac{1}{4\varepsilon^2}\int_U|1-|u_\varepsilon(s)|^2|^2\phi^2\,dx -\frac{1}{4\varepsilon^2}\int_U|1-|u_{\varepsilon,0}|^2|^2\phi^2\,dx
\\
&=-\int_0^s\int_U
 \left\langle\D_\beta W_{p_\beta}(u_\varepsilon,\D u_\varepsilon)
       -W_u-v_\varepsilon\cdot\D u_\varepsilon,
       \frac{u_\varepsilon(1-|u_\varepsilon|^2)}{\varepsilon^2}
 \right\rangle\phi^2\,dxdt\\
&\quad-\int_0^s\int_U
 \frac{|u_\varepsilon|^2|1-|u_\varepsilon|^2|^2}{\varepsilon^4}
                                      \phi^2\,dxdt
\\
&\leq{}-\frac18\int_0^s\int_U\frac{|1-|u_\varepsilon|^2|^2}{\varepsilon^4}\phi^2\,dxdt\\
&\qquad +C\int_0^s\int_U(|\D^2
u_\varepsilon|^2+|v_\varepsilon|^4+|\D u_\varepsilon|^4)\phi^2\,dxdt.
\end{align*}
It follows from \eqref{eq: 1-u ito} that
\begin{align*}&\alabel{eq: 1-u 1}
\int_U\frac{|1-|u_\varepsilon(s)|^2|^2}{\varepsilon^2}\phi^2\,dx+\int_0^s\int_U\frac{|1-|u_\varepsilon|^2|^2}{\varepsilon^4}\phi^2\,dxdt
\\
&\leq{} C \int_U\frac{|1-|u_{\varepsilon,0}|^2|^2}{\varepsilon^2}\phi^2\,dx+C\int_0^s\int_U(|\D^2 u_\varepsilon|^2+|v_\varepsilon|^4+|\D
u_\varepsilon|^4)\phi^2\,dxdt.
\end{align*}
Using Young's inequality and \eqref{eq: 1-u 1} to estimate the second term on the right-hand side of \eqref{eq: D2 u 1}, we obtain
 \begin{align*}&\alabel{eq: D2 u 3}
\int_0^s\int_U\D_\gamma u_\varepsilon^i \D_\gamma \frac{u_\varepsilon^i(1-|u_\varepsilon|^2)}{\varepsilon^2}\phi^2\,dxdt
\\
&=\int_0^s\int_U |\D u_\varepsilon|^2\frac{(1-|u_\varepsilon|^2)}{\varepsilon^2}\phi^2
-\frac12\frac{|\D |u_\varepsilon|^2|^2 }{\varepsilon^2}\phi^2\,dxdt
\\
&\leq{}-\frac12\int_0^s\int_U\frac{|\D   |u_\varepsilon|^2|^2}{\varepsilon^2}\phi^2\,dxdt\\
&\qquad +
\int_0^s\int_U\eta\frac{|1-|u_\varepsilon|^2|^2}{\varepsilon^4}\phi^2\,dxdt+C\int_0^s\int_U |\D u_\varepsilon|^4 \phi^2\,dxdt
\\
&\leq{}-\frac12\int_0^s\int_U\frac{|\D   |u_\varepsilon|^2|^2}{\varepsilon^2}\phi^2\,dxdt+\frac{a}4\int_0^s\int_U|\D^2
u_\varepsilon|^2\phi^2\,dxdt
\\
&\phantom{\leq{}}+C\int_U\frac{|1-|u_{\varepsilon,0}|^2|^2}{\varepsilon^2}\phi^2\,dx+C\int_0^s\int_U(|\D u_\varepsilon|^4+|v_\varepsilon|^4)\phi^2\,dxdt.
\end{align*}
  Since $\D\cdot v_\varepsilon = 0$, we apply  It\^o's formula and   integrate  by parts   to  obtain
\begin{align*}&\alabel{eq: Dv Ito}
\frac12\int_U |v_\varepsilon(s)|^2\phi^2\,dx
 -\frac12\int_U |v_{\varepsilon,0}|^2\phi^2\,dx\\
&={}\int_0^s\int_U\big\langle v_\varepsilon,
 \Delta v_\varepsilon-\div\mathcal T(u_\varepsilon)
 -(v_\varepsilon\cdot\D)v_\varepsilon-\D P_\varepsilon
 \big\rangle\phi^2\,dxdt\\
&\phantom{={}}+\int_0^s\int_U\langle v_\varepsilon,S(v_\varepsilon)\rangle
 \phi^2\,dx\W_1
 +\frac12\int_0^s\int_U|S(v_\varepsilon)|^2\phi^2\,dxdt\\
&\leq{}-\frac12\int_0^s\int_U|\D v_\varepsilon|^2\phi^2\,dxdt
 +C\int_0^s\int_U(|\D u_\varepsilon|^4+|v_\varepsilon|^4)
 \phi^2\,dxdt\\
&\phantom{\leq{}}+C\int_0^s\int_U|P_\varepsilon-c_\varepsilon(t)|
 |v_\varepsilon||\phi||\D\phi|\,dxdt\\
&\phantom{\leq{}}+C\int_0^s\int_U\bigl(|v_\varepsilon|^2|\D\phi|^2
 +|S(v_\varepsilon)|^2\phi^2\bigr)\,dxdt\\
&\phantom{\leq{}}+C\left|\int_0^s\int_U\langle v_\varepsilon,S(v_\varepsilon)\rangle
 \phi^2\,dx\W_1\right|.
\end{align*}
Let $\phi\in C^\infty_c(B_{2R})$ be a cut-off function. The ball
$B_{2R}$ can be covered by finitely many balls $\{B_R(y_i)\}_{i=1}^N$,
where $N$ is independent of $R$. Combining \eqref{eq: L3} with Young's
and Sobolev's inequalities, we obtain
\begin{align*}&\alabel{eq: loc L3}
 \int_{0}^{s}\int_{B_{2R}}(|v_\varepsilon|^4+|\D u_\varepsilon|^4+|\D u_\varepsilon|^2|h|^2)\phi^2\,dxdt
\\
&\leq{}    C\int_{0}^{s}\left(\int_{B_{2R}}|v_{\varepsilon}|^3+|\D u_{\varepsilon}|^3\;
dx\right)^\frac 23\left(\int_{B_{2R}} |v_\varepsilon\phi|^6+|\D u_\varepsilon\phi|^6+|h\phi|^6 \; dx\right)^\frac13\; dt
\\
&\leq{} C\delta^2   \int_{0}^{s} \int_{U } (|\D v_\varepsilon|^2+|\D^2 u_\varepsilon|^2+|\D
h|^2)\phi^2\;dxdt
\\
&\phantom{\leq{}}+C \int_{0}^{s} \int_{U} (|v_\varepsilon|^2+|\D u_\varepsilon|^2+|h|^2)|\D\phi|^2 \;dxdt
.
\end{align*}
Combining \eqref{eq: D2 u ito}--\eqref{eq: loc L3} for sufficiently small $\delta$,
using $\|h\|_{H^2(U)}\leq C$, and taking
the $q$th moment, we obtain
\begin{align*}&\alabel{eq:D2 u f}
 \E\sup_{s\leq T}\left[\int_U
 \left(|v_\varepsilon|^2+|\D u_\varepsilon|^2
 +\frac{|1-|u_\varepsilon|^2|^2}{\varepsilon^2}\right)(s)\phi^2\,dx\right]^q\\
 &+\E\left[\int_0^T\int_U
 \left(|\D v_\varepsilon|^2+|\D^2u_\varepsilon|^2
 +\frac{|\D|u_\varepsilon|^2|^2}{\varepsilon^2}
 +\frac{|1-|u_\varepsilon|^2|^2}{\varepsilon^4}\right)\phi^2\,dxdt\right]^q\\
 &\leq{}C\E E_0(\mathcal X_\varepsilon(0);B_{2R})^q\\
 &\phantom{\leq{}}+C\E\left(\int_0^T\int_U
 (|v_\varepsilon|^2+|\D u_\varepsilon|^2)
                         (\phi^2+|\D\phi|^2)\,dxdt\right)^q\\
 &\phantom{\leq{}}+C\E\left(\int_0^T\int_U
 |P_\varepsilon-c_\varepsilon(t)||v_\varepsilon||\D\phi||\phi|
                                                   \,dxdt\right)^q\\
 &\phantom{\leq{}}+C\E\left(\int_0^T
 (1+\|\D\phi\|_{L^\infty(U)}^2
                  +\|v_\varepsilon\|_{L^2(U)}^2)\,dt\right)^q\\
 &\phantom{\leq{}}+C\E\sup_{s\leq T}\left|\int_0^s\int_U
 \langle v_\varepsilon,S(v_\varepsilon)\rangle
                              \phi^2\,dx\W_1^\varepsilon\right|^q\\
 &\phantom{\leq{}}+C\E\sup_{s\leq T}\left|\int_0^s\int_U
 \langle\D u_\varepsilon,\D(u_\varepsilon\times h)\rangle
                              \phi^2\,dx\W_2^\varepsilon\right|^q.
\end{align*}
Write the two displayed martingales as $M_v,M_u$.
The squared norms of the two stochastic integrands satisfy
\[
\begin{aligned}
 \|(S(v_\varepsilon)\phi)^*(v_\varepsilon\phi)\|_K^2
 &\leq \|v_\varepsilon\phi\|_{L^2(U)}^2
          \|S(v_\varepsilon)\phi\|_{\HS(K,L^2(U))}^2,\\
 \left|\int_U\langle\D u_\varepsilon,
              \D(u_\varepsilon\times h)\rangle\phi^2\,dx\right|^2
 &\leq \|\D u_\varepsilon\phi\|_{L^2(U)}^2
          \|\D(u_\varepsilon\times h)\phi\|_{L^2(U)}^2.
\end{aligned}
\]

By \eqref{eq:BDG} and Young's inequality, we have, for every $\eta>0$,
\begin{align*}&\alabel{eq: D2 u 4}
 \E\sup_{s\leq T}|M_v(s)|^q+\E\sup_{s\leq T}|M_u(s)|^q\\
 &\leq{}\eta\E\sup_{s\leq T}\left(
       \|v_\varepsilon(s)\phi\|_{L^2(U)}^{2q}
       +\|\D u_\varepsilon(s)\phi\|_{L^2(U)}^{2q}\right)\\
 &\phantom{\leq{}}+C(q,\eta)\E\left(\int_0^T
          (1+\|v_\varepsilon\|_{L^2(U)}^2
             +\|\D u_\varepsilon\phi\|_{L^2(U)}^2)\,dt\right)^q.
\end{align*}
Let $\phi$ be a cut-off function such that $\phi =1$ in $B_{R}(x)$ and $|\D\phi|^2+|\D^2\phi|\leq CR^{-2}$ for any $R\leq 1$.
We choose $\eta$ in \eqref{eq: D2 u 4} small enough to absorb the
supremum terms.   Combining  \eqref{eq:D2 u f}, \eqref{eq: D2 u 4}
and \eqref{eq: loc L3},   and then using the bound on $\|h\|_{H^2(U)}$,   we obtain  \eqref{eq:D2 u}.
\end{proof}

\begin{lemma}\label{lem:D3 u}
Let $(v_\varepsilon,u_\varepsilon)$ be a strong solution to the system \eqref{eq:SGL1}-\eqref{eq: boundary 1} on its maximal interval $[0,\tau_\varepsilon^*)$ in $U$. For a bounded stopping time $T\leq\tau_{\varepsilon,R}$ with $T<\tau_\varepsilon^*$, $q \geq 1$, and $B_{2R}(x) \subset \subset U$, we have
\begin{align*}&\alabel{eq:D3 u}
 \E\sup_{s\leq T}E_1(\mathcal X_\varepsilon(s);B_R)^q
   +\E\left(\int_0^T D_1(\mathcal X_\varepsilon(t);B_R)\,dt\right)^q\\
 &\leq{}C\E E_1(\mathcal X_\varepsilon(0);B_{2R})^q\\
 &\phantom{\leq{}}+\frac{C}{R^{2q}}\E\left(\int_0^T\int_{B_{2R}}
 \left[|\D v_\varepsilon|^2+|\D^2u_\varepsilon|^2
       +\frac{|1-|u_\varepsilon|^2|^2}{\varepsilon^4}\right]dxdt\right)^q\\
 &\phantom{\leq{}}+\frac{C}{R^{4q}}\E\left(\int_0^T\int_{B_{2R}}
            (|v_\varepsilon|^2+|\D u_\varepsilon|^2)\,dxdt\right)^q\\
 &\phantom{\leq{}}+\frac{C}{R^{2q}}\E\left(\int_0^T
 \int_{B_{2R}}|P_\varepsilon-c_\varepsilon(t)|^2\,dxdt\right)^q\\
 &\phantom{\leq{}}+C\E\left(\int_0^T
       \left(1+\|\D S(v_\varepsilon(t))\|_{\HS(K,L^2(B_{2R}))}^2\right)\,dt\right)^q,
\end{align*}
where $C$ is a positive constant independent of $\varepsilon$, and $c_\varepsilon(t) \in \mathbb{R}$.
\end{lemma}
\begin{proof}
For simplicity, we omit the subscript $\varepsilon$ throughout this proof.
Choose $\phi\in C_c^\infty(B_{2R}(x))$ with $0\leq\phi\leq1$,
$\phi=1$ on $B_R(x)$ and $|\D\phi|^2+|\D^2\phi|\leq CR^{-2}$.
Applying \eqref{eq: Ito} to $\phi\D v$ and using
\eqref{eq:SGL1}, we obtain
\begin{align*}&\alabel{eq:D2 v Ito}
\frac{1}{2}\int_U|\D v (s)|^2\phi^2\,dx -\frac{1}{2}\int_U|\D v_0|^2\phi^2\,dx
\\
&=\int_0^s\int_U \<-\D_i(\D_i v \phi^2),-v  \cdot \D v +\Delta v  -\D P  -\div\mathcal T(u) \>\,dxdt
\\
&\phantom{={}}+ \int_0^s \int_U \<\D v,\D S(v)\>\phi^2\,dx \W_1+\frac {1}2  \int_0^s \int_U |\D S(v) |^2\phi^2\,dx dt
.
\end{align*}
For $v\in L^2(0,T;H^2(U))$, there exist smooth functions $v_m\in C^\infty(U)$ with $\D\cdot v_m=0$, such that $v_m\to v$ in
$L^2(0,T;H^2_{loc}(U))$ as $m\to\infty$. Then, integrating by parts and using Young's inequality, we have
\begin{align*}&\alabel{eq: D2 v 0}
-\int_0^s\int_U \<\D_i(\D_i v\phi^2),\Delta v-\D P\>\,dxdt
\\
&=-\lim_{m\to \infty}\int_0^s\int_U \<\D_i(\D_i v_m\phi^2),\Delta v-\D P\>\,dxdt
\\
&\leq{}-\lim_{m\to \infty}\int_0^s\int_U\<\D^2 v_m,\D^2 v\> \phi^2\,dxdt\\
&\qquad +\int_0^s\int_U\frac14  |\D^2 v|^2\phi^2+C|\D
v|^2|\D\phi|^2\,dxdt
\\
&\phantom{\leq{}}-\lim_{m\to \infty}\int_0^s\int_U \D^2_{ij}(\D_i v_m^j\phi^2)(P-c(t))\,dxdt
\\
&\leq{}-\frac12\int_0^s\int_U|\D^2 v |^2\phi^2\,dxdt
\\
&\phantom{\leq{}}+C\int_0^s\int_U (|P -c(t)|^2+|\D v |^2)(|\D \phi|^2+|\D^2 \phi||\phi|)\,dxdt.
\end{align*}
Using \eqref{eq: D2 v 0} and Young's inequality, we have
\begin{align*}&\alabel{eq: D2 v 1}
-\int_0^s\int_U \<\D\cdot\(\D v\phi^2
\),-v  \cdot \D v +\Delta v  -\D P  - \D_j (\D u^k    W_{p^k_j}(u,\D  u )) \>\,dxdt
\\
&\leq{}\int_0^s\int_U -\frac14|\D^2 v |^2\phi^2+C(|v |^2|\D v |^2 + |\D u |^2|\D^2 u |^2+|\D u|^6)\phi^2\,dxdt
\\
&\phantom{\leq{}}+C\int_0^s\int_U (|P -c(t)|^2+|\D v |^2)(|\D \phi|^2+|\D^2 \phi||\phi|)\,dxdt
.
\end{align*}
  To  estimate $\|\D^2 u\|_{L^2(U)}^2$, we apply  It\^o's formula, together with \eqref{eq:SGL3}, to
$\frac12\|\D^2 u\phi\|^2_{L^2(U)}$:
\begin{align*}&\alabel{eq: D3 u Ito}
\frac12\int_U|\D^2 u(s)|^2\phi^2\,dx -\frac12\int_U|\D^2 u_0|^2\phi^2\,dx
\\
&=-\int_0^s\int_U\<\D_i(\D^2_{ij} u\phi^2),\right.\\
&\qquad \left.\D_j\(-v\cdot \D u+\D_{\beta}W_{p_\beta}(u,\D u )-W_{u}(u,\D u ) \)\>\,dxdt
\\
&\phantom{={}}-\int_0^s\int_U\<\D_i(\D^2_{ij} u\phi^2),\D_j\frac{u (1-|u |^2)}{\varepsilon^2}
\>\,dxdt\\
&\qquad +\frac12\int^{s}_0\int_U|\D^2(u\times h)|^2\phi^2\,dxdt
\\
&\phantom{={}}+\frac12\int^{s}_0\int_U\<\D^2 u,\D^2((u\times h)\times h)\>\phi^2\,dxdt\\
&\qquad +\int^{s}_0\int_U\<\D^2 u,\D^2(u\times
h)\>\phi^2\,dx\W_2.
\end{align*}
We mollify inside the support of $\phi$,  integrate by parts, and then
 pass to the limit in $L^2_tH^3_{\rm loc}$.   Using the  polynomial structure
of $W$ in \eqref{eq: W} and Young's inequality, we obtain
\begin{align*}&\alabel{eq: D3 u 1}
-\int_0^s\int_U\<\D_{i}(\D^2_{ij} u\phi^2),\D_j\(-v\cdot \D u+\D_{\beta}W_{p_\beta}(u,\D u )-W_{u}(u,\D u )\) \>\,dxdt
\\
&\leq{}-\int_0^s\int_U\D^2_{ij}W_{p_\beta^m}(u,\D u ) \D^3_{ij\beta} u^m \phi^2\,dxdt
\\
&\phantom{\leq{}}+C\int_0^s\int_U(|\D^3 u|\phi^2+|\D^2 u||\D \phi||\phi|)(|\D v||\D u|+|v||\D^2 u|)\,dxdt
\\
&\phantom{\leq{}}+C\int_0^s\int_U
(|\D^3 u|\phi^2+|\D^2 u||\D \phi||\phi|)(|\D^2 u||\D u|+|\D u|^3)\,dxdt
\\
&\phantom{\leq{}}+C\int_0^s\int_U
(|\D^3 u||\D^2 u||\D \phi||\phi|)\,dxdt
\\
&\leq{}-\frac{a}2\int_0^s\int_U|\D^3 u|^2\phi^2\,dxdt+C\int_0^s\int_U|\D^2 u|^2|\D \phi|^2\,dxdt
\\
&\phantom{\leq{}}+C\int_0^s\int_U(|\D^2 u|^2|\D u|^2+|\D^2 u|^2|v|^2+|\D u|^2|\D v|^2+|\D u|^6)\phi^2\,dxdt
.
\end{align*}
Here we used
\begin{align*}
&-\D^2_{ij}W_{p_\beta^m}(u,\D u ) \D^3_{ij\beta} u^m\\&=-\D_{j}\Big(W_{p_\beta^mp_\gamma^n}(u,\D u
)\D^2_{i\gamma}u^n+W_{p_\beta^mu^n}(u,\D u )\D_{i}u^n\Big)\D^3_{ij\beta} u^m
\\
&\leq{}-W_{p_\beta^mp_\gamma^n}(u,\D u )\D^3_{ij\gamma}u^n\D^3_{ij\beta} u^m+C\(|\D u||\D^2 u|+|\D u|^3\)|\D^3 u|.
\end{align*}
To control the penalization term on the right-hand side of \eqref{eq: D3 u Ito}, we use the identity
\begin{align*}
&\frac12\D_\beta\Delta|u |^2 =u ^i\D_\beta\Delta u ^i + \D_\beta|\D u |^2+\D_\beta u^i \Delta u^i.
\end{align*}
Integrating  by parts and  using Young's inequality, we obtain
\begin{align*}&\alabel{eq: D3 u 3}
-\int_U\<\D_i(\D^2_{ij} u\phi^2),\D_j\frac{u (1-|u |^2)}{\varepsilon^2}
\>\,dx
\\
&=-\int_U(\D_{j}\Delta u^\alpha\phi^2+2\D^2_{ji}u^\alpha\D_{i}\phi\phi) \\
&\qquad \(u ^\alpha\D_{j}\frac{(1-|u
|^2)}{\varepsilon^2}+\D_{j}u ^\alpha\frac{(1-|u |^2)}{\varepsilon^2}\)\,dx
\\
&\leq{}-\int_U\D_j\Delta u ^\alpha u ^\alpha\D_{j}\frac{(1-|u |^2)}{\varepsilon^2}\phi^2\,dx+C\int_U|\D^3 u||\D
u|\frac{|1-|u |^2|}{\varepsilon^2}\phi^2\,dx
\\
&\phantom{\leq{}}+C\int_U|\D^2 u||\D\phi||\phi|\left(\frac{|\D|u |^2|}{\varepsilon^2}+|\D u|\frac{|1-|u |^2|}{\varepsilon^2}\right)\,dx
\\
&\leq{}-\int_U\D_j\left(\frac{1-|u |^2}{\varepsilon^2}\right)\left(\frac{1}{2}\D_j\Delta|u |^2-\D_j|\D u
|^2-\D_j u \cdot \Delta u \right)\phi^2\,dx
\\
&\phantom{\leq{}}+\int_U\(\eta\frac{|\D|u |^2|^2}{\varepsilon^4}+\frac{a}8|\D^3 u|^2\)\phi^2\,dx\\
&\qquad +C\int_U|\D u|^2\frac{|1-|u
|^2|^2}{\varepsilon^4} \phi^2+|\D^2 u|^2|\D\phi|^2\,dx
\\
&\leq{}-\frac12\int_U\frac{|\D^2|u |^2|^2}{\varepsilon^2}\phi^2\,dx+\int_U\(2\eta\frac{|\D|u
|^2|^2}{\varepsilon^4}+\frac{a}8|\D^3 u|^2\)\phi^2\,dx
\\
&\phantom{\leq{}}+C\int_U|\D u|^2\(|\D^2 u|^2+\frac{|1-|u |^2|^2}{\varepsilon^4}\) \phi^2+(|\D^2 u|^2+|\D u|^4)|\D\phi|^2\,dx
.
\end{align*}
Here $\eta$ is a small constant to be chosen later.
Put $F_\varepsilon=H_\varepsilon(u,\D u)-(v\cdot\D)u$.
Using \eqref{eq: cross}, we obtain
$d|u|^2=2\langle u,F_\varepsilon\rangle\,dt$.
  We apply the  chain rule   to  the squared norm of $\phi\D|u|^2$:

\begin{align*}
&\int_U\frac{|\D|u(s)|^2|^2}{4\varepsilon^2}\phi^2\,dx-\int_U\frac{|\D|u_0|^2|^2}{4\varepsilon^2}\phi^2\,dx
\\
 &=\int_0^s\int_U\frac{\D_\alpha|u|^2}{\varepsilon^2}
           \D_\alpha\langle u,F_\varepsilon\rangle\phi^2\,dxdt\\
 &=\int_0^s\int_U\frac{\D_\alpha|u|^2}{\varepsilon^2}
 \bigl(\langle\D_\alpha u,F_\varepsilon\rangle
       +\langle u,\D_\alpha F_\varepsilon\rangle\bigr)\phi^2\,dxdt\\
 &\leq{}-\frac18\int_0^s\int_U\frac{|\D|u|^2|^2}{\varepsilon^4}\phi^2\,dxdt
+C\int_0^s\int_U\(|\D^3 u|^2+(|\D^2 u|^2+|\D u|^4)|v|^2\)\phi^2\,dxdt
\\
&\phantom{\leq{}}+C\int_0^s\int_U|\D u|^2\(|\D v|^2+|\D^2 u|^2+|\D
u|^4+\frac{|1-|u|^2|^2}{\varepsilon^4}\)\phi^2\,dxdt.
\end{align*}
This implies that
\begin{align*}&\alabel{D u ep2}
\int_U\frac{|\D|u(s)|^2|^2}{\varepsilon^2}\phi^2\,dx
 +\int_0^s\int_U\frac{|\D|u|^2|^2}{\varepsilon^4}\phi^2\,dxdt\\
 &\leq{}C\int_U\frac{|\D|u_0|^2|^2}{\varepsilon^2}\phi^2\,dx
 +C\int_0^s\int_U\bigl(|\D^3u|^2
       +( |\D^2u|^2+|\D u|^4)|v|^2\bigr)\phi^2\,dxdt\\
 &\phantom{\leq{}}+C\int_0^s\int_U|\D u|^2
 \left(|\D v|^2+|\D^2u|^2+|\D u|^4
       +\frac{|1-|u|^2|^2}{\varepsilon^4}\right)\phi^2\,dxdt.
\end{align*}
Applying \eqref{D u ep2} to \eqref{eq: D3 u 3} with a sufficiently small $\eta$, we obtain
\begin{align*}&\alabel{eq: D3 u 4}
\int_0^s\int_U\D^2_{\beta\gamma}u^i \D^2_{\beta\gamma}\frac{u ^i(1-|u |^2)}{\varepsilon^2}\phi^2\,dxdt
\\
&\leq{}C\int_U\frac{|\D|u_0|^2|^2}{\varepsilon^2}\phi^2\,dx
+\int_0^s\int_U\left(-\frac{|\D^2|u|^2|^2}{2\varepsilon^2}
 +\frac a4|\D^3u|^2\right)\phi^2\,dxdt
\\
&\phantom{\leq{}}+C\int_0^s\int_U|\D u|^2\(|\D v|^2+|\D^2 u|^2+|\D u|^4+\frac{|1-|u|^2|^2}{\varepsilon^4}\)\phi^2\,dxdt
\\
&\phantom{\leq{}}+C\int_0^s\int_U(|\D^2u|^2+|\D u|^4)(|v|^2\phi^2+|\D\phi|^2)\,dxdt
.
\end{align*}
Note that
\begin{align*}
&\int_U |\D u|^6\phi^2\,dx\leq C\int_U |\D u |^2|\D^2 u |^2\phi^2+|\D u|^4|\D\phi|^2\,dx,
\end{align*}
and
\begin{align*}
&\int_U |\D u|^4|v|^2\phi^2\,dx=-\int_U u^i \D_\beta (\D_\beta u^i|v|^2|\D u|^2\phi^2)\,dx
\\
&\leq{}\frac12 \int_U |\D u|^4|v|^2\phi^2\,dx+  C\int_U (|\D u|^2|\D v|^2+|v|^2|\D^2 u|^2)\phi^2+|\D u|^2|v|^2|\D\phi|^2\,dx.
\end{align*}
It follows from \eqref {eq: L3} and the argument in \eqref{eq: loc L3} that
\begin{align*}&\alabel{eq: loc L3 2}
\int_{B_{2R}}(|v|^2+|\D u|^2)\(|\D v|^2+|\D^2 u|^2+\frac{|1-|u|^2|^2}{\varepsilon^4}\)\phi^2\,dx
\\
&\leq{}C \left(\int_{B_{2R}} |v|^3+|\D u|^3\; dx\right)^\frac
23\\
&\qquad \left(\int_{B_{2R}} |\D v \phi|^6+|\D^2 u \phi|^6+\frac{(|1-|u|^2|\phi)^6}{\varepsilon^{12}} \; dx\right)^\frac13
\\
&\leq{}C\delta^2  \int_{U} (|\D^2 v|^2+|\D^3 u|^2+\frac{|\D|u|^2|^2}{\varepsilon^{4}})\phi^2  \;dx
\\
&\phantom{\leq{}}+C   \int_{U} (|\D v|^2+|\D^2 u|^2+\frac{|1-|u|^2|^2}{\varepsilon^{4}})|\D\phi|^2\;dx
.
\end{align*}
Since $\operatorname{supp}\phi\subset B_{2R}$ and $h\in H^2(U)$,
we have
\[
 \begin{aligned}
 &\|\phi\D S(v)\|_{\HS(K,L^2(U))}^2
 \leq \|\D S(v)\|_{\HS(K,L^2(B_{2R}))}^2,\\
 &\|h\|_{L^\infty(U)}+\|\D h\|_{L^3(U)}+\|\D^2h\|_{L^2(U)}
 \leq C.
 \end{aligned}
\]
Moreover, by Sobolev's inequality,
\begin{align*}&\alabel{eq: h}
 \int_U|\D u|^2|\D h|^2\phi^2\,dx
   \leq\|\D h\|_{L^3(U)}^2\|\phi\D u\|_{L^6(U)}^2\\
 &\leq{}C\int_U\bigl(|\D^2u|^2\phi^2
                         +|\D u|^2|\D\phi|^2\bigr)\,dx.
\end{align*}
In view of \eqref{eq:D2 v Ito}--\eqref{eq: D3 u 3} and
\eqref{D u ep2}--\eqref{eq: loc L3 2}, we use these noise bounds
and the bounds on $\phi$. Estimating the fourth powers by Sobolev's
inequality on $B_{2R}$ as in \eqref{eq: loc L3}, we obtain, for
sufficiently small $\delta$,
\begin{align*}&\alabel{eq:D3 u f}
 \E\sup_{s\leq T}\left[\int_U
 \left(|\D v|^2+|\D^2u|^2
 +\frac{|\D|u|^2|^2}{\varepsilon^2}\right)(s)\phi^2\,dx\right]^q\\
 &+\E\left[\int_0^T\int_U
 \left(|\D^2v|^2+|\D^3u|^2
 +\frac{|\D^2|u|^2|^2}{\varepsilon^2}
 +\frac{|\D|u|^2|^2}{\varepsilon^4}\right)\phi^2\,dxdt\right]^q\\
 &\leq{}C\E E_1(\mathcal X_\varepsilon(0);B_{2R})^q\\
 &\phantom{\leq{}}+\frac{C}{R^{2q}}\E\left[\int_0^T\int_{B_{2R}}
 \left(|\D v|^2+|\D^2u|^2+|P-c(t)|^2
       +\frac{|1-|u|^2|^2}{\varepsilon^4}\right)\,dxdt\right]^q\\
 &\phantom{\leq{}}+\frac{C}{R^{4q}}\E\left[\int_0^T\int_{B_{2R}}
             (|v|^2+|\D u|^2)\,dxdt\right]^q\\
 &\phantom{\leq{}}+C\E\left[\int_0^T
       \left(1+\|\D S(v)\|_{\HS(K,L^2(B_{2R}))}^2\right)\,dt\right]^q\\
 &\phantom{\leq{}}+C\E\sup_{s\leq T}\left|\int_0^s\int_U
       \langle\D v,\D S(v)\rangle\phi^2\,dx\W_1\right|^q\\
 &\phantom{\leq{}}+C\E\sup_{s\leq T}\left|\int_0^s\int_U
       \langle\D^2u,\D^2(u\times h)\rangle\phi^2\,dx\W_2\right|^q.
\end{align*}
  Using the same noise bounds, we apply the  Burkholder--Davis--Gundy inequality
and Young's inequality   to the martingale terms:
\begin{align*}&\alabel{eq: D3 u 2}
 \E\sup_{s\leq T}\left|\int_0^s\int_U
       \langle\D v,\D S(v)\rangle\phi^2\,dx\W_1\right|^q\\
 &+\E\sup_{s\leq T}\left|\int_0^s\int_U
       \langle\D^2u,\D^2(u\times h)\rangle\phi^2\,dx\W_2\right|^q\\
 &\leq{}\eta\E\sup_{s\leq T}\left[\int_U
                (|\D v(s)|^2+|\D^2u(s)|^2)\phi^2\,dx\right]^q\\
 &\phantom{\leq{}}+C(q,\eta)\E\left(\int_0^T
       \left(1+\|\D S(v)\|_{\HS(K,L^2(B_{2R}))}^2\right)\,dt\right)^q\\
 &\phantom{\leq{}}+C(q,\eta)\E\left(\int_0^T\int_U
 \bigl[|\D^2u|^2\phi^2+|\D u|^2(\phi^2+|\D\phi|^2)\bigr]
                                                   \,dxdt\right)^q.
\end{align*}
For $R\leq1$, the last integral is bounded by the $R^{-2}$ and
$R^{-4}$ remainders in \eqref{eq:D3 u f}. We choose $\eta$ small
enough to absorb the supremum terms and obtain \eqref{eq:D3 u}.
\end{proof}

\section{Boundary estimates}
In this section, we derive uniform boundary estimates, extending the
interior estimates established in the previous section. We use the
standard procedure of flattening the boundary (see \cite{Eva}).

For the bounded $C^3$ domain $U$, we choose a finite boundary atlas
with open chart sets, $C^3$ coordinate maps $\Phi^k$, inverses
$\Psi^k$, and an interior set $U_0$, such that
\[
 U_k\Subset V_k,\qquad k=1,\ldots,K,\qquad U_0\Subset U.
\]
The sets $U_0,U_1,\ldots,U_K$ cover $\overline U$, and the  maps send
$V_k\cap U$ into a half-ball and $V_k\cap\partial U$ into its flat boundary.

Fix $x_0\in\partial U$. After a translation and a rotation, we write
\[
 x_3=\gamma(x_1,x_2),\qquad
 \gamma\in C^3,\quad\gamma(0)=\D\gamma(0)=0.
\]
Define
\begin{equation}\label{eq: xy}
 y_1=x_1,\qquad y_2=x_2,\qquad
 y_3=x_3-\gamma(x_1,x_2),\qquad x=\Psi(y)=\Phi^{-1}(y).
\end{equation}
We take $\Phi(V\cap U)=B^+_{2\rho}=B_{2\rho}\cap\{y_3>0\}$
for sufficiently small $\|\D\gamma\|_{L^\infty(B_{2\rho})}$,
with the required smallness to be specified below.
We extend $\gamma$ independently of $y_3$, so
$\partial_{y_3}\gamma=0$. Applying the chain rule, we obtain
\[
 \partial_{x_i}=\partial_{y_i}-(\partial_{y_i}\gamma)\partial_{y_3},
 \qquad
 \Delta_x=\Delta_y-2\D\gamma\cdot\D\partial_{y_3}
       +|\D\gamma|^2\partial_{y_3y_3}^2
       -(\Delta\gamma)\partial_{y_3}.
\]
Here and in the transformed equations below, the unmarked spatial
operators act on $y$. For $y\in B^+_{2\rho}$, we define
\begin{equation}\label{u(y)}
 (\tilde v_\varepsilon,\tilde u_\varepsilon)(t,y)
 =(v_\varepsilon,u_\varepsilon)(t,\Psi(y)),\qquad
 (\tilde P_\varepsilon,\tilde h)=(P_\varepsilon,h)\circ\Psi.
\end{equation}
We write $S(\tilde v_\varepsilon)=S(v_\varepsilon)\circ\Psi$.
All derivatives of $\tilde W$ below denote the corresponding
$u$- and $p$-derivatives of $W$, evaluated at
\[
 \left(\tilde u_\varepsilon,
 (\D_y-\D_y\gamma\,\partial_{y_3})\tilde u_\varepsilon\right).
\]
Then \eqref{eq:SGL1}--\eqref{eq:SGL3} become
\begin{align}
 &\begin{aligned}[t]
 d\tilde v_\varepsilon^i
 &=\left(\Delta\tilde v_\varepsilon^i
   -2\D\gamma\cdot\D\partial_{y_3}\tilde v_\varepsilon^i
   +|\D\gamma|^2\partial_{y_3y_3}^2\tilde v_\varepsilon^i
   -\Delta\gamma\,\partial_{y_3}\tilde v_\varepsilon^i\right)dt\\
 &\quad-\left(\partial_{y_i}\tilde P_\varepsilon
   -\partial_{y_i}\gamma\,\partial_{y_3}\tilde P_\varepsilon\right)dt
   +S^i(\tilde v_\varepsilon)\,\W_1^\varepsilon\\
 &\quad-(\partial_{y_j}-\partial_{y_j}\gamma\,\partial_{y_3})
   \left[\tilde v_\varepsilon^j\tilde v_\varepsilon^i
   +\left(\partial_{y_i}\tilde u_\varepsilon^k
   -\partial_{y_i}\gamma\,\partial_{y_3}\tilde u_\varepsilon^k\right)
   \tilde W_{p_j^k}\right]dt,
 \end{aligned}\label{eq:SGLR1}\\
 &\D\cdot\tilde v_\varepsilon
 =\partial_{y_1}\gamma\,\partial_{y_3}\tilde v_\varepsilon^1
   +\partial_{y_2}\gamma\,\partial_{y_3}\tilde v_\varepsilon^2,
   \label{eq:SGLR2}\\
 &\begin{aligned}[t]
 d\tilde u_\varepsilon^i
 &=\left(\partial_{y_my_n}^2\tilde u_\varepsilon^j
   -\partial_{y_m}\gamma\,\partial_{y_3y_n}^2\tilde u_\varepsilon^j
   -\partial_{y_n}\gamma\,\partial_{y_3y_m}^2\tilde u_\varepsilon^j
   \right.\\
 &\qquad\left.-\partial_{y_my_n}^2\gamma\,\partial_{y_3}\tilde u_\varepsilon^j
   +\partial_{y_m}\gamma\,\partial_{y_n}\gamma\,
   \partial_{y_3y_3}^2\tilde u_\varepsilon^j\right)
   \tilde W_{p_m^ip_n^j}\,dt\\
 &\quad+\left[\left(\partial_{y_m}\tilde u_\varepsilon^j
   -\partial_{y_m}\gamma\,\partial_{y_3}\tilde u_\varepsilon^j\right)
   \tilde W_{p_m^iu^j}-\tilde W_{u^i}\right]dt\\
 &\quad+\left[-\tilde v_\varepsilon^j
   \left(\partial_{y_j}\tilde u_\varepsilon^i
   -\partial_{y_j}\gamma\,\partial_{y_3}\tilde u_\varepsilon^i\right)
   +\frac{\tilde u_\varepsilon^i(1-|\tilde u_\varepsilon|^2)}{\varepsilon^2}
   \right]dt
   +(\tilde u_\varepsilon\times\tilde h)^i\circ\W_2^\varepsilon.
 \end{aligned}\label{eq:SGLR3}
\end{align}
The initial and boundary conditions become
\begin{align}
 &(\tilde v_\varepsilon,\tilde u_\varepsilon)(0)
   =(\tilde v_{\varepsilon,0},\tilde u_{\varepsilon,0}),
   \label{eq: R intial}\\
 &\tilde v_\varepsilon=0,\qquad
 \partial_{y_3}\tilde u_\varepsilon
   =\sum_{k=1}^2\theta_k\partial_{y_k}\tilde u_\varepsilon
   \quad\text{on }B_{2\rho}\cap\{y_3=0\},
   \label{eq: R bdry}
\end{align}
where
\[
 \theta_k=\frac{\partial_{y_k}\gamma}{1+|\D\gamma|^2},
 \qquad |\theta_k|\leq|\D\gamma|,\qquad
 \mathcal N=\partial_{y_3}-\sum_{k=1}^2\theta_k\partial_{y_k}.
\]
Thus $\mathcal N\tilde u_\varepsilon=0$.
For $x_0\in\partial U$, choose $R_0$ small enough that
$B_{2R}(x_0)\cap U$ lies in the chart for $0<R\leq R_0$.
Choose a cut-off function
 $\tilde\varphi\in C_c^\infty(B_{2R}(x_0))$
with $0\leq\tilde\varphi\leq1$, $\tilde\varphi=1$ on $B_R(x_0)$ and
$|\D_x\tilde\varphi|^2+|\D_x^2\tilde\varphi|\leq CR^{-2}$.
In the chart, put $\varphi=\tilde\varphi\circ\Psi$, which vanishes
near the curved boundary of $B_{2\rho}^+$ and satisfies the same
derivative bound, up to the fixed chart constants.
\begin{lemma}\label{lem:D2 u bd}
Let $(v_\varepsilon,u_\varepsilon)$ be a strong solution of
\eqref{eq:SGL1}--\eqref{eq: boundary 1} on $[0,T]$ in $U$, where
$T\leq\tau_{\varepsilon,R}$ is a bounded stopping time.
For $x\in\partial U$ and $q\geq1$, with $B_R=B_R(x)$, we have that
\begin{align*}&\alabel{eq:D2 u bd}
 \E\sup_{s\leq T}E_0(\mathcal X_\varepsilon(s);B_R)^q
  +\E\left(\int_0^T D_0(\mathcal X_\varepsilon(t);B_R)\,dt\right)^q\\
 &\leq C\E E_0(\mathcal X_\varepsilon(0);B_{2R})^q\\
        &\quad+ \frac{C}{R^{2q}} \mathbb{E} \left( \int_0^{T} \int_{B_{2R}\cap U} (|v_\varepsilon|^2 + |\D u_\varepsilon|^2) \, dxdt \right)^q \\
        &\quad+ C \mathbb{E} \left( \int_0^{T} \int_{B_{2R}\cap U}
          \frac{|P_\varepsilon-c_\varepsilon(t)||v_\varepsilon|}{R}\,dxdt \right)^q \\
        &\quad+C\E\left(\int_0^T
          \|S(v_\varepsilon(t))\|_{\HS(K,L^2(B_{2R}\cap U))}^2\,dt\right)^q
          +\frac{C}{R^{2q}}\E T^q,
    \end{align*}
    where the constant $C$ is independent of $\varepsilon$.
\end{lemma}

\begin{proof}For simplicity, we omit the subscript $\varepsilon$ throughout the proof   and  set\begin{align*}&\alabel{eq w}
z = \mathcal N\tilde u.
\end{align*}
Applying It\^o's formula to $|z|^2$, using \eqref{eq:SGLR3} and integrating by parts, we obtain
\begin{align*}&\alabel{eq: Dn u}
\frac12\int_{B_{2\rho}^+}|z (s)|^2\varphi^2\,dy-\frac12\int_{B_{2\rho}^+}|z (0)|^2\varphi^2\,dy
\\
&\leq \int_0^{s}\int_{B_{2\rho}^+}\<z,\mathcal N\(\tilde W_{p_mp_n^j}\p^2_{y_my_n}\tilde u^j\)\> \varphi^2\,dydt
\\
&\quad+\frac{a}{4}\int_0^s\int_{B_{2\rho}^+}\left|\D z\right
|^2\varphi^2\,dydt+C\int_0^s\int_{B_{2\rho}^+}|\D\gamma|^2|\p_{y_3}\D\tilde  u|^2\varphi^2\,dydt
\\
&\quad+C\int_0^s\int_{B_{2\rho}^+}\(|\tilde v|^2|\D \tilde u|^2+|\D \tilde u|^4+|\D \tilde u|^2+|\D \tilde h|^2\)\varphi^2+|\D
\tilde u|^2|\D\varphi|^2\,dydt
\\
&\quad-\int_0^s\int_{B_{2\rho}^+}\frac{|z\cdot \tilde u|^2}{\varepsilon^2}\varphi^2\,dydt+C\int_0^s\int_{B_{2\rho}^+}|\D \tilde
u|^2\frac{|1- |\tilde u |^2|}{\varepsilon^2}\varphi^2\,dydt
\\
&\quad+\frac12\int_0^s\int_{B_{2\rho}^+} \<z,\mathcal N((\tilde u\times
\tilde h)\times \tilde h)\>\varphi^2 \,dydt
\\
&\quad+C\left|\int_0^s\int_{B_{2\rho}^+}\<z,\mathcal N(\tilde u\times\tilde
h)\>\varphi^2\,dy\W_2\right|.
\end{align*}
  It follows from integration by parts, \eqref{eq: con} and the boundary condition \eqref{eq: R bdry} that
\begin{align*}&\alabel{eq: Dn u 1}
\int_{B_{2\rho}^+}\<z,\mathcal N\(\tilde W_{p^i_mp_n^j}\p^2_{y_my_n}\tilde u^j\)\>
\varphi^2\,dy
\\
&\leq -\int_{B_{2\rho}^+}\tilde W_{p^i_mp_n^j}  \p_{y_m}z^i\p_{y_n}z^j\varphi^2\,dy
\\
&\quad+C\int_{B_{2\rho}^+}|\D \tilde W_{pp}||\D^2 \tilde u||\D \tilde u|\varphi^2 \,dy
+C \int_{B_{2\rho}^+}|z||\D z||\D\(\tilde W_{pp}\varphi^2\)|  \,dy
\\
&\quad+C\int_{B_{2\rho}^+}\bigl(|\D^2\tilde u||\D\tilde u|
                         +|\D\tilde u|^2\bigr)\varphi^2\,dy
\\
&\leq -\frac{a}{2}\int_{B_{2\rho}^+} |\D z|^2\varphi^2\,dy+\eta \int_{B_{2\rho}^+}\sum_{m,n=1}^2|\p^2_{y_my_n}  \tilde u
|^2 \varphi^2\,dy
\\
&\quad+C(a,\eta)\int_{B_{2\rho}^+}
 \bigl[(|\D\tilde u|^4+|\D\tilde u|^2)\varphi^2
            +|\D\tilde u|^2|\D\varphi|^2\bigr]\,dy .
\end{align*}
For the second inequality, $\partial_{y_3}\tilde u=z+\theta_k\partial_{y_k}\tilde u$
implies $|\D^2\tilde u|\le C(|\D z|+\sum_{k,l=1}^2
|\partial^2_{y_ky_l}\tilde u|+|\D\tilde u|)$.
Young's inequality bounds the mixed product by small multiples of the
normal and tangential squares and a quadratic remainder.
Combining \eqref{eq: Dn u 1} and \eqref{eq: Dn u}, taking the time
supremum and using $|\D\tilde u|^4\leq|\D\tilde u|^6+|\D\tilde u|^2$, we obtain
\begin{align*}&\alabel{eq: Dn u 3}
 \sup_{0\leq s\leq T} \int_{B_{2\rho}^+} |z
(s)|^2\varphi^2\,dy
+\int_0^{T}\int_{B_{2\rho}^+}\left(|\D z|^2+\frac{|z\cdot \tilde u |^2}{\varepsilon^2}\right)\varphi^2\,dydt
\\
&\leq C\int_{B_{2\rho}^+} |\D \tilde u_{0}|^2\varphi^2\,dy\\
&\quad+\int_0^{T}\int_{B_{2\rho}^+}C|\D\gamma|^2 |\p_{y_3}\D\tilde
u|^2\varphi^2+\eta\sum_{m,n=1}^2|\p^2_{y_my_n}  \tilde u |^2 \varphi^2\,dydt
\\
&\quad+C\int_0^{T}\int_{B_{2\rho}^+}\begin{aligned}[t]&(|\D\tilde u |^2|\tilde v |^2+|\D\tilde u |^6+|\D\tilde u |^2+|\D\tilde  u
|^2\frac{|1-|\tilde u |^2|}{\varepsilon^2}+|\D \tilde  h|^2)\varphi^2\\&\quad +|\D\tilde u |^2|\D \varphi|^2\,dydt\end{aligned}
\\
&\quad+C\sup_{0\leq s\leq T} \left|\int_0^s\int_{B_{2\rho}^+}\<z,\mathcal N(\tilde u\times \tilde h)\>\varphi^2\,dy\W_2\right|.
\end{align*}
Before we apply this last pointwise bound, the same estimate holds with the
quartic remainder $|\D\tilde u|^4$ in place of $|\D\tilde u|^6$.
We retain that sharper form when closing the lower-order estimate below.
Write $A_{mn}^{ij}=J_{\alpha m}J_{\beta n}\tilde W_{p_\alpha^i p_\beta^j}$,
where $J_{\alpha m}=\delta_{\alpha m}-(\partial_{y_\alpha}\gamma)\delta_{m3}$.
Thus $A_{mn}^{ij}\partial^2_{y_my_n}\tilde u^j$ is the transformed
principal term and $|\D A|\le C(1+|\D\tilde u|)$.
It follows from It\^o's lemma, \eqref{eq:SGLR3},
integration by parts and Young's inequality that
\begin{align*} &\alabel{eq: DT u}
\frac12\sum_{k=1}^2\int_{B_{2\rho}^+}|\p_{y_k}\tilde u
(s)|^2\varphi^2\,dy-\frac12\sum_{k=1}^2\int_{B_{2\rho}^+}|\p_{y_k}\tilde u_{0}|^2\varphi^2\,dy
\\
&\leq \sum_{k=1}^2 \int_0^s\int_{B_{2\rho}^+}\p_{y_k}\(A_{mn}^{ij}\p^2_{y_my_n}\tilde u^j\) (\p_{y_k}\tilde u^i)
\varphi^2\,dydt
\\
&\quad+ \sum_{k=1}^2\int_0^s\int_{B_{2\rho}^+}\<\p_{ y_k} \tilde u,\p_{ y_k} (\tilde u \times \tilde h) \>\varphi^2\,dy\W_2
\\
 &\quad+\frac{a}{4}\sum_{k=1}^2 \int_0^s\int_{B_{2\rho}^+} |\p_{y_ky_k}^2\tilde
u|^2\varphi^2\,dydt\\
&\quad+C\int_0^s\int_{B_{2\rho}^+}\(|\tilde h|^2|\D \tilde u|^2+ |\D \tilde h|^2\)\varphi^2\,dydt
\\
&\quad+C\int_0^s\int_{B_{2\rho}^+}\(|\D \tilde u|^4+|\D \tilde u|^2+|\tilde v|^2|\D \tilde u|^2\)\varphi^2+|\D \tilde
u|^2|\D\varphi|^2\,dydt
\\
&\quad-\sum_{k=1}^2\int_0^s\int_{B_{2\rho}^+}\frac{1}{2\varepsilon^2}|\p_{y_k} |\tilde u
|^2|^2\varphi^2\,dydt\\
&\quad+C\int_0^s\int_{B_{2\rho}^+}|\D\tilde  u |^2\frac{|1-|\tilde u |^2|}{\varepsilon^2}\varphi^2\,dydt.
\end{align*}
We integrate by parts only in the tangential block, for which
$A_{mn}^{ij}=\tilde W_{p_m^i p_n^j}$ when $m,n\le2$.
The terms with a normal index are estimated directly after the
tangential derivative is transferred to the test function. Thus
\begin{align*}
&\alabel{eq: DT u 2}
 \sum_{k=1}^2\int_{B_{2\rho}^+}
   \partial_{y_k}(A_{mn}^{ij}\partial^2_{y_my_n}\tilde u^j)
                \partial_{y_k}\tilde u^i\varphi^2\,dy\\
&\le -\frac{a}{2}\sum_{k,l=1}^2\int_{B_{2\rho}^+}
             |\partial^2_{y_ky_l}\tilde u|^2\varphi^2\,dy\\
&\quad+C\int_{B_{2\rho}^+}\bigl[
 (|\partial_{y_3}\D\tilde u|^2+|\D\tilde u|^4+|\D\tilde u|^2)\varphi^2
                  +|\D\tilde u|^2|\D\varphi|^2\bigr]\,dy.
\end{align*}
Here the differentiated coefficients are bounded using
$|\D A|\le C(1+|\D\tilde u|)$ and Young's inequality.
We argue as in \eqref{eq: 1-u ito} and obtain
\begin{align*}&\alabel{eq: DT u 3}
 \sup_{0\leq s\leq T}\int_{B_{2\rho}^+}\frac{|1-|\tilde u (s)|^2|^2}{\varepsilon^2}\varphi^2\,dy+ \int_0^{
T}\int_{B_{2\rho}^+}\frac{|1-|\tilde u |^2|^2}{\varepsilon^4}\varphi^2\,dydt
\\
&\leq  C\int_{B_{2\rho}^+}\frac{|1-|\tilde u_0|^2|^2}{\varepsilon^2}\varphi^2\,dy+C \int_0^{ T}\int_{B_{2\rho}^+}(|\D^2 \tilde u |^2+|\D \tilde u |^4+|\tilde v |^4)\varphi^2\,dydt.
\end{align*}
Using It\^o's formula and \eqref{eq:SGLR1} for $\frac12 \|\tilde v \varphi\|_{L^2(B_{2\rho}^+)}^2$, we obtain
\begin{align*}&\alabel{eq: 3.16}
\frac12\int_{B_{2\rho}^+} |\tilde v (s)|^2\varphi^2\,dy-\frac12\int_{B_{2\rho}^+} |\tilde
v_{0}|^2\varphi^2\,dy
\\
&\leq \(-\frac12+|\D\gamma|^2\)\int_0^{s}\int_{B_{2\rho}^+}|\D \tilde v |^2\varphi^2
\,dydt+C\int_0^{s}\int_{B_{2\rho}^+}|\tilde v  |^2(\varphi^2+|\D\varphi|^2 )\,dydt
\\
&\quad+C\int_0^{s}\int_{B_{2\rho}^+}(|\D \tilde u |^4+| \tilde v  |^4)\varphi^2+|\tilde v||\tilde P-c(t)||\varphi||\D\varphi|\,dydt
\\
&\quad+\frac12\int_0^s\int_{B_{2\rho}^+}|S(\tilde v)|^2\varphi^2\,dydt
+\int_0^s\int_{B_{2\rho}^+}\langle\tilde v,S(\tilde v)\rangle\varphi^2\,dy\W_1.
\end{align*}
Applying \eqref{eq:BDG} to the martingale in \eqref{eq: 3.16}, we obtain,
for any such stopping time $T$,
\begin{align*}&\alabel{eq: v bd}
\mathbb{E} \sup_{0 \leq s \leq T} \left( \int_{B_{2\rho}^+} | \tilde v (s)|^2 \varphi^2 \, dy \right)^q + \mathbb{E} \left( \int_{0}^{T} \int_{B_{2\rho}^+} |\D \tilde v |^2 \varphi^2 \, dydt \right)^q \\
&\leq  C \mathbb{E} \left( \int_{B_{2\rho}^+} |\tilde v_{0}|^2 \varphi^2 \, dy \right)^q \\
 &\quad+ C \mathbb{E} \left( \int_{0}^{T} \int_{B_{2\rho}^+} (|\D \tilde u |^4 + |\tilde v |^4) \varphi^2 + |\tilde v |^2 (\varphi^2 + |\D \varphi|^2 ) \, dydt \right)^q \\
&\quad+ C \mathbb{E} \left( \int_{0}^{T} \int_{B_{2\rho}^+} |\tilde v| | \tilde P-c(t) | |\varphi| |\D \varphi| \, dydt \right)^q \\
 &\quad+ C \mathbb{E} \sup_{0 \leq s \leq T} \left| \int_{0}^{s} \int_{B_{2\rho}^+} \langle \tilde v, S(\tilde v) \rangle \varphi^2 \, dy \W_1 \right|^q
\\
&\quad+C\E\left(\int_0^T\int_{B_{2\rho}^+}|S(\tilde v)|^2\varphi^2\,dydt\right)^q.
\end{align*}
It follows from Young's inequality, the Sobolev inequality,
\eqref{eq: L3} and a covering argument that
\begin{align*}&\alabel{eq: loc L3 bd}
     \int_{0}^{T}\int_{B_{2\rho}^+}(|\tilde v_\varepsilon|^4+|\D  \tilde u_\varepsilon|^4+|\D \tilde  u_\varepsilon|^2|\tilde h|^2)\varphi^2\,dydt \\
    &\leq  C\delta^2 \int_{0}^{T} \int_{B_{2\rho}^+} (|\D \tilde v_\varepsilon|^2+|\D^2 \tilde u_\varepsilon|^2+|\D \tilde h|^2)\varphi^2\;dydt
    \\
    &\quad+C \int_{0}^{T} \int_{B_{2\rho}^+} (|\tilde v_\varepsilon|^2+|\D \tilde u_\varepsilon|^2+|\tilde h|^2)|\D\varphi|^2 \;dydt.
\end{align*}
We substitute \eqref{eq: DT u 2} into \eqref{eq: DT u} and use the
sharper quartic form of \eqref{eq: Dn u 3}, together with
\eqref{eq: DT u 3} and \eqref{eq: loc L3 bd}. With sufficiently
small $\eta$ and $\delta$, the quartic terms are absorbed into the
velocity and director dissipation, and for any such stopping time $T$ we obtain
\begin{align*}&\alabel{eq: DT u 4}
    \mathbb{E} \sup_{0\leq s\leq T}  \left( \| \tilde v(s)\varphi \|^{2}_{L^2(B_{2\rho}^+)}+\| \D \tilde u(s)\varphi \|^{2}_{L^2(B_{2\rho}^+)}\right.\\
&\quad\left.+ \frac 1{\varepsilon^2}\|(1-| \tilde u(s)|^2)\varphi \|^{2}_{L^2(B_{2\rho}^+)} \right)^q \\
    &+\mathbb{E} \left( \int_0^{T} \|\D \tilde v \varphi \|_{L^2(B_{2\rho}^+)}^2+\|\D^2 \tilde u\varphi \|_{L^2(B_{2\rho}^+)}^2\,dt \right)^q \\
    &+\mathbb{E} \left( \int_0^{T} \frac{1}{\varepsilon^2}\|\D| \tilde u|^2\varphi \|_{L^2(B_{2\rho}^+)}^2+ \frac{1}{\varepsilon^4}\|(1-| \tilde u|^2) \varphi \|_{L^2(B_{2\rho}^+)}^2\,dt \right)^q \\
    &\leq C\mathbb{E} \left( \| \D \tilde u_{0}\varphi \|^{2}_{L^2(B_{2\rho}^+)}+\| \tilde v_{0}\varphi \|^{2}_{L^2(B_{2\rho}^+)}\right.\\
&\quad\left.+ \frac 1{\varepsilon^2}\|(1-| \tilde u_0|^2)\varphi \|^{2}_{L^2(B_{2\rho}^+)} \right) ^q \\
    &\quad+C\mathbb{E} \left( \int_0^{T}\int_{B_{2\rho}^+}(|\tilde v|^2+|\D \tilde u|^2+|\tilde h|^2)(\varphi^2+|\D\varphi|^2)+|\D \tilde h|^2\varphi^2\,dydt \right)^q \\
    &\quad+C\mathbb{E} \left( \int_0^{T}\int_{B_{2\rho}^+} \left( | \tilde P-c(t) ||\tilde v||\varphi||\D \varphi|+(|\D \tilde h|^2+|S(\tilde v) |^2)\varphi^2 \right)\,dydt \right)^q \\
    &\quad+C\mathbb{E}\sup_{0\leq s\leq T} \left|\int_0^s\int_{B_{2\rho}^+}\langle z,\mathcal N(\tilde u\times\tilde h) \rangle\varphi^2\,dy \W_2 \right|^q \\
    &\quad+C\mathbb{E}\sup_{0\leq s\leq T} \left|\sum_{k=1}^2\int_0^s\int_{B_{2\rho}^+} \langle \partial_{ y_k} \tilde u,\partial_{ y_k} (\tilde u \times \tilde h) \rangle\varphi^2\,dy \W_2 \right|^q \\
    &\quad+C\mathbb{E}\sup_{0\leq s\leq T} \left|\int_{0}^{s} \int_{B_{2\rho}^+} \langle \tilde v,S(\tilde v ) \rangle \varphi^2\,dy \W_1 \right|^q.
\end{align*}
Applying \eqref{eq:BDG} to \eqref{eq: DT u 4} and returning to
physical coordinates, we retain the local norm of $S(v)$ in the
It\^o correction and the martingale estimate, since
$\operatorname{supp}\tilde\varphi\subset B_{2R}$.
This proves \eqref{eq:D2 u bd}.
\end{proof}
Next, we generalize Lemma~\ref{lem:D3 u} to the boundary case.

\begin{lemma}\label{lem:D3 u bd}
Let $(v_\varepsilon,u_\varepsilon)$ be a strong solution of
\eqref{eq:SGL1}--\eqref{eq: boundary 1} on $[0,T]$ in $U$, where
$T\leq\tau_{\varepsilon,R}$ is a bounded stopping time.
For $x\in\partial U$ and $q\geq1$, with $B_R=B_R(x)$, we have that
\begin{align*}&\alabel{eq:D3 u bd}
 \E\sup_{0\leq s\leq T}\left(\int_{B_R\cap U}
 \left(|\D^2u_\varepsilon|^2
          +\frac{|\D|u_\varepsilon|^2|^2}{\varepsilon^2}\right)(s)\,dx\right)^q\\
 &+\E\left(\int_0^T\int_{B_R\cap U}
 \left(|\D^3u_\varepsilon|^2
       +\frac{|\D^2|u_\varepsilon|^2|^2}{\varepsilon^2}
       +\frac{|\D|u_\varepsilon|^2|^2}{\varepsilon^4}\right)\,dxdt\right)^q\\
 &\leq C(q)\E\left(\int_{B_{2R}\cap U}
 \left(|\D^2u_{\varepsilon,0}|^2+|\D u_{\varepsilon,0}|^2
          +\frac{|\D|u_{\varepsilon,0}|^2|^2}{\varepsilon^2}\right)\,dx\right)^q\\
 &\quad+\frac{C(q)}{R^{2q}}\E\left(\int_0^T\int_{B_{2R}\cap U}
 \left[|\D v_\varepsilon|^2+|\D^2u_\varepsilon|^2
       +\frac{|1-|u_\varepsilon|^2|^2}{\varepsilon^4}\right]dxdt\right)^q\\
 &\quad+\frac{C(q)}{R^{4q}}\E\left(\int_0^T\int_{B_{2R}\cap U}
            (|v_\varepsilon|^2+|\D u_\varepsilon|^2)\,dxdt\right)^q\\
 &\quad+\frac{C(q)}{R^{2q}}\E\left(\int_0^T
 (1+\|\D v_\varepsilon(t)\|_{L^2(U)}^2)\,dt\right)^q\\
 &\quad+C(q)\delta^{2q}\E\left(\int_0^T\int_{B_{2R}\cap U}
                                      |\D^2v_\varepsilon|^2\,dxdt\right)^q,
\end{align*}
    where the constant $C(q)$ is independent of $R$ and $\varepsilon$. The last term is retained until the velocity and director estimates are combined in Lemma~\ref{Lem est}.
\end{lemma}
\begin{proof}
For convenience, we omit the subscript $\varepsilon$ and use
$z=\mathcal N\tilde u$ and the cut-offs from the preceding proof.
It follows from the boundary condition \eqref{eq: R bdry} that\[\left.\p_{ y_l}z\right |_{\p B_{2\rho}^+\cap
\{y_3=0\}}=0,\quad l=1,2.\] Then, using It\^o's formula and integration by parts, we obtain
\begin{align*}
&\alabel{eq: DT3 u}
\frac12\sum_{l=1}^2\int_{B_{2\rho}^+}
\big(|\p_{y_l}z(s)|^2-|\p_{y_l}z(0)|^2\big)\varphi^2\,dy
\\
&\leq -\sum_{l=1}^2\int_0^s\int_{B_{2\rho}^+}\<\p_{ y_l}\(\varphi^2\p_{y_l}z\), \tilde W_{p_mp_n^j}\p_{ y_m}\p_{y_n}z^j\>\,dydt
\\
&\quad-\sum_{l=1}^2\int_0^s\int_{B_{2\rho}^+}\<\p_{ y_l}\(\varphi^2\p_{y_l}z\),\mathcal N\(\frac{\tilde u (1-|\tilde u
|^2)}{\varepsilon^2}\)\>\,dydt
\\
&\quad+\sum_{k=1}^2\int_0^s\int_{B_{2\rho}^+}\begin{aligned}[t]&\(\frac{a}{4}+C(a)|\D \gamma|^2\)|\D\p_{y_k}z|^2\varphi^2\\&\quad+C(a)|\D\gamma|^2|\p^2_{y_3y_3}z|^2\varphi^2\,dydt\end{aligned}
\\
&\quad+C\int_0^s\int_{B_{2\rho}^+}\begin{aligned}[t]&\( |\D \tilde u|^2|\D^2 \tilde u|^2+ |\D^2 \tilde u|^2+|\D \tilde u|^6+|\D \tilde u|^2\)\varphi^2\\&\quad +|\D^2 \tilde
u|^2|\D\varphi|^2\,dydt\end{aligned}
\\
&\quad+C\int_0^s\int_{B_{2\rho}^+}\(|\D \tilde v|^2|\D \tilde u|^2+|\tilde v|^2|\D^2 \tilde u|^2\)\varphi^2\,dydt
\\
&\quad+\frac12\sum_{l=1}^2\int_0^s\int_{B_{2\rho}^+}
 \langle\partial_{y_l}z,
 \partial_{y_l}\mathcal N((\tilde u\times\tilde h)\times\tilde h)\rangle
 \varphi^2\,dydt\\
&\quad+\frac12\sum_{l=1}^2\int_0^s\int_{B_{2\rho}^+}
 |\partial_{y_l}\mathcal N(\tilde u\times\tilde h)|^2\varphi^2\,dydt
\\
&\quad+\sum_{l=1}^2\left|\int_0^s\int_{B_{2\rho}^+}\<\p_{y_l}z,\p_{ y_l}\mathcal N(\tilde u\times
\tilde h)\>\varphi^2\,dy\W_2\right|.
\end{align*}
Define the odd reflection
\begin{align*}
 &w(y) = \begin{cases}
z (y),\quad\mbox{for $y\in B^+_{2\rho}$,}
\\
-z(y_1,y_2,-y_3)
,\quad \mbox{for $y\in B^-_{2\rho}$.}
\end{cases}
\end{align*}
Since $z(y)=0$ on $B_{2\rho}\cap\{y_3=0\}$,
\[\D w|_{B^+_{2\rho}}=\D  w|_{B^-_{2\rho}}, \quad\mbox{ on }B_{2\rho}\cap\{y_3=0\},\]
so $w\in L^2(0,T;H^2(B_{2\rho}))$, and  there exist smooth functions
$w_m$ such that $w_m\to w$ in $L^2(0,T;H^2(B_{2\rho}))$
as $m\to\infty$.
Using integration by parts twice and \eqref{eq: con}, we find
\begin{align*}&\alabel{eq: DT3 u 2}
	-\sum_{l=1}^2\int_0^s\int_{B_{2\rho}^+}\<\p_{ y_l}\(\varphi^2\p_{y_l}z\), \tilde W_{p_mp_n^j}\p^2_{y_my_n}w^j\>\,dydt
\\
&=-\lim_{m\to\infty}\sum_{l=1}^2\int_0^s\int_{B_{2\rho}^+}\<\p_{ y_l}\(\varphi^2\p_{ y_l}z\), \tilde W_{p_\beta p_\gamma^j}\p^2_{y_\beta y_\gamma}
w^j_m\>\,dydt
\\
&\leq -\lim_{m\to\infty}\sum_{l=1}^2\int_0^s\int_{B_{2\rho}^+}\tilde W_{p_\beta^i p_\gamma^j}\p^2_{ y_l y_\beta}z^i\p^2_{y_ly_\gamma}
w^j_m\varphi^2\,dydt
\\
&\quad+C\sum_{l=1}^2\int_0^s\int_{B_{2\rho}^+}|\D \tilde W_{pp}||\p_{y_l} z||\D^2 z|\varphi^2+|\D z||\D^2 z||\D\varphi||\varphi|\,dydt
\\
&\leq -\sum_{k=1}^2\int_0^s\int_{B_{2\rho}^+}\frac{a}{2}|\D\p_{y_k}z|^2\varphi^2\,dydt
+ \eta\int_0^s\int_{B_{2\rho}^+}|\p^2_{y_3
y_3}z|^2\varphi^2\,dydt
\\
&\quad+C\int_0^s\int_{B_{2\rho}^+}\begin{aligned}[t]&\(|\D^2 \tilde u|^2|\D \tilde u|^2+|\D \tilde u|^4+|\D \tilde u|^2\)\varphi^2\\&\quad +(|\D^2 \tilde u|^2+|\D \tilde
u|^2)|\D\varphi|^2\,dydt\end{aligned}
\end{align*}
for  a small constant $\eta$  to be chosen later.
For each $l=1,2$,  we expand by  the product rule
\[
 \mathcal N
       (\tilde u(1-|\tilde u|^2))
 =(1-|\tilde u|^2)z-2\tilde u(\tilde u\cdot z).
\]
  We estimate the  first term  by Young's inequality with a small
constant $\eta_1>0$   and integrate  the second term  by parts in
$y_l$   to obtain
\begin{align*}
 &2\int_{B_{2\rho}^+}
 \partial_{y_l}(\varphi^2\partial_{y_l}z)
                  \cdot\tilde u(\tilde u\cdot z)\,dy\\
 &=-2\int_{B_{2\rho}^+}
          |\partial_{y_l}(\tilde u\cdot z)|^2\varphi^2\,dy\\
 &\quad-2\int_{B_{2\rho}^+}(\tilde u\cdot z)
       \big(z\cdot\partial_{y_ly_l}\tilde u
             +2\partial_{y_l}\tilde u\cdot\partial_{y_l}z\big)
                                                \varphi^2\,dy\\
 &\quad-4\int_{B_{2\rho}^+}(\tilde u\cdot z)
       (\partial_{y_l}\tilde u\cdot z)\varphi\partial_{y_l}\varphi\,dy.
\end{align*}
For these penalty estimates, we write
$f=(1-|\tilde u|^2)/\varepsilon^2$ and $\partial_k=\partial_{y_k}$.
Since $|z|\leq C|\D\tilde u|$ and
$2\tilde u\cdot z=\mathcal N|\tilde u|^2$, we obtain, for any
$\eta_1,\eta_2>0$,
\begin{align*}&\alabel{eq: DT3 u 3}
 -\sum_{l=1}^2\int_{B_{2\rho}^+}
 \langle\partial_l(\varphi^2\partial_lz),\mathcal N(\tilde u f)\rangle\,dy\\
 &\leq\sum_{l=1}^2\int_{B_{2\rho}^+}
 \left(-\frac{|\partial_l(\tilde u\cdot z)|^2}{\varepsilon^2}
       +\eta_1|\D\partial_lz|^2\right)\varphi^2\,dy
       +\eta_2\int_{B_{2\rho}^+}|\D f|^2\varphi^2\,dy\\
 &\quad+C\int_{B_{2\rho}^+}
 \big[|\D\tilde u|^2(f^2+|\D^2\tilde u|^2+|\D\tilde u|^2)\varphi^2
       +( |\D^2\tilde u|^2+|\D\tilde u|^2+|\D\tilde u|^4)
       |\D\varphi|^2\big]\,dy.
\end{align*}
Here $C$ depends on $\eta_1,\eta_2$. We choose $\eta_1<a/16$ to absorb the mixed-derivative term in
\eqref{eq: DT3 u 2}; this choice also applies to a flat chart.

Now we derive the $L^2$ estimate for $\p_{y_3y_3}^2 z$.
For any $g\in H^2$ with $\mathcal N g=0$ on $B_{2\rho}\cap\{y_3=0\}$,
the first and second Fr\'echet derivatives of
$\frac12\int_{B_{2\rho}^+}|\partial_{y_3}z|^2\varphi^2\,dy$
at $\tilde u$, applied to $g$ and $(g,g)$, are
\[
 -\int_{B_{2\rho}^+}\<\p_{y_3}(\varphi^2\p_{y_3} z),\mathcal N g\>\,dy,
 \quad
 \int_{B_{2\rho}^+}|\p_{y_3}\mathcal N g|^2\varphi^2\,dy.
\]
Then we compute
\begin{align*}&\alabel{eq: Dnn u}
\frac12\int_{B_{2\rho}^+}\big(|\p_{y_3}z(s)|^2-|\p_{y_3}z(0)|^2\big)\varphi^2\,dy
\\
&\leq -\int^{s}_0\int_{B_{2\rho}^+}\p_{y_3}(\p_{y_3}z\varphi^2)\mathcal N\Big( \tilde W_{p^i_mp_n^j}\p^2_{y_my_n}\tilde
u^j\Big)\,dydt
\\
&\quad- \int^{s}_0\int_{B_{2\rho}^+}\<\p_{y_3}(\p_{y_3}z\varphi^2),\mathcal N\(\frac{\tilde u (1-|\tilde u
|^2)}{\varepsilon^2}\)\>\,dydt
\\
&\quad+\int^{s}_0\int_{B_{2\rho}^+}\begin{aligned}[t]&\(\frac{a}4+C(a)|\D \gamma|^2\)|\p^2_{y_3y_3}z|^2\varphi^2\\&\quad+C(a)|\D \gamma|^2\sum_{k=1}^2|\p_{y_k}\D z|^2\varphi^2\,dydt\end{aligned}
\\
&\quad+C\int_0^s\int_{B_{2\rho}^+}\begin{aligned}[t]&\( |\D \tilde u|^2|\D^2 \tilde u|^2+ |\D^2 \tilde u|^2+|\D \tilde u|^6+|\D \tilde u|^2\)\varphi^2\\&\quad +|\D^2 \tilde
u|^2|\D\varphi|^2\,dydt\end{aligned}
\\
&\quad+C\int_0^s\int_{B_{2\rho}^+}\(|\D \tilde v|^2|\D \tilde u|^2+|\tilde v|^2|\D^2 \tilde u|^2\)\varphi^2\,dydt
\\
&\quad+\frac12\int_0^s\int_{B_{2\rho}^+}
 \langle\partial_{y_3}z,
 \partial_{y_3}\mathcal N((\tilde u\times\tilde h)\times\tilde h)\rangle
 \varphi^2\,dydt\\
&\quad+\frac12\int_0^s\int_{B_{2\rho}^+}
 |\partial_{y_3}\mathcal N(\tilde u\times\tilde h)|^2\varphi^2\,dydt
\\
&\quad+\left|\int^{s}_0\int_{B_{2\rho}^+}\<(\p_{y_3}z\varphi^2),\p_{y_3}\mathcal N(\tilde u\times \tilde h)\> \,dy\W_2\right|.
\end{align*}
Using \eqref{eq: con} and Young's inequality, we obtain
\begin{align*} 	&\alabel{eq: Dnn u 1}
-\int_{B_{2\rho}^+}\p_{y_3}(\p_{y_3}z\varphi^2)\mathcal N\Big( \tilde W_{p^i_mp_n^j}\p^2_{y_my_n}\tilde u^j\Big)\,dy
\\
&\leq -\frac{3a}{4} \int_{B_{2\rho}^+} |\p_{y_3y_3}^2 z |^2\varphi^2\,dy+C\int_{B_{2\rho}^+}\sum_{k=1}^2  |\p_{y_k}\D z|^2\varphi^2\,dy
\\
&\quad+C\int_{B_{2\rho}^+}\bigl[
 \bigl((1+|\D\tilde u|^2)|\D^2\tilde u|^2+|\D\tilde u|^2\bigr)\varphi^2\\
&\hspace{37mm}+ (|\D^2\tilde u|^2+|\D\tilde u|^2)|\D\varphi|^2\bigr]\,dy.
\end{align*}
As in \eqref{eq: Dn u 1}, commuting $\mathcal N$ through the two
derivatives contributes at most $C(|\D^2\tilde u|+|\D\tilde u|)$
to the drift.
Using the boundary condition \eqref{eq: R bdry}, we note that
\[\left.\mathcal N(\tilde u (1-|\tilde u |^2))\right |_{\p B_{2\rho}^+\cap \{y_3=0\}}=0.\]
Since $\p_{y_3y_3y_3}^3|\tilde u|^2 = 2\tilde u^i\p_{y_3y_3y_3}^3\tilde u^i+6\p_{y_3}\tilde
u^i\p_{y_3y_3}^2\tilde u^i$ in the sense of distributions,   we integrate  by parts
and  apply  Young's inequality   to find
\begin{align*}&\alabel{eq: Dnn u 2}
-\int_{B_{2\rho}^+}\<\p_{y_3}(\p_{y_3}z\varphi^2),\mathcal N\(\frac{\tilde u
(1-|\tilde u |^2)}{\varepsilon^2}\)\>\,dy
\\
&\leq -\frac{1}{2\varepsilon^2}  \int_{B_{2\rho}^+}|\p_{y_3}(z\cdot\tilde u)|^2\varphi^2\,dy +
\int_{B_{2\rho}^+}\(\frac{a}{4}|\p_{y_3y_3}^2z|^2+\eta\frac{|\D|\tilde u |^2|^2}{\varepsilon^4}\)\varphi^2\,dy
\\
&\quad+C (a,\eta)\int_{B_{2\rho}^+}\(\sum_{k=1}^2  |\p_{y_k}\D z|^2+|\D\tilde u|^2 \frac{|1-|\tilde
u|^2|^2}{\varepsilon^4}+|\D\tilde u|^2|\D^2 \tilde u|^2\)\varphi^2\,dy
\\
&\quad+C (a,\eta)\int_{B_{2\rho}^+}(|\D^2\tilde u|^2+|\D\tilde u|^4)|\D\varphi|^2\,dy
.
\end{align*}
The first and second Fr\'echet derivatives of
$\frac12\int_{B_{2\rho}^+}\sum_{k,l=1}^2|\p^2_{y_ly_k}\tilde u|^2\varphi^2\,dy$
at $\tilde u$, applied to $g$ and $(g,g)$, are
\[
 \sum_{k,l=1}^2\int_{B_{2\rho}^+}\<\p^2_{y_ly_k}\tilde u,\p^2_{y_ly_k}g\>\varphi^2\,dy,
 \quad
 \sum_{k,l=1}^2\int_{B_{2\rho}^+}|\p^2_{y_ly_k}g|^2\varphi^2\,dy.
\]
Then, applying It\^o's formula and using \eqref{eq:SGLR3}, we obtain
\begin{align*}
&\alabel{eq: DTT u}
\frac12\sum_{k,l=1}^2 \int_{B_{2\rho}^+}|\p^2_{y_ly_k}\tilde u(s)|^2\varphi^2- |\p^2_{y_ly_k}\tilde u_0|^2\varphi^2\,dy
\\
&=-\sum_{k,l=1}^2\int_0^s\int_{B_{2\rho}^+}\<\p_{y_l}\(\varphi^2\p^2_{y_ly_k}\tilde u\),\p_{y_k} d\tilde u\>\,dy
\\&\quad+\frac12\sum_{k,l=1}^2\int^{s}_0\int_{B_{2\rho}^+} |\p^2_{y_ly_k}(\tilde u\times \tilde h)|^2\varphi^2 \,dydt
.
\end{align*}
For $w^{kl}=\partial^2_{y_ky_l}\tilde u$, $k,l\le2$, we
integrate by parts only in the tangential block of $A$. In the terms
with a normal index, use
$\partial_{y_l}(\varphi^2w^{kl})=
\varphi(\varphi\partial_{y_l}w^{kl}+2\partial_{y_l}\varphi\,w^{kl})$
before applying Young's inequality. The differentiated coefficient
terms use $|\D A|\le C(1+|\D\tilde u|)$. We obtain
\begin{align*}
&\alabel{eq: DTT u 1}
-\sum_{k,l=1}^2\int_0^s\int_{B_{2\rho}^+}
 \left\langle\partial_{y_l}(\varphi^2w^{kl}),
 \partial_{y_k}\bigl(A_{mn}\partial^2_{y_my_n}\tilde u\bigr)\right\rangle\,dydt\\
&\le -\frac{a}{4}\sum_{k,l,\beta=1}^2\int_0^s\int_{B_{2\rho}^+}
             |\partial_{y_\beta}w^{kl}|^2\varphi^2\,dydt\\
&\quad+C\sum_{k=1}^2\int_0^s\int_{B_{2\rho}^+}
                  |\D\partial^2_{y_ky_3}\tilde u|^2\varphi^2\,dydt\\
&\quad+C\int_0^s\int_{B_{2\rho}^+}
     \bigl[(1+|\D\tilde u|^2)|\D^2\tilde u|^2\varphi^2
                     +|\D^2\tilde u|^2|\D\varphi|^2\bigr]\,dydt .
\end{align*}
Differentiating $\partial_{y_3}\tilde u=z+\theta_k\partial_{y_k}\tilde u$
twice bounds the weighted mixed term by the $z$-estimates and
lower-order terms. The terms with an undifferentiated $\theta_k$
are absorbed after shrinking the chart.
Note that
\begin{align*}
&\frac12\sum_{k,l=1}^2\p^3_{y_ly_ky_k}|\tilde u |^2 =\sum_{k,l=1}^2\tilde u^i\p^3_{y_ly_ky_k}\tilde u^i
+\p^2_{y_ky_k}\tilde u^i\p_{y_l}\tilde u^i+2\p_{y_k}\tilde u^i\p^2_{y_k y_l}\tilde u^i.
\end{align*}
Then we find
\begin{align*}&\alabel{eq: DTT u 2}
 -\sum_{k,l=1}^2\int_{B_{2\rho}^+}
       \langle\partial_l(\varphi^2\partial_l\partial_k\tilde u),
                           \partial_k(\tilde u f)\rangle\,dy\\
 &\leq\sum_{k,l=1}^2\int_{B_{2\rho}^+}
 \left(-\langle\partial_l^2\partial_k\tilde u,
                         \tilde u\partial_k f\rangle
       +\frac a8|\partial_l^2\partial_k\tilde u|^2
       +\eta|\D f|^2\right)\varphi^2\,dy\\
 &\quad+C(a,\eta)\int_{B_{2\rho}^+}
       \big(|\D\tilde u|^2f^2\varphi^2+|\D^2\tilde u|^2|\D\varphi|^2\big)\,dy\\
 &\leq\sum_{k,l=1}^2\int_{B_{2\rho}^+}
 \left(-\frac{\varepsilon^2}{4}|\partial_l\partial_k f|^2
       +\frac a8|\partial_l^2\partial_k\tilde u|^2
       +\eta|\D f|^2\right)\varphi^2\,dy\\*
 &\quad+C(a,\eta)\int_{B_{2\rho}^+}
 \big[|\D\tilde u|^2(f^2+|\D^2\tilde u|^2)\varphi^2
       +( |\D^2\tilde u|^2+|\D\tilde u|^4)|\D\varphi|^2\big]\,dy.
\end{align*}
We add the mixed, normal and tangential estimates to the first-derivative
calculation in Lemma~\ref{lem:D2 u bd}. Since
\[
 \partial_{y_l}z
 =\partial_{y_ly_3}\tilde u
  -\theta_k\partial_{y_ly_k}\tilde u
  -(\partial_{y_l}\theta_k)\partial_{y_k}\tilde u,
\]
the comparison with $\D^2\tilde u$ requires the first-derivative
energy, with the initial term $\|\D\tilde u_0\|_{L^2(B_{2\rho}^+)}^2$.
Its penalty and transport remainders are bounded by
\begin{align*}
 &C\int_{B_{2\rho}^+}\bigg(|\D^2\tilde u|^2+|\D\tilde u|^4
       +|\tilde v|^2|\D\tilde u|^2
       +\frac{|1-|\tilde u|^2|^2}{\varepsilon^4}\bigg)
                                  \varphi^2\,dy,
\end{align*}
plus the cut-off and noise terms from that calculation.

We choose a small weight for \eqref{D u ep2}, smaller Young parameters
for the penalty terms, and then a large weight for the mixed estimate.
We then choose its Young parameters, shrink the chart and take
$\eta_1<a/16$, independently of $\varepsilon,q$, to obtain
\begin{align*}&\alabel{eq: Dnn u 5}
    \E\sup_{0\leq s\leq T}\left(\int_{B_{2\rho}^+}
       \left[|\D^2\tilde u(s)|^2+|\D\tilde u(s)|^2
       +\frac{|\D|\tilde u(s)|^2|^2}{\varepsilon^2}\right]
                              \varphi^2\,dy\right)^q\\
    &+\E\left(\int_0^T\int_{B_{2\rho}^+}
       \left(|\D^3\tilde u|^2
       +\frac{|\D^2|\tilde u|^2|^2}{\varepsilon^2}
       +\frac{|\D|\tilde u|^2|^2}{\varepsilon^4}\right)
       \varphi^2\,dydt\right)^q\\
    &\leq C \mathbb{E} \left( \int_{B_{2\rho}^+}(|\D^2\tilde u_0|^2+|\D\tilde u_0|^2)\varphi^2\,dy + \frac{1}{\varepsilon^2}\|\D|\tilde u_0|^2 \varphi \|^{2}_{L^2(B_{2\rho}^+)} \right)^q \\
    &\quad+ C \mathbb{E} \left( \int_0^{T} \int_{B_{2\rho}^+} |\D \tilde u |^2 \left( |\D^2 \tilde u |^2 + |\D \tilde u |^4 + \frac{|1-|\tilde u |^2|^2}{\varepsilon^4} \right) \varphi^2 \, dydt \right)^q \\
    &\quad+ C \mathbb{E} \left( \int_0^{T} \int_{B_{2\rho}^+} \left( |\tilde v|^4 |\D \tilde u |^2 + |\D \tilde v|^2 |\D \tilde u |^2 + |\tilde v|^2 |\D^2 \tilde u |^2 \right) \varphi^2 \, dydt \right)^q \\
    &\quad+C\E\left(\int_0^T\int_{B_{2\rho}^+}
       (|\D^2\tilde u|^2+|\D\tilde u|^2+|\D\tilde u|^4)
              (\varphi^2+|\D\varphi|^2)\,dydt\right)^q\\
    &\quad+C\E\left(\int_0^T\int_{B_{2\rho}^+}
       \left(\frac{|\D|\tilde u|^2|^2}{\varepsilon^2}
             +\frac{|1-|\tilde u|^2|^2}{\varepsilon^4}\right)
            (\varphi^2+|\D\varphi|^2)\,dydt\right)^q\\
    &\quad+C\E\left(\int_0^T
       (1+\|\D\tilde u\|_{H^1(B_{2\rho}^+)}^2)\,dt\right)^q\\
    &\quad+ C\sum_{l=1}^3\mathbb{E} \sup_{0\leq s\leq T} \left| \int^{s}_0 \int_{B_{2\rho}^+} \langle \partial_{y_l} z, \partial_{y_l} \mathcal N (\tilde u \times \tilde h) \rangle \varphi^2 \, dy \W_2 \right|^q \\
    &\quad+ C\mathbb{E} \sup_{0\leq s\leq T} \left| \sum_{k,l=1}^2 \int_0^s \int_{B_{2\rho}^+} \langle \partial^2_{y_l y_k} \tilde u, \partial^2_{y_k y_l} (\tilde u \times \tilde h) \rangle \varphi^2 \, dy \W_2 \right|^q\\
    &\quad+C\E\sup_{0\leq s\leq T}\left|
       \int_0^s\int_{B_{2\rho}^+}
       \left\langle z,\mathcal N
                       (\tilde u\times\tilde h)\right\rangle
                           \varphi^2\,dy\W_2\right|^q\\
    &\quad+C\sum_{k=1}^2\E\sup_{0\leq s\leq T}\left|
       \int_0^s\int_{B_{2\rho}^+}
       \langle\partial_{y_k}\tilde u,
                 \partial_{y_k}(\tilde u\times\tilde h)\rangle
                            \varphi^2\,dy\W_2\right|^q.
\end{align*}
The last deterministic remainder bounds the It\^o correction
and the covariance trace. We expand the two derivatives of
$\tilde u\times\tilde h$ and use
\[
 \D^2\tilde u\cdot(\D^2\tilde u\times\tilde h)=0,\qquad
 H^2\hookrightarrow L^\infty,\quad H^1\hookrightarrow L^6.
\]

Recall the cut-off $\tilde\varphi$ chosen before
Lemma~\ref{lem:D2 u bd}. Applying \eqref{eq: loc L3 2} to the term
involving $|\D\tilde u|^2|\D\tilde v|^2$ on the right-hand side
of \eqref{eq: Dnn u 5}, we obtain
\begin{align*}
 &\int_{B_{2R}\cap U}|\D u|^2|\D v|^2\tilde\varphi^2\,dx\\
 &\leq C\left(\int_{B_{2R}\cap U}|\D u|^3\,dx\right)^{2/3}
                        \|\tilde\varphi\D v\|_{L^6(B_{2R}\cap U)}^2\\
 &\leq C\delta^2\int_{B_{2R}\cap U}
               |\D^2v|^2\tilde\varphi^2\,dx
          +\frac{C\delta^2}{R^2}\int_{B_{2R}\cap U}|\D v|^2\,dx.
\end{align*}
The first term is retained on the right-hand side of \eqref{eq:D3 u bd}.

Using $\partial_\nu|u|^2=0$ and
$\D^2|u|^2=2u\cdot\D^2u+2\D u\cdot\D u$, we get
\begin{align*}
 &\frac1{\varepsilon^2}\int_{B_{2R}\cap U}
       |\D|u|^2|^2(\tilde\varphi^2+|\D\tilde\varphi|^2)\,dx\\
 &\leq \frac{C}{R^2}\int_{B_{2R}\cap U}
       \left(\frac{|1-|u|^2|^2}{\varepsilon^4}
                          +|\D^2u|^2+|\D u|^4\right)\,dx
       +\frac{C}{R^4}\int_{B_{2R}\cap U}|\D u|^2\,dx.
\end{align*}
Here $\D(|\D\tilde\varphi|^2)$ is bounded by $CR^{-3}$.
Note that
$|v|^4|\D u|^2\leq C(|v|^6+|\D u|^6)$.
By using the Gagliardo--Nirenberg inequality, we obtain
\begin{align*}
 &\int_{B_{2R}\cap U}|v|^6\tilde\varphi^2\,dx
 \leq C\delta^4\int_{B_{2R}\cap U}
       (|\D^2v|^2+R^{-2}|\D v|^2+R^{-4}|v|^2)\,dx.
\end{align*}
For the director term, we integrate by parts as in the derivation of
\eqref{eq: loc L3 2}, using $\partial_\nu u=0$, and obtain
\[
 \int_{B_{2R}\cap U}|\D u|^6\tilde\varphi^2\,dx
 \leq C\int_{B_{2R}\cap U}
 \bigl(|\D u|^2|\D^2u|^2\tilde\varphi^2
       +|\D u|^4|\D\tilde\varphi|^2\bigr)\,dx.
\]
We estimate both terms by the same local $L^3$ inequality.
Since $\delta\leq1$, the velocity contribution is included in the
retained $C\delta^2\int_{B_{2R}\cap U}|\D^2v|^2$ term.

The other highest-order terms are absorbed for small $\delta$;
the remaining cut-off and noise terms have the form displayed
there. This proves \eqref{eq:D3 u bd}.

\end{proof}

We estimate the velocity with the Stokes operator on $U$.
\begin{lemma}\label{lem:DT v}
Let $(v_\varepsilon,u_\varepsilon)$ be a strong solution of
\eqref{eq:SGL1}--\eqref{eq: boundary 1} on $[0,T]$, where
$T\leq\tau_{\varepsilon,R}$ is a bounded stopping time.
For $q\geq1$, we have
\begin{align}
 &\E\sup_{0\leq s\leq T}
       \left(\int_U|\D v_\varepsilon(s)|^2\,dx\right)^q
 +\E\left(\int_0^T\int_U|\D^2v_\varepsilon|^2\,dxdt\right)^q
 \label{eq:DT v f}
\\
 &\leq C(q)\E\left(\int_U|\D v_{\varepsilon,0}|^2\,dx\right)^q
 +C(q)\delta^{2q}\E\left(\int_0^T\int_U
                          |\D^3u_\varepsilon|^2\,dxdt\right)^q
 \notag\\
 &\quad+\frac{C(q)}{R^{2q}}\E\left(\int_0^T\int_U
       (1+|\D v_\varepsilon|^2+|\D^2u_\varepsilon|^2)\,dxdt\right)^q \notag
\end{align}
for $0<R\leq R_0\leq1$ and sufficiently small $\delta$.
Here the constant $C(q)$ is independent of $R$ and $\varepsilon$.
The choice of $\delta$ is independent of $q$ and $R$.
\end{lemma}
\begin{proof}
  Omitting  the subscript $\varepsilon$, we  set $A=-\Prj\Delta$   and
apply  It\^o's formula to $\frac12\|A^{1/2}v\|_{L^2(U)}^2$   to find
\begin{align}
 &\frac12\int_U|\D v(s)|^2\,dx
       +\int_0^s\int_U|\Prj\Delta v|^2\,dxdt
 \label{eq:DT v Ito}
\\
 &=\frac12\int_U|\D v_0|^2\,dx
 +\int_0^s\int_U
 \left(v^j\partial_jv^i+
       \partial_j(\partial_i u^kW_{p_j^k})\right)
                              (\Prj\Delta v)^i\,dxdt
 \notag\\
 &\quad+\frac12\int_0^s\|\D S(v)\|_{\HS(K,L^2(U))}^2\,dt
 +\int_0^s\int_U\langle\D v,\D S(v)d\mathcal W_1\rangle\,dx.\notag
\end{align}
We first obtain this identity for the finite Stokes eigenfunction
projections and then pass to the limit using their convergence to $v$ in
$C([0,T];\VV)\cap L^2(0,T;H^2)$ as the number of retained eigenfunctions
tends to infinity. Here we use
$S(v)\in\HS(K,\VV)$ and the orthogonality of $\Prj$ in $L^2$.
  By the  Stokes regularity estimate on $U$, we have
\[
 \|v\|_{H^2(U)}^2\leq C\|\Prj\Delta v\|_{L^2(U)}^2.
\]
    For $t\leq T$, we use the bound $|u|\leq3/2$ to estimate
   \[
 |\div\mathcal T(u)|\leq C(|\D u||\D^2u|+|\D u|^3).
\]

For the cubic director term,  we integrate by parts using  the Neumann condition:
\begin{align*}
 &\int_U|\D u|^6\,dx=-\int_U u^i\partial_\alpha
                   (\partial_\alpha u^i|\D u|^4)\,dx\\
 &\leq C\int_U|\D u|^4|\D^2u|\,dx\\
 &\leq\frac12\int_U|\D u|^6\,dx
              +C\int_U|\D u|^2|\D^2u|^2\,dx.
\end{align*}
Here $\partial_\nu u=0$ removes the boundary integral and
$|u|\leq3/2$ bounds the second line. Hence
$\|\div\mathcal T(u)\|_{L^2(U)}^2\leq C\int_U|\D u|^2|\D^2u|^2$.
By \eqref{eq: loc L3} and a covering with bounded overlap, we have,
uniformly for $0<R\leq R_0$,
\begin{align*}
 &\int_U|v|^2|\D v|^2\,dx
 \leq C\delta^2\int_U
                     (|\D^2v|^2+R^{-2}|\D v|^2)\,dx,\\
 &\int_U|\D u|^2|\D^2u|^2\,dx
 \leq C\delta^2\int_U
                     (|\D^3u|^2+R^{-2}|\D^2u|^2)\,dx.
\end{align*}
We retain $C\delta^2\int_U|\D^3u|^2$ until the velocity and
director estimates are combined.

  After substituting  these bounds into \eqref{eq:DT v Ito}, we first
absorb  a fixed fraction of $\int_U|\Prj\Delta v|^2$   by Young's
inequality and then absorb $C\delta^2\int_U|\D^2v|^2$ by  the
Stokes estimate  when $\delta$ is small enough.
The It\^o correction satisfies
\[
 \|\D S(v)\|_{\HS(K,L^2(U))}^2
 \leq C(1+\|v\|_{H^1(U)}^2)
 \leq C(1+\|\D v\|_{L^2(U)}^2).
\]
Since $R\leq1$, this proves
\begin{align}
 &\int_U|\D v(s)|^2\,dx
            +c\int_0^s\int_U|\D^2v|^2\,dxdt
 \label{eq:velocity-integrated}
\\
 &\leq \int_U|\D v_0|^2\,dx
      +C\delta^2\int_0^s\int_U|\D^3u|^2\,dxdt
 \notag\\
 &\quad+\frac{C}{R^2}\int_0^s\int_U
              (1+|\D v|^2+|\D^2u|^2)\,dxdt
 \notag\\
 &\quad+2\int_0^s\int_U
                 \langle\D v,\D S(v)d\mathcal W_1\rangle\,dx.\notag
\end{align}
Finally,  by  using the Burkholder--Davis--Gundy
inequality  and Young's inequality, we bound the stochastic integral as follows:
\begin{align*}
 &\E\sup_{s\leq T}\left|
     \int_0^s\int_U\langle\D v,\D S(v)d\mathcal W_1\rangle\,dx
                         \right|^q\\
 &\leq \eta\E\sup_{s\leq T}\|\D v(s)\|_{L^2(U)}^{2q}
       +C(q,\eta)\E\left(\int_0^T(1+\|\D v\|_{L^2(U)}^2)\,dt\right)^q.
\end{align*}
Taking the supremum and the $q$-th moment in
\eqref{eq:velocity-integrated} and then choosing $\eta$ small,
we obtain \eqref{eq:DT v f}. The term containing
$\delta^2|\D^3u|^2$ is retained for the combined estimate in
Lemma~\ref{Lem est}.

\end{proof}

We recover the pressure from the $L^2$ Helmholtz decomposition:
\begin{equation}\label{eq:pressure-reconstruction}
 \D P_\varepsilon=(I-\Prj)
       [\Delta v_\varepsilon-(v_\varepsilon\cdot\D)v_\varepsilon
                             -\div\mathcal T(u_\varepsilon)].
\end{equation}
The right-hand side belongs to $L^2_tL^2_x$ on   each interval $[0,\tau_\varepsilon^k]$.
Indeed, we have
\[
 |\div\mathcal T(u)|\leq C(|\D u||\D^2u|+|\D u|^3),
\]
and the regularity of the strong solution and the embeddings $H^2\hookrightarrow L^\infty$
and $H^1\hookrightarrow L^6$ give the required product bounds.
We write
\[
 [P_\varepsilon]_U=\frac1{|U|}\int_U P_\varepsilon(x)\,dx.
\]
Using the pressure-reconstruction argument in \cite{Wic}*{Section~3.2},
we obtain the following estimate.

\begin{lemma}\label{lem:P}
Let $(v_\varepsilon,u_\varepsilon)$ be as in Lemma~\ref{lem:DT v}.
For every $\eta>0$ and $q\geq1$, we have
\begin{align}
 &\E\left(\int_0^T\int_U
           |P_\varepsilon-[P_\varepsilon]_U|^2\,dxdt\right)^q
 \label{eq P}
\\
 &\leq \eta^q\E\left(\int_0^T\int_U
                                  |\D^2v_\varepsilon|^2\,dxdt\right)^q
 \notag\\
 &\quad+C(q,\eta,R)\E\left(\int_0^T\int_U
       (|\D v_\varepsilon|^2+|\D^2u_\varepsilon|^2
                                +|\D u_\varepsilon|^2)\,dxdt\right)^q.\notag
\end{align}
The constants are independent of $\varepsilon$.
\end{lemma}
\begin{proof}
For simplicity, we omit the subscript $\varepsilon$. For each $\xi\in L^2(U)$
with zero mean, let $\Delta\psi=\xi$, $\partial_\nu\psi=0$ and
$\int_U\psi=0$. Then $\|\psi\|_{H^2(U)}\leq C\|\xi\|_{L^2(U)}$.
Since $(I-\Prj)\D\psi=\D\psi$,  we use  integration by parts and
\eqref{eq:pressure-reconstruction}   to compute
\begin{align*}
 &\int_U(P-[P]_U)\xi\,dx=-\int_U\D P\cdot\D\psi\,dx\\
 &\quad=-\int_U\Delta v\cdot\D\psi\,dx
 +\int_U\left(v^j\partial_jv^i+
       \partial_j(\partial_i u^kW_{p_j^k})\right)\partial_i\psi\,dx.
\end{align*}
Using $\div v=0$ and integration by parts, we have
\begin{equation}\label{eq:stokes-pressure-boundary}
 \int_U\Delta v\cdot\D\psi\,dx
 =\int_{\partial U}\curl v\cdot(\nu\times\D\psi),
\end{equation}
and its absolute value is bounded by
$C\|\D v\|_{L^2(\partial U)}\|\psi\|_{H^2(U)}$;
see also \cite{LLP}*{Section~2}.
For the nonlinear terms,  we use  the stress expansion, H\"older's inequality
and $H^1(U)\hookrightarrow L^6(U)$   to estimate
\begin{align*}
 &\left|\int_U\left(v^j\partial_jv^i+
       \partial_j(\partial_i u^kW_{p_j^k})\right)\partial_i\psi\,dx\right|\\
 &\leq C\left(\|v\|_{L^3(U)}\|\D v\|_{L^2(U)}
        +\|\D u\|_{L^3(U)}\|\D^2u\|_{L^2(U)}
        +\|\D u\|_{L^{18/5}(U)}^3\right)\|\psi\|_{H^2(U)}.
\end{align*}
Applying \eqref{eq: L3} on a finite cover, we obtain
$\|v\|_{L^3(U)}+\|\D u\|_{L^3(U)}\leq C(R)\delta$. Moreover,
\[
 \|\D u\|_{L^{18/5}(U)}^3
 \leq\|\D u\|_{L^3(U)}^2\|\D u\|_{L^6(U)}
 \leq C(R)(\|\D^2u\|_{L^2(U)}+\|\D u\|_{L^2(U)}).
\]
Taking the supremum over $\|\xi\|_{L^2(U)}=1$ and applying the
multiplicative trace inequality and Young's inequality, we obtain
\begin{equation}\label{eq:pressure-pointwise}
 \int_U|P-[P]_U|^2\,dx
 \leq\eta\int_U|\D^2v|^2\,dx
   +C(\eta,R)\int_U
              (|\D v|^2+|\D^2u|^2+|\D u|^2)\,dx.
\end{equation}
We integrate in time and take the $q$th moment to prove \eqref{eq P}.
\end{proof}

For each $R>0$, we choose a finite collection of points
$\{x_i\}_{i=1}^{L_R}\subset\bar U$ such that
\begin{equation}\label{eq: cover}
 \bar U\subset\bigcup_{i=1}^{L_R}B_R(x_i),
\end{equation}
and the balls $B_{2R}(x_i)$ have bounded overlap. We now sum
the interior and boundary estimates over this covering.

\begin{lemma}\label{Lem est}
There exist $\delta>0$ and $R_0\in(0,1]$ with the following property.
Let $(v_\varepsilon,u_\varepsilon)$ be a strong solution of
\eqref{eq:SGL1}--\eqref{eq: boundary 1} on $[\tau_0,T]$, where
$\tau_0,T$ are bounded stopping times and
\[
 \begin{aligned}
 &0<R\leq R_0,\qquad T_0>0,\qquad q\geq1,\\
 &\tau_0\leq T\leq\tau_{\varepsilon,R}\wedge(\tau_0+T_0).
 \end{aligned}
\]
In \eqref{eq: tau}, take the infimum over $t\geq\tau_0$
to define the exit time $\tau_{\varepsilon,R}$.

We write $E_j(\mathcal X_\varepsilon(t);U)$ and
$D_j(\mathcal X_\varepsilon(t);U)$ for the integrals of the same integrands over $U$.
Assume
\[
 A_0=\sum_{j=0}^1E_j(\mathcal X_\varepsilon(\tau_0);U),
 \qquad \E A_0^q\leq M^q.
\]
Then
\begin{align}
 &\E\sup_{\tau_0\leq s\leq T}E_0(\mathcal X_\varepsilon(s);U)^q
 +\E\left(\int_{\tau_0}^T D_0(\mathcal X_\varepsilon(t);U)\,dt\right)^q
 \leq C(q,R,T_0)(1+M)^q,\label{eq 3.5 1}\\
 &\E\sup_{\tau_0\leq s\leq T}E_1(\mathcal X_\varepsilon(s);U)^q
 +\E\left(\int_{\tau_0}^T D_1(\mathcal X_\varepsilon(t);U)\,dt\right)^q
 \leq C(q,R,T_0)(1+M)^q.\label{eq 3.5 2}
\end{align}
Here $C(q,R,T_0)$ depends only on $q,R,T_0$ and the fixed domain,
elastic and noise bounds; it is uniform in $\varepsilon,\tau_0,T$.
The choices of $\delta,R_0$ are independent of $q$.
Conditionally on $\mathcal F_{\tau_0}$, replace $(1+M)^q$ by
$(1+A_0)^q$; with $\ind_E$, $E\in\mathcal F_{\tau_0}$, replace
it by $\E[\ind_E(1+A_0)^q]$.
\end{lemma}
\begin{proof}
Use cut-offs $\varphi_i$ for the cover \eqref{eq: cover}, equal to $1$ on
$B_R(x_i)\cap U$, supported in $B_{2R}(x_i)$, and satisfying
$|\D\varphi_i|^2+|\D^2\varphi_i|\le CR^{-2}$.
Write $E_j(t),D_j(t)$ for the energies and dissipations on $U$.

Combining \eqref{eq: L3} with H\"older's inequality, the scaled
Sobolev inequality and bounded overlap gives
\begin{equation}\label{eq:global-product}
 \int_U |f|^2|g|^2\,dx\le C\delta^2
       \int_U(|\D g|^2+R^{-2}|g|^2)\,dx,\qquad f=v_\varepsilon,\ \D u_\varepsilon.
\end{equation}
Apply \eqref{eq:global-product} first with $f=w$, $g=|w|^2$,
then with $f=w$ and $g=\D w,w$, where $w=v_\varepsilon,\D u_\varepsilon$:
\[
 \|w\|_6^6\le C\delta^4
   \bigl(\|\D^2 w\|_2^2+R^{-2}\|\D w\|_2^2+R^{-4}\|w\|_2^2\bigr).
\]

Sum the interior and boundary It\^o inequalities of
Lemmas~\ref{lem:D2 u}--\ref{lem:D3 u bd} with their boundary weights,
and add the Stokes estimate \eqref{eq:velocity-integrated}.
Denote the resulting energies by $\mathcal E_j\asymp E_j$ and the
signed martingale increments from $\tau_0$ to $s$ by $\Delta M_j(s)$.

Set $p=\|P_\varepsilon-[P_\varepsilon]_U\|_2$.
Applying \eqref{eq:global-product}, we obtain the lower-order estimate
\begin{align*}
 \mathcal E_0(s)+c_0\!\int_{\tau_0}^s D_0\,dt
 &\le \mathcal E_0(\tau_0)+\Delta M_0(s)\\
 &\quad+\int_{\tau_0}^s
 \bigl[C\delta^2D_0+C(R)(1+E_0+p E_0^{1/2})\bigr]\,dt.
\end{align*}
The higher-order estimate includes the chart terms in
\eqref{eq: Dnn u 1} and \eqref{eq: DTT u 1}:
\begin{align*}
 \mathcal E_1(s)+c_1\!\int_{\tau_0}^s D_1\,dt
 &\le \mathcal E_1(\tau_0)+\Delta M_1(s)\\
 &\quad+\int_{\tau_0}^s
 \bigl[C\delta^2D_1+C(R)(1+D_0+E_0)\bigr]\,dt.
\end{align*}
Choose $\delta$ small independently of $R,q$, then multiply the
lower-order estimate by $K_R$ large enough to absorb $C(R)D_0$.

With $K_R$ fixed, Young's inequality and \eqref{eq:pressure-pointwise}
with $\eta=1$ give
\[
 K_RC(R)p E_0^{1/2}
 \le \lambda p^2+C(\lambda,R)E_0
 \le \lambda D_1+\lambda C(R)D_0+C(\lambda,R)E_0.
\]
Take $\lambda$ small to absorb both dissipations.
Set $\mathcal E=K_R\mathcal E_0+\mathcal E_1$ and
$M=K_R M_0+M_1$. The local noise bounds give
\begin{align*}
 \mathcal E(s)+c_R\!\int_{\tau_0}^s(D_0+D_1)\,dt
 &\le \mathcal E(\tau_0)+C(R)\int_{\tau_0}^s(1+\mathcal E)\,dt+\Delta M(s),\\
 d\langle M\rangle &\le C(R)(1+\mathcal E)^2\,dt.
\end{align*}

Set $T_r=(\tau_0+r)\wedge T$ and
$F(r)=\E\sup_{\tau_0\le t\le T_r}(1+\mathcal E(t))^q$.
After localization, BDG and Young's inequality yield
\begin{equation}\label{eq:energy-moment}
 F(r)\le C(q,R)\E(1+A_0)^q+C(q,R,T_0)\int_0^r F(s)\,ds.
\end{equation}
Gronwall's inequality, the weighted energy estimate and Fatou's lemma
give \eqref{eq 3.5 1}--\eqref{eq 3.5 2}.
Inserting $\ind_E$ for $E\in\mathcal F_{\tau_0}$ gives the conditional bounds.
\end{proof}

\section{Existence and local convergence for the stochastic system}

In this section, we prove Theorems~\ref{thm 1} and \ref{thm 2}.

Taking $W=W_*$ and $a=a_*$, we obtain the following fixed-$\varepsilon$
result from \cite{FW}*{Theorem~1(i)--(iii)}.
\begin{prop}\label{prop:GL-local}
Fix $\varepsilon>0$. Under \eqref{eq:strong-EC} and
Assumption~\ref{ass:noise}, with $h\in\HN{2}$,
consider \eqref{eq:SGL1}--\eqref{eq:SGL3}
with the density \eqref{eq: W} and the boundary conditions
\eqref{eq: boundary 1}. Bounded $\mathcal F_0$-measurable
$\VV\times\HN{2}$-valued data on every prescribed stochastic basis
admit a pathwise unique local solution on a closed stochastic
interval $[0,\rho]$, with $\rho>0$ almost surely, in the class
\begin{equation}\label{eq:GL-class}
 X_\varepsilon=(v_\varepsilon,u_\varepsilon)
 \in C([0,\rho];\VV\times\HN{2})\cap L^2(0,\rho;D(A)\times\HN{3})
 \quad\text{a.s.}
\end{equation}
Then arbitrary $\mathcal F_\theta$-measurable $\VV\times\HN{2}$-valued
data at a bounded stopping time $\theta$ admit such a local solution
on $[\theta,\rho]$, with $\rho>\theta$ a.s. Solutions with the
same data and noises agree on their common stochastic interval.
When the initial time is zero, there is a unique maximal solution with
a lifetime $\tau_\varepsilon^*$ and stopping  times satisfying
\[
 \tau_\varepsilon^k<\tau_\varepsilon^*,\qquad
 \tau_\varepsilon^k\uparrow\tau_\varepsilon^*\quad\text{a.s.}
\]
In particular, $\tau_\varepsilon^*$ is predictable. If $\rho$ is a
finite stopping time and a solution on $[0,\rho)$ satisfies
\[
 X_\varepsilon\in C([0,\rho];\VV\times\HN{2})
                    \cap L^2(0,\rho;D(A)\times\HN{3}),
\]
it admits a strong extension beyond $\rho$.
\end{prop}

To continue a solution at a stopping time $\rho$, we need its value
at $\rho$ in the strong solution space;    we  prove this in the next lemma.

\begin{lemma}[Limit at a stopping time]\label{lem:terminal-trace}
Let $(v,u)$ be a solution of either
\eqref{eq:SGL1}--\eqref{eq:SGL3}, for a fixed $\varepsilon>0$,
or \eqref{eq:SEL1}--\eqref{eq:SEL3}, before a bounded stopping
time $\rho>0$. Suppose that, almost surely,
\begin{equation}\label{eq:trace-bound}
 \sup_{t<\rho}(\|v(t)\|_{H^1(U)}^2+\|u(t)\|_{H^2(U)}^2)
 +\int_0^\rho(\|v\|_{H^2(U)}^2+\|u\|_{H^3(U)}^2)\,dt<\infty,
\end{equation}
and that its It\^o drift belongs to $L^2(0,\rho;\HH\times H^1)$.
For the noise terms $S(v)$ and $u\times h$ in
\eqref{eq:SEL1}--\eqref{eq:SEL3}, assume
\begin{equation*}
 \int_0^\rho\bigl(\|S(v)\|_{\HS(K,\VV)}^2+
                    \|u\times h\|_{\HN{2}}^2\bigr)\,dt<\infty
 \quad\hbox{almost surely}.
\end{equation*}
Then $(v(t),u(t))$ has an
$\mathcal F_\rho$-measurable limit in $\VV\times\HN{2}$ as
$t\uparrow\rho$. If $|u|=1$ before $\rho$, the limit also has
unit length. The same conclusion holds after a stopping-time shift.
\end{lemma}\begin{proof}
We first localize the quantities in \eqref{eq:trace-bound}, the noise
integrals and the drift norms. From the integral equations and
interpolation, we obtain, as $t\uparrow\rho$,
\begin{equation*}
 (v(t),u(t))\longrightarrow(v_\rho,u_\rho)
 \quad\hbox{in }\HH\times H^1\hbox{ and }H^s\times H^{1+s},
 \qquad s<1.
\end{equation*}
The bound \eqref{eq:trace-bound} also gives weak convergence in
$\VV\times\HN{2}$, with the boundary traces preserved. To see that the limit is
$\mathcal F_\rho$-measurable in this space, we use scalar-coordinate
measurability, separability and the fact that the higher norms are Borel functions.

Recall that $A=-\Prj\Delta$ is the Stokes operator on $\HH$, with
$D(A)=H^2\cap\VV$, and $\Delta_N$ is the componentwise Neumann
Laplacian. We set $B=I-\Delta_N$, with $D(B)=\HN{2}$, and let
$P_n,Q_n$ be the projections onto the first $n$ eigenfunctions of
$A$ and $B$, respectively. We apply It\^o's formula in the scales
\begin{equation*}
 D(A)\subset\VV\subset\HH,\qquad
 D(B^{3/2})=\HN{3}\subset D(B)=\HN{2}\subset D(B^{1/2})=H^1.
\end{equation*}
For the It\^o drifts $f^v,f^u$, the energy pairings are
\begin{equation*}
 2(Av,f^v),\quad 2(B^{3/2}u,B^{1/2}f^u),\quad
 \int_0^\rho\bigl(|(Av,f^v)|+
 |(B^{3/2}u,B^{1/2}f^u)|\bigr)\,dt<\infty.
\end{equation*}
Here the energy-pairing bound follows from the Cauchy--Schwarz inequality and
\eqref{eq:trace-bound}; the noise integrability assumption controls the
quadratic corrections and localized energy martingales.

The lower-order convergence allows us to extend each finite-dimensional
identity to $\rho$. For $m>n$, we apply It\^o's formula to
$(P_m-P_n)v$ and $(Q_m-Q_n)u$. Using the Cauchy--Schwarz inequality
and the Burkholder--Davis--Gundy inequality after localization, we obtain
\begin{align}
 &\E\sup_{t\leq\rho}
 \bigl(\|(P_m-P_n)v(t)\|_{\VV}^2+
       \|(Q_m-Q_n)u(t)\|_{H^2}^2\bigr)
 \label{eq:s4a-trace-tail-estimate}
\\
 &\leq{} C\E\bigl(\|(P_m-P_n)v(0)\|_{\VV}^2+
                         \|(Q_m-Q_n)u(0)\|_{H^2}^2\bigr)
 \notag\\
 &\phantom{\leq{}}+C\E\bigl[
 \|(P_m-P_n)v\|_{L^2(0,\rho;H^2)}
 \|(P_m-P_n)f^v\|_{L^2(0,\rho;\HH)}\bigr]
 \notag\\
 &\phantom{\leq{}}+C\E\bigl[
 \|(Q_m-Q_n)u\|_{L^2(0,\rho;H^3)}
 \|(Q_m-Q_n)f^u\|_{L^2(0,\rho;H^1)}\bigr]
 \notag\\
 &\phantom{\leq{}}+C\E\int_0^\rho\bigl(
       \|(P_m-P_n)S(v)\|_{\HS(K,\VV)}^2
       +\|(Q_m-Q_n)(u\times h)\|_{\HN{2}}^2\bigr)\,dt.\notag
\end{align}
The right side of \eqref{eq:s4a-trace-tail-estimate} tends to zero as
$m,n\to\infty$ by the localized bounds and spectral convergence. Thus
$(P_nv,Q_nu)$ converges in probability in
$C([0,\rho];\VV\times\HN{2})$ as $n\to\infty$. Its limit agrees
with the lower-order limit, and we obtain
\begin{equation}\label{eq:s4a-trace-strong}
 (v(t),u(t))\longrightarrow(v_\rho,u_\rho)
       \quad\hbox{in }\VV\times\HN{2}\quad(t\uparrow\rho).
\end{equation}
  Applying the  same argument at interior times, we prove  \eqref{eq:strong-class}.
The $L^2$ convergence in \eqref{eq:s4a-trace-strong} preserves $|u|=1$;
 after  a stopping-time shift, we use  the shifted filtration and Wiener increments.

\end{proof}

We next show that a finite approximation exit occurs at one of the two stopping levels.

\begin{lemma}\label{cor:no-GL-termination}
Assume the initial moment in Lemma~\ref{Lem est} is finite, the initial
data are admissible, and
\[
 \sup_{x_0\in\bar U}\int_{B_R(x_0)\cap U}
       (|v_0|^3+|\D u_0|^3)\,dx<\delta^3.
\]
At a finite exit time $\tau_{\varepsilon,R}$, the approximation has a strong limit
reaching one of the levels in \eqref{eq: L3} and \eqref{eq: |u|}.
This also holds after a stopping-time shift and localization of the initial data.
\end{lemma}\begin{proof}
We apply Lemma~\ref{Lem est} up to
$\tau_{\varepsilon,R}\wedge T_0\wedge\tau_\varepsilon^k$ and let
$k\to\infty$. For a fixed $\varepsilon$,   by \eqref{eq:trace-bound} and
 localization,  we have  \begin{equation*}
 \varepsilon^{-2}u_\varepsilon(1-|u_\varepsilon|^2)
       \in L^2(0,\tau_{\varepsilon,R}\wedge T_0;H^1).
\end{equation*}
  We  control the remaining drifts   by the product estimates and then apply
the  fixed-parameter penalty bound and Lemma~\ref{lem:terminal-trace}   to conclude that
$(v_\varepsilon(t),u_\varepsilon(t))$ converges strongly in
$\VV\times\HN{2}$ as
$t\uparrow\tau_{\varepsilon,R}\wedge T_0$.

If $\tau_\varepsilon^*$ preceded both levels,   we could  continue the solution
from this value   by Proposition~\ref{prop:GL-local}. By continuity,  a finite
exit must  therefore  reach one of the two stated levels. We then let
$T_0\to\infty$ and remove the initial norm localization.

\end{proof}
The estimates in Sections 2 and 3 hold up to stopping times which
depend on $\varepsilon$. To apply compactness on a common time interval,
we extend the approximations by the Stokes and Neumann semigroups.

For a deterministic $T_0>0$, choose $R$ and set $\zeta_\varepsilon$ by
\begin{equation*}
 \sup_{x_0\in\bar U}\int_{B_R(x_0)\cap U}
 (|v_0|^3+|\D u_0|^3)\,dx\leq\mu<\delta^3,
 \qquad \zeta_\varepsilon=\tau_{\varepsilon,R}\wedge T_0.
\end{equation*}
 By  Lemma~\ref{cor:no-GL-termination}, $(v_\varepsilon,u_\varepsilon)$
has a value  at $\zeta_\varepsilon$, which  we use, following
\cite{BHR14},  to extend the approximation by the
Stokes and Neumann semigroups:
\begin{equation}\label{eq:mild-extension}
 \overline X_\varepsilon(t)
 =(\overline v_\varepsilon(t),\overline u_\varepsilon(t))
 =\begin{cases}
 (v_\varepsilon(t),u_\varepsilon(t)),&0\leq t\leq\zeta_\varepsilon,\\
 (e^{-(t-\zeta_\varepsilon)A}v_\varepsilon(\zeta_\varepsilon),
 e^{(t-\zeta_\varepsilon)\Delta_N}u_\varepsilon(\zeta_\varepsilon)),
 &\zeta_\varepsilon<t\leq T_0.
 \end{cases}
\end{equation}
The extension in \eqref{eq:mild-extension} solves the approximation
before $\zeta_\varepsilon$ and the linear equations afterwards, without
preserving $|u|=1$.   By the  semigroup bounds and Lemma~\ref{Lem est},
for $q\geq1$   we have
\begin{equation}\label{eq est}
 \begin{aligned}
 &\E\left[\sup_{t\leq T_0}
 (\|\overline v_\varepsilon(t)\|_{H^1(U)}^2+
  \|\overline u_\varepsilon(t)\|_{H^2(U)}^2)
 +\int_0^{T_0}(\|\overline v_\varepsilon\|_{H^2(U)}^2+
          \|\overline u_\varepsilon\|_{H^3(U)}^2)dt\right]^q\\
 &\leq{}C(q,R,T_0).
 \end{aligned}
\end{equation}
When applying the Neumann semigroup estimate in \eqref{eq est},
we bound the contribution of the constant mode by
$T_0\|u_\varepsilon(\zeta_\varepsilon)\|_{L^2(U)}^2$. The constants include the initial
moments; random initial data are first localized in $H^1\times H^2$.

We next estimate the time increments of \eqref{eq:mild-extension}.

\begin{lemma}\label{lem 4.1}
For $0<\gamma<1/2$ and $q\geq1$, the extended processes satisfy
\begin{equation}\label{4.4}
 \E\|\overline v_\varepsilon\|_{W^{\gamma,2q}(0,T_0;\HH)}^{2q}
 +\E\|\overline u_\varepsilon\|_{W^{\gamma,2q}(0,T_0;H^1(U))}^{2q}
 \leq C(q,\gamma,R,T_0),
\end{equation}
provided that the initial moments in Lemma~\ref{Lem est} are
finite to a sufficiently high order, depending on $q$.
\end{lemma}
\begin{proof}
Combining \eqref{eq 3.5 1} and \eqref{eq 3.5 2}, we obtain
\begin{equation*}
 \E\left(\int_0^{\zeta_\varepsilon}
       \frac{\|1-|u_\varepsilon|^2\|_{H^1(U)}^2}{\varepsilon^4}\,dt\right)^q
 \leq C(q).
\end{equation*}
Here we use both $\varepsilon^{-4}$ terms in the estimates, including
the term containing $\D|u_\varepsilon|^2$.

Put $\chi_\varepsilon(t)=\ind_{\{t\leq\zeta_\varepsilon\}}$.
Substituting the extension \eqref{eq:mild-extension}, we obtain on $[0,T_0]$
\begin{align*}
 &d\overline v_\varepsilon
 =b^v_\varepsilon dt+
 \chi_\varepsilon S(\overline v_\varepsilon)d\mathcal W_1,
 \\
 &b^v_\varepsilon
 =-A\overline v_\varepsilon-
 \chi_\varepsilon\Prj\big((\overline v_\varepsilon\cdot\D)
       \overline v_\varepsilon+\div\mathcal T(\overline u_\varepsilon)\big),
 \notag\\
 &d\overline u_\varepsilon
 =b^u_\varepsilon dt+
 \chi_\varepsilon(\overline u_\varepsilon\times h)d\mathcal W_2,
 \\
 &b^u_\varepsilon
 =\chi_\varepsilon\big[H(\overline u_\varepsilon)
       -(\overline v_\varepsilon\cdot\D)\overline u_\varepsilon
       +\frac{\overline u_\varepsilon(1-|\overline u_\varepsilon|^2)}{\varepsilon^2}
       +\tfrac12((\overline u_\varepsilon\times h)\times h)\big]
 \notag\\
 &\phantom{b^u_\varepsilon={}}+(1-\chi_\varepsilon)\Delta_N\overline u_\varepsilon.
 \notag
\end{align*}
To estimate these drifts, we use the following bounds, where
$f\in H^1(U)$ is a scalar function:
\begin{align*}
 &\|fu\|_{H^1(U)}\leq C\|u\|_{H^2(U)}\|f\|_{H^1(U)},
\\
 &\|H(u)\|_{H^1(U)}\leq C(1+\|u\|_{H^2(U)}^4)(1+\|u\|_{H^3(U)}),\notag\\
 &\|(v\cdot\D)u\|_{H^1(U)}\leq C\|v\|_{H^2(U)}\|u\|_{H^2(U)}.\notag
\end{align*}
Combining these bounds with \eqref{eq est} and H\"older's inequality,
we obtain
\begin{align}
 &\E\left(\int_0^{T_0}
       (\|b^v_\varepsilon\|_{L^2(U)}^2+\|b^u_\varepsilon\|_{H^1(U)}^2)dt
       \right)^q
 \label{eq:drift-bound}
\\
 &{}+\E\sup_{t\leq T_0}
 \left(\|\chi_\varepsilon S(\overline v_\varepsilon)\|_{\HS(K,\HH)}^2+
       \|\chi_\varepsilon(\overline u_\varepsilon\times h)\|_{H^1(U)}^2
       \right)^q\leq C(q).\notag
\end{align}
Here $C(q)$ depends only on $q,R,T_0$, the fixed domain, Frank and noise
bounds, and the initial moments; it is uniform in $\varepsilon$
and   $\zeta_\varepsilon$.
The stated initial moments suffice for these applications of
H\"older's inequality.

Let $0\leq s<t\leq T_0$ be deterministic. We integrate both equations
over $[s,t]$   and apply  the Cauchy--Schwarz and
Burkholder--Davis--Gundy inequalities, together with
\eqref{eq:drift-bound},   to estimate the increments:  \begin{align*}
 &\E\|\overline v_\varepsilon(t)-\overline v_\varepsilon(s)\|_{\HH}^{2q}
  +\E\|\overline u_\varepsilon(t)-\overline u_\varepsilon(s)\|_{H^1(U)}^{2q}
\\
 &\leq{} C(q)|t-s|^q\E\left(\int_s^t
      (\|b^v_\varepsilon\|_{L^2(U)}^2+\|b^u_\varepsilon\|_{H^1(U)}^2)dr
                       \right)^q\notag\\
 &\phantom{\leq{}}+C(q)\E\left(\int_s^t
 \big(\|\chi_\varepsilon S(\overline v_\varepsilon)\|_{\HS(K,\HH)}^2+
 \|\chi_\varepsilon(\overline u_\varepsilon\times h)\|_{H^1(U)}^2\big)dr
                       \right)^q\notag\\
 &\leq{} C(q)|t-s|^q.\notag
\end{align*}
The same calculation applies when $s<\zeta_\varepsilon<t$, since the
indicators already stop the nonlinear and noise terms. We integrate
the preceding estimate against $|t-s|^{-1-2\gamma q}$ to obtain
\eqref{4.4}.
\end{proof}

  To  apply the compactness theorem, for  $s\in(1/2,1)$ and
$2q\gamma>1$  we use the fractional Sobolev embedding and interpolation
to obtain the compact embedding
\begin{equation*}
 L^\infty(0,T_0;H^1\times H^2)\cap L^2(0,T_0;H^2\times H^3)\cap W^{\gamma,2q}(0,T_0;\HH\times H^1) \Subset \mathscr Y_s(T_0).
\end{equation*}
Here $\mathscr Y_s(T_0)$ is defined in \eqref{eq:path-space}. We apply the spatial compactness
and time-regularity criterion of \cite{Sim} to both components of this
space. It follows from \eqref{eq est}, \eqref{4.4} and Markov's
inequality that the laws of $\overline X_\varepsilon$ are tight in
$\mathscr Y_s(T_0)$.

We complete $K$ under the following norm and include the   real-valued processes $c_\varepsilon$ defined below  in the compactness argument:
\begin{equation*}
 \begin{aligned}[t]
 &\Big\|\sum_jx_je_j\Big\|_{K_0}^2=\sum_j2^{-j}|x_j|^2,
 \qquad K\hookrightarrow K_0\ \hbox{Hilbert--Schmidt},\\
 &c_\varepsilon(t)=t\wedge\zeta_\varepsilon.
 \end{aligned}
\end{equation*}
Since $\mathcal W_1\in C([0,T_0];K_0)$ and the   processes $c_\varepsilon$  are
$1$-Lipschitz, the joint laws are tight on
\begin{equation*}
 \mathscr Y_s(T_0)\times C([0,T_0];K_0)\times C([0,T_0];\R)
                                      \times C([0,T_0];\R).
\end{equation*}
We also include the martingales and the terminal drift norm
\begin{equation*}
 \begin{aligned}[t]
 &M_\varepsilon^v=\int_0^\cdot
       \chi_\varepsilon S(\overline v_\varepsilon)\,d\mathcal W_1,\\
 &M_\varepsilon^u=\int_0^\cdot
       \chi_\varepsilon(\overline u_\varepsilon\times h)\,d\mathcal W_2,\\
 &N_\varepsilon=\|\chi_\varepsilon b_\varepsilon^u\|_{L^2(0,T_0;H^1)}
 \end{aligned}
\end{equation*}
in the joint representation.   Using  the Burkholder--Davis--Gundy
inequality, the $\VV\times H^2$ noise bounds and the time-increment
estimates, we establish  tightness of the martingales in
$C([0,T_0];\HH\times H^1)$, and by \eqref{eq:drift-bound} we also have
 tightness of $N_\varepsilon$. For a limiting tuple, we use the usual augmentation of the filtration
generated at time $t$ by the initial data and
\[
 \{\overline X(r),\mathcal W_1(r),\mathcal W_2(r),
                      M^v(r),M^u(r),c(r):0\leq r\leq t\}.
\]
We retain the terminal norm to obtain the required drift bound, but
  exclude it and the  approximating paths from   the limiting  filtration. In each joint construction
below, we include the histories of all limiting paths, martingales and   processes $c$  in the same way.

  By the adaptedness of $c(t)=t\wedge\zeta$ and the  right-continuity of the filtration, $\zeta$ is a stopping time:
\begin{equation*}
 c(t)=t\wedge\zeta,
 \qquad \{\zeta<t\}=\{c(t)<t\}.
\end{equation*}
We next show that   every limit in law of the lengths of these random intervals is strictly positive almost surely.

\begin{lemma}\label{lem: stop}
Let $\theta$ be a bounded stopping time, $0<R\leq R_0$, and
$(v_\theta,u_\theta)$ be $\mathcal F_\theta$-measurable admissible data with
\begin{equation*}
 \begin{aligned}[t]
 &\|v_\theta\|_{H^1(U)}+\|u_\theta\|_{H^2(U)}\leq M,\\
 &\sup_{x_0\in\bar U}\int_{B_R(x_0)\cap U}
       (|v_\theta|^3+|\D u_\theta|^3)\,dx
 \leq\mu<\delta^3.
 \end{aligned}
\end{equation*}
Start the approximation at $\theta$. Define its absolute exit time
$\tau_{\varepsilon,R}$ by \eqref{eq: tau}, taking the infimum after
$\theta$ and using the restarted maximal lifetime. For a deterministic $T_0>0$, set
\begin{equation*}
 \zeta_\varepsilon=\tau_{\varepsilon,R}\wedge(\theta+T_0),
 \qquad d=\delta-\mu^{1/3}>0.
\end{equation*}
For $0<t<T_0$, there is a deterministic constant $C(M,R,T_0)$, independent of
$\varepsilon\in(0,1]$ and $\theta$, such that
\begin{equation}\label{eq:s4a-duration-probability}
 \mathbb P(\zeta_\varepsilon-\theta\leq t\mid\mathcal F_\theta)
 \leq C(M,R,T_0)\bigl(d^{-3}t^{3/4}+t^{1/4}\bigr)
 \quad\hbox{a.s.}
\end{equation}
Every subsequential limit in law of $\zeta_\varepsilon-\theta$
is therefore strictly positive almost surely.
\end{lemma}

\begin{proof}
We write $\E_\theta=\E[\,\cdot\mid\mathcal F_\theta]$. By
Lemma~\ref{cor:no-GL-termination}, we can define the paths stopped at
$\zeta_\varepsilon$ by
\begin{equation*}
 (\check v_\varepsilon(r),\check u_\varepsilon(r))
   =(v_\varepsilon,u_\varepsilon)
          ((\theta+r)\wedge\zeta_\varepsilon),
 \qquad 0\leq r\leq T_0.
\end{equation*}
For these stopped paths, set
\begin{align*}
 &D_\varepsilon(t)
 =\sup_{0\leq r\leq t}
   \left(\|\check v_\varepsilon(r)-v_\theta\|_{L^2(U)}^2
        +\|\check u_\varepsilon(r)-u_\theta\|_{H^1(U)}^2\right),
 \\
 &B_\varepsilon
 =1+\|v_\theta\|_{H^1(U)}^2+\|u_\theta\|_{H^2(U)}^2
\\
 &\phantom{B_\varepsilon={}}+\sup_{\theta\leq r\leq\zeta_\varepsilon}
   \left(\|v_\varepsilon(r)\|_{H^1(U)}^2
        +\|u_\varepsilon(r)\|_{H^2(U)}^2\right).\notag
\end{align*}
By the bounds on the initial data and Lemma~\ref{Lem est}, applied
with expectations conditioned on $\mathcal F_\theta$, we have
\begin{equation*}
 \E_\theta B_\varepsilon^3\leq C(M,R,T_0).
\end{equation*}

For the It\^o drifts before $\zeta_\varepsilon$, we apply
\eqref{eq:drift-bound} after $\theta$, with expectations conditioned on
$\mathcal F_\theta$, to obtain
\begin{align*}
 &\E_\theta\int_\theta^{\zeta_\varepsilon}
 (\|b_\varepsilon^v\|_{L^2(U)}^2+\|b_\varepsilon^u\|_{H^1}^2)\,dr
\\
 &{}+\E_\theta\sup_{\theta\leq r\leq\zeta_\varepsilon}
 (\|S(v_\varepsilon)\|_{\HS(K,\HH)}^2
       +\|u_\varepsilon\times h\|_{H^1}^2)
 \notag\\
 &\leq{}C(M,R,T_0).\notag
\end{align*}
The bounded initial norm supplies moments through order $16$.
We apply the Cauchy--Schwarz and Burkholder--Davis--Gundy inequalities
to the   increments of the stopped paths, with expectations conditioned on
$\mathcal F_\theta$, to obtain
\begin{equation*}
 \E_\theta D_\varepsilon(t)\leq C(M,R,T_0)t,
 \qquad 0<t<T_0.
\end{equation*}
  In the shifted time variable $r$, all integrands include the factor $\ind_{\{\theta+r\leq\zeta_\varepsilon\}}$. To justify the
conditioning, we apply the inequalities with $\ind_E$ in each integral
for every $E\in\mathcal F_\theta$, and then use the defining property
of conditional expectation.

We apply the Gagliardo--Nirenberg inequality to the differences and
use the definitions of $D_\varepsilon(t)$ and $B_\varepsilon$ to obtain
\begin{equation*}
 \sup_{0\leq r\leq t}\int_U \left(|\check v_\varepsilon(r)-v_\theta|^3 +|\D \check u_\varepsilon(r)-\D u_\theta|^3\right)\,dx \leq{} C D_\varepsilon(t)^{3/4}B_\varepsilon^{3/4}.
\end{equation*}
Using the preceding two bounds and H\"older's inequality for
$\E_\theta$, with the exponents $4/3$ and $4$, we obtain
\begin{align}
 &\E_\theta\sup_{0\leq r\leq t}\int_U
   \left(|\check v_\varepsilon(r)-v_\theta|^3
        +|\D \check u_\varepsilon(r)-\D u_\theta|^3\right)\,dx
 \label{eq:stopped-L3-increment}
\\
 &\leq{}
 C(\E_\theta D_\varepsilon(t))^{3/4}
       (\E_\theta B_\varepsilon^3)^{1/4}
 \leq C(M,R,T_0)t^{3/4}.\notag
\end{align}

For the defect exit,  we use  $|\check u_\varepsilon|\leq3/2$ and
$|u_\theta|=1$   to obtain
\begin{equation*}
 F_\varepsilon(r) =|\check u_\varepsilon(r)|^2-|u_\theta|^2 =|\check u_\varepsilon(r)|^2-1, \quad \sup_{r\leq t}\|F_\varepsilon(r)\|_{L^2(U)}^2 \leq C D_\varepsilon(t).
\end{equation*}
  Using the product bound
 $\|fg\|_{H^2(U)}\leq C\|f\|_{H^2(U)}\|g\|_{H^2(U)}$ in dimension
three,   together with the Gagliardo--Nirenberg inequality, we  bound
the $H^2$ norm of $F_\varepsilon$   and record the interpolation inequality:
\begin{equation*}
 \sup_{r\leq t}\|F_\varepsilon(r)\|_{H^2}^2\leq C B_\varepsilon^2,
 \qquad
 \|f\|_\infty^2\leq C\|f\|_{L^2(U)}^{1/2}\|f\|_{H^2}^{3/2}.
\end{equation*}
Applying H\"older's inequality for $\E_\theta$, with the exponents $4$
and $4/3$, to these bounds, we obtain
\begin{equation}\label{eq:stopped-defect-increment}
 \E_\theta\sup_{r\leq t}\|F_\varepsilon(r)\|_\infty^2
 \leq C(\E_\theta D_\varepsilon(t))^{1/4}
          (\E_\theta B_\varepsilon^2)^{3/4}
 \leq C(M,R,T_0)t^{1/4}.
\end{equation}

On $\{\zeta_\varepsilon-\theta\leq t\}$, $t<T_0$ excludes the cap.
 By  Lemma~\ref{cor:no-GL-termination} and Minkowski's inequality,
 at least one of the following inequalities  holds:
\begin{align*}
 &\sup_{r\leq t}\sup_{x_0\in\bar U}
 \left(\int_{B_R(x_0)\cap U}
   \left(|\check v_\varepsilon(r)-v_\theta|^3
        +|\D \check u_\varepsilon(r)-\D u_\theta|^3\right)\,dx
 \right)^{1/3}\geq d,
\\
 &\sup_{r\leq t}\|F_\varepsilon(r)\|_{L^\infty(U)}\geq\frac34.\notag
\end{align*}
  Applying  Markov's inequality with expectations conditioned on
$\mathcal F_\theta$ to these two alternatives, and using
 \eqref{eq:stopped-L3-increment} and \eqref{eq:stopped-defect-increment},
we obtain  \eqref{eq:s4a-duration-probability}.

On a representation with $\zeta_\varepsilon-\theta\to\ell$ almost surely
as $\varepsilon\to0$,
for $0<t<T_0/2$ we have
\begin{equation*}
 \{\ell\leq t\}\subset
 \{\zeta_\varepsilon-\theta\leq2t\}\cup
 \{|(\zeta_\varepsilon-\theta)-\ell|\geq t\}.
\end{equation*}
Taking probabilities   and  applying \eqref{eq:s4a-duration-probability},
  we let  first $\varepsilon\to0$ and then $t\downarrow0$   to conclude that
 $\mathbb P(\ell=0)=0$.
\end{proof}

We now identify the limiting stochastic integrals and recover
the director equation on $[0,\zeta]$.

\begin{lemma}\label{prop:identification}
Let $(v_\varepsilon,u_\varepsilon)$ be the approximations solving
\eqref{eq:SGL1}--\eqref{eq: boundary 1}, with initial data satisfying
\[
 \sup_{x_0\in\bar U}\int_{B_R(x_0)\cap U}
       (|v_0|^3+|\D u_0|^3)\,dx\leq\mu<\delta^3,
\]
exit times defined by \eqref{eq: tau}, and extensions defined by
\eqref{eq:mild-extension}.
For $s\in(1/2,1)$ and every $\varepsilon_j\downarrow0$, a subsequence has a joint
representation on which, almost surely as $j\to\infty$ along that subsequence,
\begin{equation*}
 \begin{aligned}[t]
 &(\overline v_{\varepsilon_j},\overline u_{\varepsilon_j})
 \longrightarrow(\overline v,\overline u)
       \qquad \text{in }\mathscr Y_s(T_0),\\
 &(\mathcal W_{1,\varepsilon_j},\mathcal W_{2,\varepsilon_j})
 \longrightarrow(\mathcal W_1,\mathcal W_2)
       \qquad \text{in }C([0,T_0];K_0\times\R),\\
 &c_{\varepsilon_j}\longrightarrow(t\mapsto t\wedge\zeta)
       \qquad \text{in }C([0,T_0]).
 \end{aligned}
\end{equation*}
Every such limit $(v,u)=(\overline v,\overline u)|_{[0,\zeta]}$
satisfies \eqref{eq:SEL1}--\eqref{eq:SEL3} with
\eqref{eq: initial}--\eqref{eq: boundary} and has paths in
\eqref{eq:strong-class}. It is a strong solution with respect to
the limiting Wiener processes and the filtration specified above.
\end{lemma}
\begin{proof}
We suppress the subsequence index $j$ and use the joint laws,
martingales and terminal drift norms defined above. Set
\begin{equation*}
 \check u_\varepsilon(t) =\overline u_\varepsilon(t\wedge\zeta_\varepsilon), \quad A_\varepsilon=\check u_\varepsilon-u_{0,\varepsilon} -M_\varepsilon^u.
\end{equation*}
Here $u_{0,\varepsilon}$ is the initial director on the representation space,
and $A_\varepsilon$ is determined by the adapted path coordinates.

We apply Prokhorov's and Skorokhod's theorems to obtain a joint
representation and a convergent subsequence. As $\varepsilon\to0$
along this subsequence, we have almost surely
\begin{equation}\label{eq:s4b-joint-limit}
 \begin{aligned}[t]
 &(\overline v_\varepsilon,\overline u_\varepsilon)
 \longrightarrow(\overline v,\overline u)
       \qquad \text{in }\mathscr Y_s(T_0),\\
 &(M_\varepsilon^v,M_\varepsilon^u)\longrightarrow(M^v,M^u)
       \qquad \text{in }C([0,T_0];\HH\times H^1),\\
 &\zeta_\varepsilon\longrightarrow\zeta,\qquad
 N_\varepsilon\longrightarrow N.
 \end{aligned}
\end{equation}
Throughout the rest of this proof, limits are taken as $\varepsilon\to0$
along this subsequence, with the  noises and   processes $c_\varepsilon$
converging  as in the lemma statement.   In  the limiting filtration specified
above, $c(t)=t\wedge\zeta$ is adapted; by right-continuity,
 $\zeta$ is a stopping time.

Set $\chi=\ind_{\{t\leq\zeta\}}$ and
$\check u(t)=\overline u(t\wedge\zeta)$. Since $s>1/2$,
  by \eqref{eq:s4b-joint-limit} we have
\begin{equation*}
 \begin{aligned}[t]
 &\check u_\varepsilon\longrightarrow \check u
 \qquad \text{in }C([0,T_0];H^{1+s})
       \hookrightarrow C([0,T_0];L^\infty),\\
 &|\check u_\varepsilon|^2\longrightarrow|\check u|^2
 \qquad \text{in }C([0,T_0];L^2).
 \end{aligned}
\end{equation*}
 By  Lemma~\ref{Lem est} and the equality of laws, we have
\begin{equation}\label{eq: sphere defect}
 \E\sup_{t\leq T_0}\|1-|\check u_\varepsilon(t)|^2\|_{L^2(U)}^2
 \leq C\varepsilon^2.
\end{equation}
By the stopped-path convergence, \eqref{eq: sphere defect}
and Fatou's lemma, we have, on one event of probability one,
\begin{equation*}
 |\check u(t)|=1\quad\text{a.e. in }U
                 \quad\text{for every }t\in[0,T_0].
\end{equation*}
  By the  uniform convergence of the stopped paths, as $\varepsilon\to0$   we also have
\begin{equation*}
 \sup_{t\leq\zeta_\varepsilon}
       \|1-|u_\varepsilon(t)|^2\|_{L^\infty(U)}
 =\|1-|\check u_\varepsilon|^2\|_{C([0,T_0];L^\infty(U))}
 \longrightarrow0\quad\text{almost surely}.
\end{equation*}

To identify the stochastic integrals, we write
\begin{equation*}
 \begin{aligned}[t]
 &\Phi_1(z)=z\times h, \Psi(z)=(z\times h)\times h,\\
 &G_\varepsilon^v=\chi_\varepsilon S(\overline v_\varepsilon),
 G_\varepsilon^u=\chi_\varepsilon\Phi_1(\overline u_\varepsilon),\\
 &G^v=\chi S(\overline v),G^u=\chi\Phi_1(\overline u).
 \end{aligned}
\end{equation*}
These are the coefficients of the represented martingales
$M_\varepsilon^v$ and $M_\varepsilon^u$.
For the director coefficient,   by \eqref{eq:s4b-joint-limit},
almost surely as $\varepsilon\to0$   we have
\begin{align*}
 &\int_0^{T_0}\|G_\varepsilon^u-G^u\|_{L^2(U)}^2dt\\
 &\leq{}2\|h\|_\infty^2\left[
 T_0\sup_{t\leq T_0}\|\overline u_\varepsilon(t)-\overline u(t)\|_{L^2(U)}^2
 +|\zeta_\varepsilon-\zeta|\sup_{t\leq T_0}\|\overline u(t)\|_{L^2(U)}^2
 \right]\longrightarrow0.
\end{align*}
Using the same decomposition and the $L^2$ Lipschitz bound on $S$,
we obtain, as $\varepsilon\to0$,
\begin{equation*}
 \begin{aligned}[t]
 &\chi_\varepsilon\longrightarrow\chi\qquad \text{in }L^p(0,T_0)
       \quad(p<\infty),\\
 &G_\varepsilon^v\longrightarrow G^v
       \qquad \text{in }L^2(0,T_0;\HS(K,\HH)),
       \quad\text{a.s}.
 \end{aligned}
\end{equation*}
  By the  higher moments in \eqref{eq est} and \eqref{eq:drift-bound},
the integrands are uniformly integrable, so  as $\varepsilon\to0$,
\begin{equation*}
 \E\int_0^{T_0}\left(
   \|G_\varepsilon^v-G^v\|_{\HS(K,\HH)}^2
       +\|G_\varepsilon^u-G^u\|_{L^2(U)}^2\right)dt\longrightarrow0.
\end{equation*}

Let $B_{\varepsilon,j}$, $j\geq1$, denote the coordinates
of $\mathcal W_{1,\varepsilon}$ in the basis $(e_j)$, and set
$B_{\varepsilon,0}=\mathcal W_{2,\varepsilon}$.
For $a\in\HH$ and $d\in L^2(U;\R^3)$, put
$M_{\varepsilon,a}^v=(M_\varepsilon^v,a)$ and
$M_{\varepsilon,d}^u=(M_\varepsilon^u,d)$.
These scalar processes and the Brownian coordinates are
continuous square-integrable martingales in the approximating
filtration.

Write $[M,N]$ for quadratic covariation and $[M]=[M,M]$.
For the Brownian coordinates,
\[
 [B_{\varepsilon,i},B_{\varepsilon,j}]_t
 =\delta_{ij}t,\qquad i,j\geq0.
\]
For the scalar martingales, it follows from the stochastic
integral identities that
\[ 
 [M_{\varepsilon,a}^v]_t
 =\int_0^t\|(G_\varepsilon^v(r))^*a\|_K^2\,dr,\quad
 [M_{\varepsilon,d}^u]_t
 =\int_0^t|(G_\varepsilon^u(r),d)|^2\,dr. 
\]
Their covariations with the driving Brownian coordinates are
\[ 
 [M_{\varepsilon,a}^v,B_{\varepsilon,j}]_t
=\int_0^t(G_\varepsilon^v(r)e_j,a)\,dr,
        \quad j\geq1,\qquad 
 [M_{\varepsilon,d}^u,B_{\varepsilon,0}]_t
 =\int_0^t(G_\varepsilon^u(r),d)\,dr.
\]

Using \eqref{eq:s4b-joint-limit}, the mean-square coefficient
convergence established above and uniform integrability
from the moment bounds \eqref{eq est} and
\eqref{eq:drift-bound}, we pass the martingale identities,
including those for squares and products, to the limit
in expectation against bounded continuous functions of
the initial data and finitely many earlier values of the
adapted coordinates; cf.~\cite{DW}*{Section~3}.
By a monotone-class argument, continuity and the same
moment bounds, these identities hold in the usual
augmentation of the limiting filtration.
Applying L\'evy's characterization to each finite vector
$(B_0,\ldots,B_m)$, we conclude that $B_j$, $j\geq0$,
are independent Brownian motions with respect to this
filtration.

By $L^2$ and finite-coordinate approximation in the square
and covariation identities, the scalar differences from the
proposed stochastic integrals have zero second moment.
It follows by density and continuity that, almost surely
for all $t\in[0,T_0]$,
\begin{equation}\label{eq:s4b-identified-integrals}
 M^v(t)=\int_0^t\chi(r)S(\overline v(r))\,d\mathcal W_1(r), \quad M^u(t)=\int_0^t\chi(r) (\overline u(r)\times h)\,d\mathcal W_2(r).
\end{equation}

Since $\|\Psi\|_{L^2(U)\to L^2(U)}\leq\|h\|_\infty^2$,
 by  \eqref{eq:s4b-joint-limit} and
the convergence of the noise coefficients, almost surely as $\varepsilon\to0$   we also have
\begin{align*}
 &\int_0^{t\wedge\zeta_\varepsilon}
       (u_\varepsilon\times h)\circ d\mathcal W_{2,\varepsilon}
 =M_\varepsilon^u(t)+\tfrac12\int_0^t
                    \chi_\varepsilon\Psi(\overline u_\varepsilon)dr,
                    \\
 &\int_0^t\chi_\varepsilon\Psi(\overline u_\varepsilon)dr
 \longrightarrow\int_0^t\chi\Psi(\overline u)dr
       \quad\text{uniformly in }t\in[0,T_0]\text{ in }L^2(U).
\end{align*}
  By  \eqref{eq:s4b-identified-integrals} and the convergence of the correction term above,
the stopped Stratonovich integrals converge,  as $\varepsilon\to0$,
in probability in $C([0,T_0];L^2)$ to the process
$\int_0^{t\wedge\zeta}(u\times h)\circ d\mathcal W_2$.

For the director drift,  by  the definitions above and
\eqref{eq:s4b-joint-limit}, we have  almost surely
\begin{equation*}
 \begin{aligned}[t]
 &a_\varepsilon:=\chi_\varepsilon b_\varepsilon^u,\qquad
 \sup_\varepsilon\|a_\varepsilon\|_{L^2(0,T_0;H^1)}<\infty,\\
 &A_\varepsilon(t)=\int_0^t a_\varepsilon dr,\\
 &A_\varepsilon\longrightarrow A:=\check u-u_0-M^u
       \quad\text{in }C([0,T_0];H^1).
 \end{aligned}
\end{equation*}
By weak compactness, we can take a weak limit of $a_\varepsilon$;
since  $A_\varepsilon\to A$ and $a_\varepsilon=A_\varepsilon'$,  we identify  this limit   with  $A'$.
Thus
\begin{equation}\label{eq:s4b-limit-drift}
 \begin{aligned}[t]
 &a_\varepsilon\rightharpoonup\beta=A'
       \qquad \text{in }L^2(0,T_0;H^1),\\
 &\check u=u_0+\int_0^\cdot\beta\,dr+M^u,
       \qquad \beta=0\quad\text{on }(\zeta,T_0).
 \end{aligned}
\end{equation}
We obtain a predictable representative of $\beta$ from backward
difference quotients of the continuous adapted process $A$. Its
integrability follows from \eqref{eq:drift-bound} and Fatou's lemma.

To remove the penalization, we use
  $(|z|^2I-z\otimes z)z=0$ together with $a_\varepsilon=\chi_\varepsilon b_\varepsilon^u$ to write
\begin{equation*}
 \bigl(|\check u_\varepsilon|^2I -\check u_\varepsilon\otimes \check u_\varepsilon\bigr) a_\varepsilon ={}\chi_\varepsilon (|\overline u_\varepsilon|^2I -\overline u_\varepsilon\otimes\overline u_\varepsilon) \bigl[H(\overline u_\varepsilon) -(\overline v_\varepsilon\cdot\D)\overline u_\varepsilon +\tfrac12\Psi(\overline u_\varepsilon)\bigr].
\end{equation*}
The uniform convergence of $\check u_\varepsilon$ in
$C([0,T_0];L^\infty)$ and \eqref{eq:s4b-limit-drift} allow us to pass the left side
to the limit against smooth spatial tests. For the right side, we use
\begin{equation*}
 H(u)=W_{pp}(u):\D^2u+Q(u,\D u), \quad Q(u,\D u)\text{ is quadratic in }\D u.
\end{equation*}
As $\varepsilon\to0$,  by  the convergence in $\mathscr Y_s(T_0)$,
 $W_{pp}(\overline u_\varepsilon)$ and  the coefficients of the quadratic
gradient terms in $Q(\overline u_\varepsilon,\D\overline u_\varepsilon)$
 converge uniformly. We then have almost surely
\begin{equation*}
 \begin{aligned}[t]
 &\D^2\overline u_\varepsilon\longrightarrow\D^2\overline u
       \qquad \text{in }L^2(0,T_0;L^2),\\
 &\D\overline u_\varepsilon\longrightarrow\D\overline u
       \qquad \text{in }L^2(0,T_0;L^\infty)\cap C([0,T_0];L^2),\\
 &H(\overline u_\varepsilon)\longrightarrow H(\overline u)
       \qquad \text{in }L^2(0,T_0;L^2),\\
 &(\overline v_\varepsilon\cdot\D)\overline u_\varepsilon
       \longrightarrow(\overline v\cdot\D)\overline u
       \qquad \text{in }L^2(0,T_0;L^2).
 \end{aligned}
\end{equation*}
We can therefore pass the preceding drift identity to the limit;
since  $|u|=1$ on $[0,\zeta]$, the limiting identity is
\begin{equation*}
 (I-u\otimes u)\beta
   =(I-u\otimes u)
       [H(u)-(v\cdot\D)u+\tfrac12\Psi(u)].
\end{equation*}
Using \eqref{eq:s4b-identified-integrals} and
$(I-u\otimes u)(u\times h)=u\times h$, we obtain
\begin{equation}\label{eq:s4b-tangential-equation}
 (I-u\otimes u)du ={}(I-u\otimes u)[H(u)-(v\cdot\D)u+\tfrac12\Psi(u)]dt +(u\times h)d\mathcal W_2.
\end{equation}

Applying It\^o's formula to $\int_U\phi|\check u|^2$ for every
smooth scalar function $\phi$, and using \eqref{eq:s4b-limit-drift} and
the unit-length identity, we find on $[0,\zeta]$
\begin{equation*}
 u\cdot du=-\tfrac12|u\times h|^2dt.
\end{equation*}
By the definition of the tangential projection and
the normal It\^o identity, we have
\begin{equation*}
 (u\otimes u)\bigl(du,\Psi(u),(v\cdot\D)u\bigr)
 =-|u\times h|^2u\bigl(\tfrac12\,dt,1,0\bigr).
\end{equation*}
  Substituting this identity into \eqref{eq:s4b-tangential-equation},
we obtain  \begin{equation}\label{eq:s4b-director-equation}
 du=\big[(I-u\otimes u)H(u)-(v\cdot\D)u
               +\tfrac12((u\times h)\times h)\big]dt
                         +(u\times h)d\mathcal W_2.
\end{equation}
Equation~\eqref{eq:s4b-director-equation} is the It\^o form of
\eqref{eq:SEL3}. The velocity equation follows from
the extended velocity equation, the spatial convergence above and
\eqref{eq:s4b-identified-integrals}.

  By lower  semicontinuity and Fatou's lemma in \eqref{eq est}, we have  \begin{equation*}
 (v,u)\in L^\infty(0,\zeta;H^1\times H^2)
             \cap L^2(0,\zeta;H^2\times H^3)
\end{equation*}
and the corresponding moments.   Using product estimates, we establish  the
$L^2(\HH\times H^1)$ drift bound   and then apply  Lemma~\ref{lem:terminal-trace}
  to obtain  \eqref{eq:strong-class} and the boundary conditions.
The integral equations hold also at $t=\zeta$.

\end{proof}
We then identify the limit and use pathwise uniqueness to obtain
convergence on the original stochastic basis. We estimate the difference of two solutions to prove pathwise uniqueness.

\begin{lemma}\label{lem:unique}
Let $(v_1,u_1)$ and $(v_2,u_2)$ be two strong solutions with the
same initial data at a stopping time $\theta$ and the same Wiener
processes. Then they coincide almost surely on their common
interval of existence.
\end{lemma}\begin{proof}
We first localize to a bounded stochastic  interval $[\theta,\rho]$
on which both solutions satisfy \eqref{eq:strong-class}. Set
\begin{equation}\label{eq:s4u-differences}
 \hat v=v_1-v_2,\qquad \hat u=u_1-u_2,\qquad
 P_r^{ij}=\delta_{ij}-u_r^iu_r^j,\quad r=1,2.
\end{equation}
We write $W_{p_\beta^j}^{(r)}=W_{p_\beta^j}(u_r,\D u_r)$, and
similarly for the other derivatives of $W$. By \eqref{eq:s4u-differences},
we have
\begin{equation*}
 \mathcal T(u_1)_{ij}-\mathcal T(u_2)_{ij}
 =\D_i\hat u^kW_{p_j^k}^{(1)}
  +\D_i u_2^k\big(W_{p_j^k}^{(1)}-W_{p_j^k}^{(2)}\big).
\end{equation*}
Subtracting the director equations, we obtain
\begin{align}
 d\hat u^i={}&\Big[P_1^{ij}\D_\beta
             (W_{p_\beta^j}^{(1)}-W_{p_\beta^j}^{(2)})
              -P_1^{ij}(W_{u^j}^{(1)}-W_{u^j}^{(2)})
 \label{eq:s4u-director-difference}
\\
 &\quad-(\hat u^iu_1^j+u_2^i\hat u^j)
                  (\D_\beta W_{p_\beta^j}^{(2)}-W_{u^j}^{(2)})\notag\\
 &\quad-\hat v^j\D_ju_1^i-v_2^j\D_j\hat u^i
       +\tfrac12((\hat u\times h)\times h)^i\Big]dt
       +(\hat u\times h)^i\,d\mathcal W_2.\notag
\end{align}
Testing the difference of the velocity equations by $\hat v$ and using
$\hat v,v_2\in\VV$, we obtain
\begin{align*}
 &\tfrac12d\|\hat v\|_{L^2(U)}^2+\|\D\hat v\|_{L^2(U)}^2dt
\\
 &={}-\int_U\hat v^i\hat v^j\D_jv_1^i\,dxdt
 +\int_U\D_j\hat v^i\big(\mathcal T(u_1)_{ij}-\mathcal T(u_2)_{ij}\big)\,dxdt\notag\\
 &\phantom{{}={}}+\tfrac12\|S(v_1)-S(v_2)\|_{\HS(K,\HH)}^2dt
 +(\hat v,(S(v_1)-S(v_2))d\mathcal W_1)_{L^2(U)}.\notag
\end{align*}
Here the pressure and $(v_2\cdot\D)\hat v$ terms vanish, since
$\hat v,v_2$ are divergence-free and have zero boundary values.

For the principal term of \eqref{eq:s4u-director-difference}, we use
\begin{equation*}
 \D_\beta W_{p_\beta^j}^{(r)}
 =W_{p_\beta^jp_\gamma^k}^{(r)}\D_{\beta\gamma}u_r^k
   +W_{p_\beta^ju^k}^{(r)}\D_\beta u_r^k.
\end{equation*}
Its principal difference is
$P_1^{ij}W_{p_\beta^jp_\gamma^k}^{(1)}\D_{\beta\gamma}\hat u^k$.
Since $|u_1|=|u_2|=1$,
\begin{equation*}
 u_1\cdot\D_{m\beta}\hat u
 =-\D_m\hat u\cdot\D_\beta u_1-\D_mu_2\cdot\D_\beta\hat u
                                      -\hat u\cdot\D_{m\beta}u_2.
\end{equation*}
It follows from the coercivity estimate and Young's inequality that, for every
derivative matrix $Z$,
\begin{equation*}
 \langle P_1Z,W_{pp}^{(1)}Z\rangle
 \geq\frac a2|Z|^2-C|(I-P_1)Z|^2.
\end{equation*}
Combining these two identities with the coercivity inequality, we obtain
\begin{equation}\label{eq:unique-coercivity}
 \begin{split}
 &P_1^{ij}W_{p_\beta^jp_\gamma^k}^{(1)}
                      \D_{m\beta}\hat u^i\D_{m\gamma}\hat u^k\\
 &\geq{} c|\D^2\hat u|^2
 -C\big((|\D u_1|^2+|\D u_2|^2)|\D\hat u|^2
                              +|\hat u|^2|\D^2u_2|^2\big).
 \end{split}
\end{equation}
Here and below, $c>0$ depends only on $a$, the Frank constants
and the fixed charts, uniformly in the solutions and   the stopping times used in the proof.

For an interior cut-off $\varphi\in C_c^\infty(U)$, we take
the $L^2(U)$ inner product of
\eqref{eq:s4u-director-difference} with
$-\D_m(\varphi^2\D_m\hat u)$ and sum over $m$.
After integration by parts, we use
\eqref{eq:unique-coercivity} to obtain the positive term
$c\|\varphi\D^2\hat u\|_{L^2(U)}^2$, up to the
lower-order remainders in that estimate.
The additional elastic remainders involve
$|\D^2\hat u|$ multiplied by
$|\D\hat u||\D u_r|$, $|\hat u||\D^2u_2|$
or $|\hat u||\D u_r|^2$, where $r=1,2$. By the Sobolev
embedding theorem and Young's inequality, we have, for $r=1,2$ and $\eta>0$,
\begin{align}
 &\int_U|\D^2\hat u||\D\hat u||\D u_r|\,dx
 \leq\eta\|\D^2\hat u\|_{L^2}^2
       +C(\eta)\|u_r\|_{H^2}^4\|\hat u\|_{H^1}^2,
 \label{eq:s4u-product-bounds}
\\
 &\int_U|\D^2\hat u||\hat u||\D^2u_r|\,dx
 \leq\eta\|\D^2\hat u\|_{L^2}^2
       +C(\eta)\|u_r\|_{H^2}\|u_r\|_{H^3}\|\hat u\|_{H^1}^2,\notag\\
 &\int_U|\D^2\hat u||\hat v||\D u_r|\,dx
 \leq\eta(\|\D^2\hat u\|_{L^2}^2+\|\D\hat v\|_{L^2}^2)
       +C(\eta)\|u_r\|_{H^2}^4\|\hat v\|_{L^2}^2.\notag
\end{align}
The $v_2$ transport term is bounded by
$\eta\|\D^2\hat u\|_{L^2(U)}^2+C(\eta)\|v_2\|_{H^1}^4\|\hat u\|_{H^1}^2$.
We also use \eqref{eq:s4u-product-bounds} for
the stress difference identity, absorbing a small multiple of
$\|\D\hat v\|_{L^2(U)}^2$ in the velocity difference energy identity.

These remainders and the cut-off terms are controlled by the
predictable coefficient
\begin{equation*}
 \begin{split}
 g={}&C(1+\|h\|_{H^2(U)}^4)
 \left(1+\sum_{r=1}^2[\|v_r\|_{H^1(U)}^4+\|u_r\|_{H^2(U)}^8]\right)\\
 &\times\left(1+\sum_{r=1}^2\|u_r\|_{H^3(U)}^2\right),
 \qquad \int_\theta^\rho g\,dt<\infty\quad\hbox{a.s.}
 \end{split}
\end{equation*}
Here $C$ includes the coefficient, domain, cut-off and noise bounds;
the integrability follows from \eqref{eq:strong-class}.

In a boundary chart $x=\Psi(y)$, we apply the normal and tangential
tests of Lemma~\ref{lem:D2 u bd}. Recall that
\[
 \widetilde{\hat u}=\tilde u_1-\tilde u_2=(u_1-u_2)\circ\Psi,
 \qquad z=\mathcal N\widetilde{\hat u},\qquad z|_{\{y_3=0\}}=0,
\]
where $\mathcal N$ is defined after \eqref{eq: R bdry}. Here the hat
denotes the difference of the solutions, while the tilde denotes its
expression in the boundary coordinates.   Omitting  the tildes during the
calculation   and using the  sphere identity and the definition of $z$, we have
\begin{equation*}
 u_1\cdot\partial_{y_j}z
 =-\partial_{y_j}\hat u\cdot\mathcal N u_1
  -\partial_{y_j}u_2\cdot\mathcal N\hat u
  -\hat u\cdot\partial_{y_j}(\mathcal N u_2).
\end{equation*}
Hence  we can apply  the projected coercivity inequality  to $\D_yz$;
differentiating $\partial_{y_3}\hat u=z+\theta_k\partial_{y_k}\hat u$, we find
\begin{equation*}
 |\D_y^2\hat u|^2
 \leq C\left(|\D_yz|^2+
       \sum_{k,l=1}^2|\partial_{y_ky_l}\hat u|^2+|\D_y\hat u|^2\right).
\end{equation*}
We repeat the calculations in \eqref{eq: Dn u 1} and
\eqref{eq: DT u 2} for the difference. The normal boundary term
vanishes because $z=0$, and we integrate the tangential principal
terms only in the tangential directions.

\begingroup\displaywidowpenalty=10000\relax 
We multiply the normal estimate by a sufficiently large fixed constant $K>0$,
 then choose the parameter in Young's inequality and the chart slope
sufficiently small, in this order. Using \eqref{eq:s4u-product-bounds} and the
preceding bound for $\D_y^2\hat u$, we obtain
\begin{equation*}
 \begin{split}
 &\tfrac12d\left(K\|z\varphi\|_{L^2(B_{2r}^+)}^2
      +\sum_{k=1}^2\|\partial_{y_k}\hat u\varphi\|_{L^2(B_{2r}^+)}^2\right)
       +c\|\D_y^2\hat u\varphi\|_{L^2(B_{2r}^+)}^2dt\\
 &\leq{}\left[\eta_v\|\D_y\hat v\|_{L^2(B_{2r}^+)}^2
      +Cg\left(\|\hat v\|_{L^2(B_{2r}^+)}^2
                   +\|\hat u\|_{H^1(B_{2r}^+)}^2\right)\right]dt+dM_\varphi.
 \end{split}
\end{equation*}
\endgroup 

The chart commutator is bounded by
$C\int\varphi^2|\D\hat u|(|\D^2\hat u|+|\D\hat u|)\,dy$.
Young's inequality bounds this by
$\eta\|\varphi\D^2\hat u\|_{L^2}^2+C_\eta\|\hat u\|_{H^1}^2$.

We choose a finite covering, indexed by $\mathcal I$ and $\mathcal B$
for the interior and boundary charts, with cut-offs equal to one on
a smaller covering. Let $r_\ell$ denote the radius of
each boundary chart. We define
\begin{equation}\label{eq:s4u-total-energy}
 \begin{split}
 F={}&\tfrac12(\|\hat v\|_{L^2(U)}^2+\|\hat u\|_{L^2(U)}^2)
   +\tfrac12\sum_{\ell\in\mathcal I}\|\varphi_\ell\D\hat u\|_{L^2(U)}^2\\
 &+\tfrac12\sum_{\ell\in\mathcal B}\left(
       K_\ell\|\varphi_\ell\mathcal N_\ell\widetilde{\hat u}\|_{L^2(B_{2r_\ell}^+)}^2
       +\sum_{k=1}^2\|\varphi_\ell\partial_{y_k}\widetilde{\hat u}\|_{L^2(B_{2r_\ell}^+)}^2\right).
 \end{split}
\end{equation}
Since the smaller charts cover $\bar U$, there is a fixed constant $C\geq1$ such that
\[
 C^{-1}(\|\hat v\|_{L^2(U)}^2+\|\hat u\|_{H^1(U)}^2)
 \leq F\leq C(\|\hat v\|_{L^2(U)}^2+\|\hat u\|_{H^1(U)}^2).
\]
  We also test \eqref{eq:s4u-director-difference}  by $\hat u$   to obtain
 its $L^2$ part   and absorb  the small $\|\D^2\hat u\|_{L^2(U)}^2$ terms
 in the boundary-chart energy inequality.

Since $\mathcal N\hat u=\mathcal N h=0$ on the boundary, for each spatial derivative
$D$, including $\mathcal N$, we have
\begin{equation*}
 D(\hat u\times h)=D\hat u\times h+\hat u\times Dh,
 \qquad \mathcal N(\hat u\times h)|_{\partial U}=0.
\end{equation*}
The leading skew terms cancel with the It\^o correction. We use the
noise derivative identity and
\[
 h\in L^\infty,\qquad \D h\in L^6,\qquad \hat u\in L^3
\]
to bound the director correction and its martingale integrand by
$C(h)\|\hat u\|_{H^1}^2$. Here $C(h)$ depends only on $U$, the fixed
charts and $\|h\|_{H^2}$. For the velocity noise, put
$\widehat S=S(v_1)-S(v_2)$. Then
\begin{equation*}
 \|\widehat S\|_{\HS(K,\HH)}^2\leq L_0^2\|\hat v\|_\HH^2,
 \qquad
 \|\widehat S^*\hat v\|_K^2\leq L_0^2\|\hat v\|_\HH^4.
\end{equation*}
We add the estimates and choose $\eta_v$ sufficiently small to obtain
\begin{equation}\label{eq:difference-energy}
 dF+c(\|\D\hat v\|_{L^2(U)}^2+\|\D^2\hat u\|_{L^2(U)}^2)dt
 \leq gF\,dt+dM.
\end{equation}
Here $M$ is a continuous local martingale with $M(\theta)=0$.

  We justify the calculations by spatial  approximation and stochastic
localization, with constants independent of the stopping times used  in the proof. For a random stopping time
$\theta$, we use the shifted filtration and Wiener increments.

We localize $M$ and put
\begin{equation*}
 \rho_n=\rho\wedge\inf\left\{t\geq\theta:
                       \int_\theta^t g(r)\,dr\geq n\right\}.
\end{equation*}
  We multiply  \eqref{eq:difference-energy} by
$\exp(-\int_\theta^t g\,dr)$ and   take expectations to obtain  \begin{equation*}
 0\leq\E\left[e^{-\int_\theta^{(\theta+t)\wedge\rho_n}g\,dr}
                       F((\theta+t)\wedge\rho_n)\right]
 \leq\E F(\theta)=0,\qquad t\geq0,
\end{equation*}
after removing the martingale localization by Fatou's lemma.
Letting $n\to\infty$, we use the integrability of $g$, Fatou's lemma
and the two-sided bound for $F$ to conclude that the differences vanish
on a countable dense set of shifted times. By continuity, we have
\[
 \hat v=\hat u=0\quad\text{on }[\theta,\rho]\quad\text{a.s.}
\]
We increase the common stopping  times to conclude the proof.

\end{proof}
Finally, we continue
the solution by restarting it at a stopping time, and estimate its duration.

\begin{lemma}\label{prop:restart}
Let $\theta$ be a bounded stopping time and let
$X_\theta=(v_\theta,u_\theta)\in\XX$ be $\mathcal F_\theta$-measurable.
Suppose that, for a deterministic constant $M>0$,
\begin{equation*}
 \|v_\theta\|_{H^1(U)}+\|u_\theta\|_{H^2(U)}\leq M
 \quad\hbox{almost surely}.
\end{equation*}
On the given stochastic basis with its Wiener processes, there is a
unique strong solution on $[\theta,\rho]$ starting from $X_\theta$,
where $\rho$ is a stopping time satisfying
\begin{equation}\label{eq:s4c-restart-tail}
 \theta<\rho\leq\theta+1\quad\hbox{a.s.},\qquad
 \mathbb P(\rho-\theta\leq t)\leq C(M)t^{3/4},\quad 0<t<1.
\end{equation}
Here $C(M)$ depends only on $M$ and the fixed domain, Frank and noise
bounds, uniformly in $\theta$ and the law of the initial datum.
\end{lemma}
\begin{proof}
We set $T_0=1$ in the shifted time variable. There exists a deterministic radius
$r_M\in(0,R_0]$, depending only on $M$ and the fixed constants, such that
\begin{equation*}
 C r_M^{3/2}(1+M)^3\leq\delta^3/4.
\end{equation*}
By the initial norm bound, the Sobolev embedding theorem and
H\"older's inequality, we have
\begin{equation*}
 \sup_{x_0\in\bar U}\int_{B_{r_M}(x_0)\cap U}
       (|v_\theta|^3+|\D u_\theta|^3)\,dx\leq\delta^3/4.
\end{equation*}
We then apply Proposition~\ref{prop:GL-local} and
Lemmas~\ref{prop:identification}, \ref{lem: stop} with
\begin{equation*}
 \mathcal F_t^\theta=\mathcal F_{\theta+t},\qquad
 \mathcal W_i^\theta(t)=\mathcal W_i(\theta+t)-\mathcal W_i(\theta).
\end{equation*}
 By  Proposition~\ref{prop:GL-local}, we obtain  the approximations;
using  Lemma~\ref{prop:identification}, we identify  their limit as a
solution on the representation space,   with positive duration by
 Lemma~\ref{lem: stop}. To obtain a solution on the original basis,
we use pathwise uniqueness and the argument of \cite{GK}.

We measure time from $\theta$ and write
$X_\varepsilon(t)=(v_\varepsilon,u_\varepsilon)(\theta+t)$.
On a product space, choose a time-zero level $a$ uniformly
on $I=(\delta^3/2,3\delta^3/4)$, independently of the
original paths, data and noises. For $X=(v,u)$, set
\begin{align*}
 \mathcal M_{r_M}(X,t)
 &=\sup_{x_0\in\bar U}\int_{B_{r_M}(x_0)\cap U}
       (|v(t)|^3+|\D u(t)|^3)\,dx,\\
 \xi_\varepsilon^a
 &=\zeta_\varepsilon\wedge
   \inf\{t\geq0:\mathcal M_{r_M}(X_\varepsilon,t)\geq a\}.
\end{align*}
The semigroup extension $\overline X_\varepsilon^a$
from $\xi_\varepsilon^a$ satisfies the preceding estimates.
For any two subsequences, we jointly represent the
extensions from $\zeta_\varepsilon$ and $\xi_\varepsilon^a$,
the paths $t\wedge\zeta_\varepsilon$ and
$t\wedge\xi_\varepsilon^a$, and the common data, noises
and $a$, preserving independence from the original
coordinates.

By Lemma~\ref{lem:unique}, the limits $X^1,X^2$ agree
up to $\zeta^1\wedge\zeta^2$. Using the vanishing
constraint defect and Lemma~\ref{cor:no-GL-termination},
we also obtain
$\mathcal M_{r_M}(X^1,\zeta^1\wedge\zeta^2)=\delta^3$
if $\zeta^1\wedge\zeta^2<1$.
Thus both limits reach $a$ while they agree, or both
additional intervals end at $1$.

For continuous scalar paths $f_j\to f$ uniformly, put
$h_a(f)=1\wedge\inf\{t:f(t)\geq a\}$. Then
\begin{equation}\label{eq:s4c-level-sandwich}
 h_{a-\eta}(f)\leq\liminf_j h_a(f_j)
 \leq\limsup_j h_a(f_j)\leq h_{a+\eta}(f),
 \qquad \eta>0.
\end{equation}
Since $a\mapsto h_a(f)$ is monotone, its discontinuities
are countable and are avoided almost surely by the
independent uniform choice of $a$. Hence the two limits
have the same additional stopping time $\xi^a$ and
semigroup extension.

Using interpolation with \eqref{eq est}, we apply
\cite{GK} jointly to the semigroup extension and the path
$t\mapsto t\wedge\xi_\varepsilon^a$ and obtain, on the original product space,
\[
 (\overline X_\varepsilon^a,\xi_\varepsilon^a)
 \longrightarrow(\overline X^a,\xi^a)
 \quad\text{in probability in }
 \mathscr Y_s(1)\times[0,1].
\]
From the stopped martingale identities, we recover the
equations with the original Wiener processes.
By the initial gap and Lemma~\ref{lem: stop}, the duration
is positive. Applying Fubini's theorem to countably many
scalar identities and rational times gives a full-measure
set of deterministic levels for which the equations and
stopping-time property hold.

We now return to absolute time and write $(v^a,u^a)$ for the
limiting restart, whose  duration satisfies $0<L^a\leq1$ almost surely.
By \eqref{eq:s4c-level-sandwich}, on the product space we have
\begin{equation}\label{eq:s4c-terminal-mass}
 \sup_{x_0\in\bar U}\int_{B_{r_M}(x_0)\cap U}
       (|v^a(\theta+L^a)|^3+|\D u^a(\theta+L^a)|^3)\,dx=a
 \quad\hbox{on }\{L^a<1\},
\end{equation}
almost surely.

Before selecting a deterministic level $a$, put
\begin{align*}
 \mathcal K_a={}&1+
 \sup_{\theta\leq r\leq\theta+L^a}
       (\|v^a(r)\|_{H^1(U)}^2+\|u^a(r)\|_{H^2(U)}^2)
\\
 &+\int_\theta^{\theta+L^a}
       (\|v^a\|_{H^2(U)}^2+\|u^a\|_{H^3(U)}^2)\,dr.\notag
\end{align*}
  Using lower  semicontinuity for the full extensions,   restricting  to the
limiting interval and  applying  Fatou's lemma, we obtain
\begin{equation}\label{eq:s4c-level-moment}
 \frac1{|I|}\int_I\E\mathcal K_a^{16}\,da\leq C(M),
 \qquad
 \bigl|\{a\in I:\E\mathcal K_a^{16}\leq2C(M)\}\bigr|>0.
\end{equation}
Here $C(M)$ depends on $r_M$, the coefficients and $U$, uniformly
in $\theta$ and the initial-data law.
Choose such a level $a$ in the full-measure set where the equation,
strong regularity, the stopping-time property and \eqref{eq:s4c-terminal-mass} hold.

Write $(\widetilde v,\widetilde u)$ and $L$ for the selected restart
and its duration.   Using the  product estimates in Lemma~\ref{lem 4.1},
we bound  its It\^o drifts  as follows:
\begin{align*}
 &\E\int_\theta^{\theta+L}
       (\|\widetilde b^v\|_{\HH}^2
                         +\|\widetilde b^u\|_{H^1(U)}^2)\,dr
\\
 &{}+\E\sup_{\theta\leq r\leq\theta+L}
       \left(\|S(\widetilde v)\|_{\HS(K,\HH)}^2
                    +\|\widetilde u\times h\|_{H^1(U)}^2\right)
 \notag\\
 &\leq{}C(M).\notag
\end{align*}
Indeed, the squared drift integrals have polynomial degree at most
$7$ in $\mathcal K_a$; for the director, we use
\begin{equation*}
 \|(I-u\otimes u)H(u)\|_{H^1(U)}
 \leq C(1+\|u\|_{H^2(U)}^6)(1+\|u\|_{H^3(U)}).
\end{equation*}
Thus the moment in \eqref{eq:s4c-level-moment} suffices.
Using the preceding drift bound and $\E\mathcal K_a^3\leq C(M)$,
we repeat the argument for the increments of stopped paths  and interpolation  in the
local $L^3$ estimate in Lemma~\ref{lem: stop}. Since $|\widetilde u|=1$,
an exit can occur only when the local $L^3$ integral reaches the selected
level $a$.   By the  bound $\delta^3/4$ on the initial data and
\eqref{eq:s4c-terminal-mass}, we have  the fixed positive gap
\[
 d_0=(\delta^3/2)^{1/3}-(\delta^3/4)^{1/3}>0.
\]
 Applying  Minkowski's inequality and Markov's inequality  to the
increment bound as in Lemma~\ref{lem: stop},   we therefore obtain  \begin{equation*}
 \mathbb P(L\leq t)\leq C(M)d_0^{-3}t^{3/4}
                     \leq C(M)t^{3/4},\qquad 0<t<1.
\end{equation*}
This is the unconditional bound \eqref{eq:s4c-restart-tail}; its
constant is uniform, although the selected level may depend on the law of the data.

With $\rho=\theta+L$,  by  Lemma~\ref{lem:terminal-trace}, the value
$(\widetilde v(\rho),\widetilde u(\rho))\in\XX$ is  strongly attained as
$t\uparrow\rho$ and  is  $\mathcal F_\rho$-measurable.

Uniqueness follows from Lemma~\ref{lem:unique}.

\end{proof}

We next prove convergence on an interval on which a strong solution already exists.
For the approximation started at $\theta$, put
\begin{equation*}
 \zeta_\varepsilon=S\wedge\tau_{\varepsilon,R},\qquad
 \theta\leq S\leq\theta+T_0,
\end{equation*}
where $\tau_{\varepsilon,R}$ is the absolute exit time and $\theta,S$
are bounded stopping times. Adding \eqref{eq 3.5 1} and \eqref{eq 3.5 2}, we obtain  \begin{align}
 &\E\sup_{\theta\leq t\leq\zeta_\varepsilon}
 \left(\|v_\varepsilon(t)\|_{H^1(U)}^2+
 \|\D u_\varepsilon(t)\|_{H^1(U)}^2+
 \frac{\|1-|u_\varepsilon(t)|^2\|_{H^1(U)}^2}{\varepsilon^2}\right)^q
 \label{eq:stage-bound}
\\
 &{}+\E\left(\int_\theta^{\zeta_\varepsilon}
 \left(\begin{aligned}
 &\|\D v_\varepsilon\|_{H^1(U)}^2+
 \|\D^2u_\varepsilon\|_{H^1(U)}^2\\
 &{}+\frac{\|\D|u_\varepsilon|^2\|_{H^1(U)}^2}{\varepsilon^2}
 +\frac{\|1-|u_\varepsilon|^2\|_{H^1(U)}^2}{\varepsilon^4}
 \end{aligned}\right)dt\right)^q
 \notag\\
 &\leq{}C(q,R,T_0)\E\left(\begin{aligned}
 &1+\|v_\varepsilon(\theta)\|_{H^1(U)}^2+
 \|\D u_\varepsilon(\theta)\|_{H^1(U)}^2\\
 &{}+\frac{\|1-|u_\varepsilon(\theta)|^2\|_{H^1(U)}^2}{\varepsilon^2}
 \end{aligned}\right)^q.\notag
\end{align}
The constant is independent of $\varepsilon$ and $\zeta_\varepsilon$;
 by  Lemma~\ref{Lem est},  \eqref{eq:stage-bound} also  holds  on events in $\mathcal F_\theta$.
We use this bound in the next lemma to show that the approximation
remains close to an existing solution as long as its local $L^3$ integral stays
strictly below the stopping level.
For the localizations below, fix a constant vector
$e\in\mathbb R^3$ with $|e|=1$ and use $(0,e)$
on the complementary events.
We use \eqref{eq:stage-bound} to compare the approximations
with a given strong solution whose local $L^3$ integral
stays strictly below $\delta^3$.
\begin{lemma}\label{prop:known-solution}
Let $(v,u)$ be a strong solution on a bounded   stochastic  interval
$[\theta,S]$, with $S-\theta\leq T_0$. Suppose that, for
deterministic constants $R\leq R_0$ and $\mu<\delta^3$,
\begin{equation}\label{eq:strict-margin}
 \sup_{\theta\leq t\leq S}\sup_{x_0\in\bar U}\int_{B_{R}(x_0)\cap U}
              (|v(t)|^3+|\D u(t)|^3)\,dx\leq\mu.
\end{equation}
Let $(v_\varepsilon,u_\varepsilon)$ start from
$(v(\theta),u(\theta))$ at $\theta$ and use the same Wiener
processes. Put $\zeta_\varepsilon=S\wedge\tau_{\varepsilon,R}$.
We extend the approximation from $\zeta_\varepsilon$ and the solution
from $S$ by the semigroups, and denote these extensions by
$\overline X_\varepsilon$ and $\overline X$, respectively. Then,
for every $0<s<1$, as $\varepsilon\to0$,
\begin{equation}\label{eq:s4c-known-convergence}
 \mathbb P(\tau_{\varepsilon,R}<S)\longrightarrow0,\qquad
 \overline X_\varepsilon\longrightarrow\overline X
       \quad\hbox{in }\mathscr Y_s(T_0),
\end{equation}
where the second convergence is in probability and time is measured
from $\theta$. The assertion also holds on an event
$E\in\mathcal F_\theta$, taking $S=\theta$ on $E^c$.
\end{lemma}
\begin{proof}
We first restrict to the $\mathcal F_\theta$-measurable event
\[
 E_m=\{\|v(\theta)\|_{H^1(U)}+\|u(\theta)\|_{H^2(U)}\leq m\},
\]
using $(0,e)$ and $S=\theta$ on $E_m^c$. Then
\begin{equation*}
 1-|u_\varepsilon(\theta)|^2=0,\qquad
 \E\bigl(1+\|v_\varepsilon(\theta)\|_{H^1(U)}^2
            +\|u_\varepsilon(\theta)\|_{H^2(U)}^2\bigr)^q<\infty
 \quad(q\geq1).
\end{equation*}
By \eqref{eq:stage-bound}, the semigroup bounds and
Lemma~\ref{lem 4.1}, the extended approximations are tight on $[0,T_0]$.

We consider the joint laws of the extended approximation
$\overline X_\varepsilon$ and the given extended solution $\overline X$,
together with their common initial value $X(\theta)$, the Wiener
increments $\mathcal W_i(\theta+\cdot)-\mathcal W_i(\theta)$,
the indicator $\ind_{E_m}$ and the two real-valued processes
 \begin{equation*}
 t\wedge(S-\theta),\qquad
 t\wedge(\zeta_\varepsilon-\theta),\qquad
 \zeta_\varepsilon=S\wedge\tau_{\varepsilon,R}.
\end{equation*}
The law of the given extension $\overline X$ is fixed and tight in
$\mathscr Y_s(T_0)$. As in the construction preceding
Lemma~\ref{lem: stop}, we also include the stopped stochastic integrals
of both solutions and the $L^2(0,T_0;H^1)$ norm of the product of the  director
drift of the approximation and $\ind_{\{t\leq\zeta_\varepsilon-\theta\}}$. The limiting filtration contains the
histories of the limiting paths, noises, stochastic integrals and
real-valued processes displayed above, as well as the initial coordinates; it does not contain the
terminal drift norm.

The initial bound in \eqref{eq:strict-margin} and the estimates
\eqref{eq:stage-bound} satisfy the hypotheses of
Lemma~\ref{prop:identification}, so  the limit of the approximations,
which we denote by $(v',u')$, solves the stochastic system on
$[\theta,\zeta]$. The joint law also
preserves the equation for the given solution: its  martingale
and quadratic-variation identities for the stopped process  pass to the limiting filtration
by the argument used in Lemma~\ref{prop:identification}. Both solutions
therefore have the same initial data and Wiener processes in that
filtration. Applying Lemma~\ref{lem:unique}, we obtain
\begin{equation*}
 \theta\leq\zeta\leq S,\qquad
 (v',u')=(v,u)\quad\hbox{on }[\theta,\zeta].
\end{equation*}

If the first limit in \eqref{eq:s4c-known-convergence} fails,
a subsequence has exit probabilities bounded away from zero, so
\begin{equation*}
 \mathbb P\!\left(\limsup_j
       \{\tau_{\varepsilon_j,R}<S\}\right)>0.
\end{equation*}
On the representation space, the paths and the two real-valued processes  converge almost surely as
$j\to\infty$; along  this subsequence $\varepsilon=\varepsilon_j\to0$,
the uniform vanishing of the  constraint defect on $[\theta,\zeta_\varepsilon]$  gives
\begin{equation*}
 \sup_{\theta\leq t\leq\zeta_\varepsilon}
                  \|1-|u_\varepsilon(t)|^2\|_{L^{\infty}(U)}\longrightarrow0
 \quad\hbox{almost surely}.
\end{equation*}
  By uniform  convergence of the constraint defect and
Lemma~\ref{cor:no-GL-termination},  each sufficiently late exit
on this event satisfies
\begin{equation*}
 \sup_{x_0\in\bar U}\int_{B_{R}(x_0)\cap U}
              (|v_\varepsilon(\tau_{\varepsilon,R})|^3+|\D u_\varepsilon(\tau_{\varepsilon,R})|^3)\,dx=\delta^3.
\end{equation*}
Passing to the limit along these exits as $j\to\infty$, using the convergence of the processes
$t\mapsto t\wedge(\zeta_\varepsilon-\theta)$  and the uniform $H^s\times H^{1+s}$ convergence with $s>1/2$, we get
\begin{equation*}
 \delta^3=\sup_{x_0\in\bar U}\int_{B_R(x_0)\cap U}
       (|v(\zeta)|^3+|\D u(\zeta)|^3)\,dx
       \leq\mu<\delta^3.
\end{equation*}
This is a contradiction, including when $\zeta=S$. Hence the exit
probability tends to zero and $\zeta=S$ almost surely. Since the two
solutions agree at $S$, their semigroup extensions also agree after $S$.

We apply this argument jointly to two subsequences, retaining the same
reference path, process $t\mapsto t\wedge(S-\theta)$, data and noises. Denoting the limits of
the two extended subsequences by $\overline X^1$ and $\overline X^2$,
we obtain
\begin{equation*}
 \overline X^1=\overline X
       =\overline X^2\quad\hbox{in }\mathscr Y_s(T_0).
\end{equation*}
By \cite{GK}   and  the diagonal limit identity, we obtain
 \eqref{eq:s4c-known-convergence} on the original basis; taking  the
compactness exponent close to $1$ covers every $s\in(0,1)$.
We let $m\to\infty$ to remove the restriction to $E_m$. For the
assertion on $E\in\mathcal F_\theta$, we retain $\ind_E$ among the
initial coordinates and put $S=\theta$ on $E^c$.

\end{proof}

We shall also need an estimate for the limiting solution. Let $(v,u)$
be a strong solution on a bounded   stochastic  interval $[\theta,S]$.
Suppose that \eqref{eq:strict-margin} holds on $E$ and
\begin{equation*}
 \begin{aligned}[t]
 &S-\theta\leq T_0,\quad E\in\mathcal F_\theta,\quad
 R\leq R_0,\quad\mu<\delta^3,\\
 &\|(v(\theta),u(\theta))\|_{H^1\times H^2}\leq m\quad\hbox{on }E,
 \end{aligned}
\end{equation*}
where $R,\mu,m,T_0$ are deterministic. We use $(0,e)$ and $S=\theta$ on $E^c$.
The initial defects then vanish and all the initial moments are bounded.
We choose $2q\gamma>1$ in Lemma~\ref{lem 4.1} and apply
Lemma~\ref{prop:known-solution}. Passing \eqref{eq:stage-bound} to
the limit by Fatou's lemma, we obtain
\begin{equation}\label{eq:target-estimate}
 \begin{aligned}
 &\E\left[\ind_E\left\{\begin{aligned}
 &\sup_{\theta\leq t\leq S}
       (\|v(t)\|_{H^1(U)}^2+\|u(t)\|_{H^2(U)}^2)\\
 &{}+\int_\theta^S(\|v\|_{H^2(U)}^2+\|u\|_{H^3(U)}^2)dt
 \end{aligned}\right\}\right]\\
 &\leq{}C(m,R,T_0).
 \end{aligned}
\end{equation}
Since $|u|=1$,  we use  Poincar\'e's inequality   to control  the full Sobolev norms.
The constant depends on the coefficients and the domain, but not on
$\varepsilon,\mu$ or   $\zeta_\varepsilon$; the margin only excludes exits.

To include the value $(v(S),u(S))$, we retain $\ind_E$ among the initial
coordinates. For a fixed $s\in(1/2,1)$, we choose a subsequence along which,
almost surely as $\varepsilon\to0$,
\begin{equation*}
 \zeta_\varepsilon\longrightarrow S, \quad (v_\varepsilon(\zeta_\varepsilon),u_\varepsilon(\zeta_\varepsilon)) \longrightarrow(v(S),u(S))\quad\text{in }H^s\times H^{1+s}.
\end{equation*}
Since $(v,u)\in C([\theta,S];H^1\times H^2)$,  we can use  lower semicontinuity
before $S$, this terminal convergence and Fatou's lemma   to extend
 \eqref{eq:target-estimate} up to $S$.
\begin{proof}[Proof of Theorem~\ref{thm 1}]
We first extend Lemma~\ref{prop:restart} to arbitrary
$\mathcal F_\theta$-measurable data $X_\theta\in\XX$
at a bounded stopping time $\theta$.
We partition $\Omega$ into $\mathcal F_\theta$-measurable
sets on which $\|X_\theta\|_{H^1\times H^2}$ is bounded,
using $(0,e)$ as the complementary datum on each set.
Applying Lemma~\ref{prop:restart} and pasting the resulting
solutions gives a closed solution interval $[\theta,\rho]$
with $\theta<\rho\leq\theta+1$ almost surely.

Let $\rho$ range over the bounded positive stopping times
for which a strong solution starting from $(v_0,u_0)$
exists on $[0,\rho]$ with the prescribed Wiener processes.
This family is nonempty by the preceding construction.
By Lemma~\ref{lem:unique}, any two such solutions agree
on their common interval and can be pasted up to the
maximum of their endpoints.
We may therefore choose an increasing sequence $\rho_k$
with the same essential supremum and define the union
$X=(v,u)$ by
\begin{equation}\label{eq:s4c-maximal-union}
 \tau^*=\mathop{\rm ess\,sup}\rho,\qquad
 \rho_k\uparrow\tau^*,\qquad
 X|_{[0,\rho_k]}=X^{(k)},
\end{equation}
where $X^{(k)}$ is the solution on $[0,\rho_k]$.

At each $\rho_k$, the endpoint value is strongly attained,
$\mathcal F_{\rho_k}$-measurable and belongs to $\XX$.
Restarting from this value gives a larger bounded endpoint,
so $\rho_k<\tau^*$ almost surely.
Thus $X$ is an adapted local strong solution.
Every other local strong solution with the same data and
noises agrees with $X$ on overlaps, and its bounded closed
intervals have endpoints at most $\tau^*$.
Hence $X$ is pathwise unique and maximal.

We next prove \eqref{eq: Thm1}. Set 
\begin{equation*}
 \mathcal M_R(t)=\sup_{x_0\in\bar U}\int_{B_R(x_0)\cap U}
                 (|v(t)|^3+|\D u(t)|^3)\,dx,
 \qquad t<\tau^*.
\end{equation*}
Since the initial data are deterministic, we choose $R_n\downarrow0$ with
\begin{align*}
 &R_n\leq R_0,\qquad a_n=\delta^3(1-1/n),\qquad n\geq2,
\\
 &\mathcal M_{R_n}(0)
 \leq CR_n^{3/2}(\|v_0\|_{H^1(U)}+\|u_0\|_{H^2(U)})^3
 \leq\delta^3/4<a_n.\notag
\end{align*}
Using the stopping  times in \eqref{eq:s4c-maximal-union}, we define
\begin{align*}
 &\sigma_{n,k}=\rho_k\wedge n\wedge
     \inf\{t\in[0,\rho_k]:\mathcal M_{R_n}(t)\geq a_n\},
\\
 &\sigma_n=\lim_{k\to\infty}\sigma_{n,k},\qquad
 \inf\varnothing=\infty.\notag
\end{align*}
  By continuity  and adaptedness on $[0,\rho_k]$, these are  stopping times with
\begin{equation*}
 \sigma_{n,k}\uparrow\sigma_n\leq n\wedge\tau^*,\qquad
 \sup_{0\leq t\leq\sigma_{n,k}}\mathcal M_{R_n}(t)
       \leq a_n<\delta^3.
\end{equation*}
Applying Lemma~\ref{prop:known-solution} and \eqref{eq:target-estimate}
with the initial time set to zero, the radius $R_n$ and the bound $n$, we obtain
\begin{equation}\label{eq:level-localizer-bound}
 \sup_k\E\sup_{0\leq t\leq\sigma_{n,k}}
       (\|v(t)\|_{H^1(U)}+\|u(t)\|_{H^2(U)})^2\leq C(n).
\end{equation}
Here $C(n)$ depends only on $n,R_n$, the deterministic initial norm
and the fixed domain, Frank and noise bounds; it is independent of $k$.

We use the restart comparison of \cite{BHR14}*{p.~62}. Suppose
\begin{equation*}
 A=\{\sigma_n=\tau^*\},\qquad \mathbb P(A)=p>0,\qquad
 \theta_k=\sigma_{n,k}\uparrow\tau^*\leq n\quad\hbox{on }A.
\end{equation*}
On $A$, $\theta_k=\sigma_{n,k}\leq\rho_k<\tau^*$.
Choose $M>\|(0,e)\|_{H^1\times H^2}$ with $C(n)/M^2<p/4$, and set
\begin{equation*}
 \begin{aligned}[t]
 &E_k=\{\|v(\theta_k)\|_{H^1(U)}
                         +\|u(\theta_k)\|_{H^2(U)}\leq M\}
       \in\mathcal F_{\theta_k},\\
 &\mathbb P(E_k^c)\leq C(n)/M^2<p/4.
 \end{aligned}
\end{equation*}
The probability bound follows from \eqref{eq:level-localizer-bound}.
At $\theta_k$, we apply Lemma~\ref{prop:restart} to
\begin{equation*}
 X_k=\ind_{E_k}(v(\theta_k),u(\theta_k))
                          +\ind_{E_k^c}(0,e),\qquad
 \|X_k\|_{H^1\times H^2}\leq M.
\end{equation*}
With $r_M$ fixed independently of $k$,   we obtain  restarts on the
original basis, with the same noises, and durations satisfying
\begin{equation*}
 0<L_k\leq1,\qquad
 \mathbb P(L_k\leq t)\leq C(M)t^{3/4},\qquad 0<t<1.
\end{equation*}
With $M$ and $r_M$ fixed, we first choose $\alpha$ small and then
$k$ sufficiently large so that
\begin{equation}\label{eq:s4c-comparison-choices}
 0<\alpha<\tfrac12,\qquad C(M)(2\alpha)^{3/4}<p/4,\qquad
 \mathbb P\bigl(A\cap\{\tau^*-\theta_k\geq\alpha\}\bigr)<p/4.
\end{equation}
The last inequality follows from $\theta_k\uparrow\tau^*$ on $A$.
By the bound on $\mathbb P(E_k^c)$ and \eqref{eq:s4c-comparison-choices},
we have
\begin{align}
 &\mathbb P\bigl(A\cap E_k\cap
       \{\tau^*-\theta_k<\alpha\}\cap\{L_k\geq2\alpha\}\bigr)
 \label{eq:s4c-extension-positive-event}
\\
 &\geq{} p-\mathbb P(E_k^c)
       -\mathbb P\bigl(A\cap\{\tau^*-\theta_k\geq\alpha\}\bigr)
       -\mathbb P(L_k<2\alpha)>0.\notag
\end{align}
We keep the existing solution on $[0,\theta_k]$ and continue it by
the restart on $E_k$. Its endpoint is
\begin{equation*}
 \widehat\rho_k=
 \begin{cases}
   \theta_k+L_k,&\text{on }E_k,\\
   \theta_k,&\text{on }E_k^c,
 \end{cases}
 \qquad \widehat\rho_k\leq n+1.
\end{equation*}
By $E_k\in\mathcal F_{\theta_k}$, this is a stopping time.
The two integral equations agree at $\theta_k$,   so by uniqueness
 the continued solution is compatible with the maximal solution.
  Consequently, by \eqref{eq:s4c-maximal-union},
\begin{equation*}
 \widehat\rho_k\leq\tau^*\quad\hbox{a.s.},\qquad
 \widehat\rho_k=\theta_k+L_k\geq\theta_k+2\alpha>\tau^*
 \quad\hbox{on the event in \eqref{eq:s4c-extension-positive-event}}.
\end{equation*}
This contradicts \eqref{eq:s4c-extension-positive-event}. Hence
\begin{equation*}
 \sigma_n<\tau^*\quad\hbox{a.s. for every }n.
\end{equation*}

The radii $R_n$ decrease, while the levels $a_n$ and caps $n$ increase,
so $\sigma_n\leq\sigma_{n+1}\leq\tau^*$. For every fixed rational
$t<\tau^*$,  by  strong regularity on $[0,t]$   we have, as $n\to\infty$,
\begin{equation}\label{eq:uniform-small-ball}
 \sup_{0\leq r\leq t}\mathcal M_{R_n}(r)
 \leq CR_n^{3/2}
       \sup_{0\leq r\leq t}
          (\|v(r)\|_{H^1(U)}+\|u(r)\|_{H^2(U)})^3
 \longrightarrow0.
\end{equation}
For all sufficiently large $n>t$, this bound is below $a_n$;
choosing  $k$ with $\rho_k>t$, we then have
 $t<\sigma_{n,k}\leq\sigma_n$. Hence $\sigma_n\uparrow\tau^*$
almost surely.

On $\{\tau^*<\infty\}$, take $n>\tau^*$. By
the strict inequality $\sigma_n<\tau^*$ and continuity,
\begin{equation*}
 \sigma_n<\tau^*<n,\qquad
 \mathcal M_{R_n}(\sigma_n)=a_n=\delta^3(1-1/n).
\end{equation*}
Fix $0<R\leq R_0$. For all sufficiently large $n$, we have
$R_n\leq R$ and hence $\mathcal M_R(\sigma_n)\geq a_n$.
Since $\sigma_n\uparrow\tau^*$ and $a_n\uparrow\delta^3$, we obtain
\begin{equation}\label{eq:s4c-concentration-limit}
 \limsup_{t\uparrow\tau^*}\mathcal M_R(t)
 \geq\limsup_{n\to\infty}\mathcal M_R(\sigma_n)
 \geq\lim_{n\to\infty}a_n=\delta^3.
\end{equation}
We take the intersection of the probability-one events used for the
countable sequences of stopping times. On this event, the preceding
comparison of balls applies to every $R\in(0,R_0]$. Thus
\eqref{eq: Thm1} holds, and the proof is complete.

\end{proof}
 We now complete the proof of  Theorem~\ref{thm 2}.
\begin{proof}[Proof of Theorem~\ref{thm 2}]
On each interval $[0,\rho_k]$, the   time defined in \eqref{eq:tau-n}
is  a stopping time, since
\begin{equation*}
 v,\D u\in C([0,\rho_k];H^1(U))
          \hookrightarrow C([0,\rho_k];L^3(U)).
\end{equation*}
Since $B_{R_{n+1}}(x_0)\subset B_{R_n}(x_0)$ for every $x_0$ and
the deterministic time bounds increase from $n$ to $n+1$, we have
\begin{equation*}
 R_{n+1}\leq R_n\quad\Longrightarrow\quad
 \mathcal M_{R_{n+1}}\leq\mathcal M_{R_n},\qquad
 \tau_n\leq\tau_{n+1}.
\end{equation*}
If $\tau^*\leq n$,  then by  Theorem~\ref{thm 1}  the level
$\delta^3/8$   must  be reached before $\tau^*$;   if the  initial level   is violated,  $\tau_n=0$.
Consequently
\begin{equation}\label{eq:s4c-tau-strict}
 \tau_n<\tau^*\quad\hbox{if }\tau^*\leq n,
 \qquad \tau_n\leq n<\tau^*\quad\hbox{if }n<\tau^*.
\end{equation}

For every rational $t<\tau^*$, the bound
\eqref{eq:uniform-small-ball}, applied to the radii in
\eqref{eq:tau-n}, is below $\delta^3/8$ for all sufficiently large
$n>t$. Thus $\tau_n>t$   and, by monotonicity,
 $\tau_n\uparrow\tau^*$ almost surely.

Fix $n$ with $\tau_n>0$. By \eqref{eq:tau-n}, we have
\begin{equation*}
 \sup_{0\leq t\leq\tau_n}\mathcal M_{R_n}(t)
       \leq\delta^3/8<\delta^3.
\end{equation*}
Put $X=(v,u)$, $X_\varepsilon=(v_\varepsilon,u_\varepsilon)$.
We use \eqref{eq:mild-extension} on $[0,n]$ to extend
\begin{equation*}
 X_\varepsilon\ \hbox{from }\tau_{\varepsilon,R_n}\wedge\tau_n
       \ \hbox{to }\overline X_{\varepsilon,n},\qquad
 X\ \hbox{from }\tau_n\ \hbox{to }\overline X_n.
\end{equation*}
 Applying  Lemma~\ref{prop:known-solution}  with $R=R_n$, $T_0=n$ and the same
initial data and noises,   we obtain, for this fixed $n$ as $\varepsilon\to0$,
\begin{equation}\label{eq:s4c-thm2-convergence}
 \mathbb P(\tau_{\varepsilon,R_n}<\tau_n)\longrightarrow0,
 \qquad
 \overline X_{\varepsilon,n}-\overline X_n
           \longrightarrow0\quad\hbox{in probability in }\mathscr Y_s(n).
\end{equation}
  Using  $\tau_{\varepsilon,R_n}\leq\tau_\varepsilon^*$,  we deduce from  the first limit
in \eqref{eq:s4c-thm2-convergence}   that \eqref{eq:survival} holds.
Both extensions equal their original paths on
$[0,\tau_n\wedge\tau_{\varepsilon,R_n}]$. By restriction, we have, as
$\varepsilon\to0$,
\begin{align*}
 &\mathbb P\big(\|X_\varepsilon-X\|
       _{\mathscr Y_s(\tau_n\wedge\tau_{\varepsilon,R_n})}>\eta\big)
\leq\mathbb P\big(\|\overline X_{\varepsilon,n}-\overline X_n\|
                               _{\mathscr Y_s(n)}>\eta\big)
       \longrightarrow0.
\end{align*}
The case $\tau_n=0$ is immediate from the equality of the initial data.
By \eqref{eq:s4c-tau-strict}, $\tau_n<\tau^*$ almost surely. Hence the
$C([0,\tau_n];H^1\times H^2)$ and $L^2(0,\tau_n;H^2\times H^3)$ norms
are finite almost surely. The probability that either norm exceeds a
deterministic bound tends to zero as that bound tends to infinity, so
the convergence holds without restricting these norms.
\end{proof}

\end{document}